\documentclass[leqno,11pt]{amsart}
\usepackage[top=1.25in, bottom=1.25in, left=1in, right=1in]{geometry}
\usepackage{amssymb,amsmath,latexsym,amsfonts,amsbsy,amsthm,dsfont}
\usepackage{hyperref}
\usepackage{color}
\usepackage{mathrsfs}
\usepackage{graphicx}
\usepackage{comment}
\usepackage{enumerate}
\usepackage{xcolor,soul}
\definecolor{pku}{RGB}{139,0,18}

\let\pa=\partial
\let\f=\frac

\let\pa=\partial
\let\na=\nabla

\let\al=\alpha
\let\b=\beta
\let\e=\varepsilon
\let\d=\delta
\let\D=\Delta
\let\g=\gamma
\let\G=\Gamma

\let\lam=\lambda

\let\om=\omega
\let\Om=\Omega
\let\va=\varphi

\let\r=\rho
\let\s=\sigma
\let\th=\theta

\def\di{\mathrm{div}\,}

\def\supp{\mathrm{supp}\,}

\newcommand{\beq}{\begin{equation}}
\newcommand{\eeq}{\end{equation}}
\newcommand{\beqo}{\begin{equation*}}
\newcommand{\eeqo}{\end{equation*}}

\newtheorem{thm}{Theorem}[section]
\newtheorem{lem}{Lemma}[section]
\newtheorem{cor}{Corollary}[section]
\newtheorem{prop}{Proposition}[section]

\theoremstyle{definition}

\theoremstyle{remark}

\newtheorem{rmk}{Remark}[section]

\newcommand{\CA}{\mathcal{A}}

\newcommand{\CE}{\mathcal{E}}
\newcommand{\CG}{\mathcal{G}}
\newcommand{\CL}{\mathcal{L}}

\newcommand{\CR}{\mathcal{R}}

\newcommand{\CP}{\mathcal{P}}
\newcommand{\CQ}{\mathcal{Q}}

\newcommand{\CM}{\mathcal{M}}

\newcommand{\R}{\mathbb{R}}

\newcommand{\BR}{\mathbb{R}}
\newcommand{\BZ}{\mathbb{Z}}

\newcommand{\BH}{\mathbb{H}}

\newcommand{\BS}{\mathbb{S}}

\newcommand{\BV}{\mathbb{V}}

\numberwithin{equation}{section}

\allowdisplaybreaks

\begin{document}
\title{A New Variational Approach to the Sadovskii Vortices}
\author{De Huang}
\address{School of Mathematical Sciences, Peking University, Beijing 100871, China}
\email{dhuang@math.pku.edu.cn}
\author{Jiajun Tong}
\address{Beijing International Center for Mathematical Research, Peking University, Beijing 100871, China}
\email{tongj@bicmr.pku.edu.cn}
\date{\today}

\begin{abstract}
We present a new variational construction of the Sadovskii vortices in the 2-D incompressible Euler equation, which are steadily-translating and touching vortex dipole solutions defined in \cite{ACJSW26}.
Our construction is based on minimizing a scaling-invariant functional in terms of the stream function in the upper half-plane.
We prove existence of its minimizers,
study their regularity, symmetry and monotonicity properties,
and also investigate geometric features of the vorticity supports of the minimizers as well as their boundaries.
These minimizers then give the Sadovskii vortices; in particular, the explicit Lamb--Chaplygin dipole and the Sadovskii vortex patch are covered as special cases.
Over the whole range of parameter, we can show that the vorticity support is simply connected, and its boundary is analytic away from the horizontal axis and meets with the horizontal axis perpendicularly.
In the case of the Sadovskii vortex patch, the geometric characterizations of the patch boundary agree with those in the earlier fixed-point construction in \cite{HT25}.
To achieve these results, we introduce and study an equivalent four-dimensional lifting of our variational problem.
Lastly, we also justify the duality between our stream-function-based variational formulation with the vorticity-based variational formulation in \cite{ACJSW26}.

\end{abstract}
\maketitle

\section{Introduction}
\label{sec: introduction}

Steadily-translating and counter-rotating pairs of vortices are classic and important coherent structures in the study of two-dimensional incompressible inviscid fluids.
A famous example is the Lamb--Chaplygin dipole \cite{Cha03,Lamb1932Hydrodynamics} for the two-dimenional incompressible Euler equation, whose closed form has been known for more than a century.
Another notable example is the Sadovskii vortex patch \cite{Sad71} (also see \cite{Gol62,Chi66}), where a symmetric touching pair of vortex patches with opposite vorticity travels together with constant speed along their symmetry axis.
These vortices not only show up naturally in various model scenarios of realistic fluid motion, such as interaction of vortex structures \cite{vHF89,FvH94,SLF08,CGV16}, flow separation and wake dynamics \cite{Bat56,Che84,For80,For85,Hoc06}, and geophysical flows \cite{LR76,Fli87,HM17}, but also they can serve as building blocks for analytic construction of more complicated solutions to incompressible fluid equations which exhibit singular features of interest, such as small scale creation \cite{CJ22,JYZ25,CZ26,dPJMW26} and non-uniqueness \cite{BCK26}.

In a recent work by Abe--Choi--Jeong--Sim--Woo \cite{ACJSW26}, the term \emph{Sadovskii vortices} was introduced for those steadily-translating and \emph{touching} vortex dipole solutions to the two-dimensional incompressible Euler equation, with their vorticity being bounded, compactly supported, and odd with respect to a symmetry axis; both the Lamb--Chaplygin dipole and the Sadovskii vortex patch belong to this class.
Note that in some literature \cite{FLS17}, the Sadovskii vortices may come with an accompanying vortex sheet; see the clarification in \cite[Section 1.5]{ACJSW26}.
In order to construct such Sadovskii vortices, a variational formulation in terms of the vorticity was proposed in \cite{ACJSW26}, and based on that, their existence was proved and their stability and regularity was studied.
It is worth mentioning that, in an earlier work by Choi--Jeong--Sim \cite{CJS25a}, the Sadovskii vortex patch had been obtained using a different variational form, where partial characterizations of the patch geometry was given.
Besides, in an independent work of the authors' \cite{HT25}, we proved the existence of the Sadovskii vortex patch by a different fixed-point approach, where more refined characterizations of the patch boundary were achieved while no variational property was associated to this solution.
It is not clear whether these different constructions actually coincide as no uniqueness has been established.
Nevertheless, a non-degeneracy result at a specific Sadovskii patch was recently proved in \cite{dPJMW26}.

In this paper, we provide a new variational construction of the Sadovskii vortices based on minimizing a scaling-invariant functional in terms of the stream function in the upper half-plane.
More precisely, the functional $Q_q$ to be minimized (with $q\in [1,+\infty)$) is the ratio between the Dirichlet energy of the  stream function $\phi$ in the upper half-plane and a power-type functional of $\phi$; see \eqref{eqn: half-plane functional E A_q Q_q} and \eqref{eqn: principal problem}.
We prove existence of its minimizers and study their regularity, symmetry and monotonicity properties.
We also establish geometric features of the vorticity supports of the minimizers as well as their boundaries.
In this way, we confirm that all the minimizers are the desired Sadovskii vortices, with their fine geometric characterizations obtained in the meantime.
In particular, our construction covers the explicit Lamb--Chaplygin dipole and the Sadovskii vortex patch as special cases, and the geometric properties we prove for the latter case agree with those established in \cite{HT25}.
To achieve these results, we introduce and study a four-dimensional lifting of our variational problem (see \eqref{eqn: 4D functionals E A_q Q_q}--\eqref{eqn: 4D variational problems no symmetry intro}), which is of independent interest.
Lastly, we show that our variational formulation can be treated as the dual of the vorticity-based variational problem proposed in \cite{ACJSW26}.

\subsection{The variational problems}
\label{sec: variational problems}
Let us start from introducing our variational framework.

Denote $\BH:=\BR\times(0,\infty)$.
For $x\in \BH$, we will use the notation $x = (x_1,x_2)$, where $x_1\in \BR$ and $x_2 >0$.
Let $D_0^{1,2}(\BH)$ be the completion of $C_c^\infty(\BH)$ under the $H^1$-semi-norm.
Take $q\in [1,+\infty)$.
We introduce three functionals for $\phi\in D_0^{1,2}(\BH)$:
\begin{equation}
\label{eqn: half-plane functional E A_q Q_q}
E[\phi]:= \f12\int_\BH|\nabla\phi|^2\,dx,\qquad
A_q[\phi]:=\int_\BH(\phi-x_2)_+^q\,dx,\qquad
Q_q[\phi]:=\frac{E[\phi]}{A_q[\phi]^{2/(q+2)}}.
\end{equation}
It will be shown that $A_q[\phi]<+\infty$ whenever $\phi\in D_0^{1,2}(\BH)$ and $q\in [1,+\infty)$; see Lemma \ref{lem: basic property for D_0 12 and threshold property} below.
When $A_q[\phi]=0$, we simply define $Q_q[\phi]:=+\infty$.
We note that $Q_q$ is designed to be invariant under the scaling $\phi\mapsto t\phi(\cdot/t)$ for all $t>0$; see Lemma \ref{lem: scaling of phi functional}.

Consider the following variational problem
\beq
\label{eqn: principal problem}
\lam_q := \inf_{
\phi\in D_0^{1,2}(\BH)
} Q_q[\phi].
\eeq
In this paper, we will prove for every $q\in [1,+\infty)$ that 
\eqref{eqn: principal problem} has minimizers, and every minimizer gives a Sadovskii vortex in the sense of \cite{ACJSW26}.
In fact, if $\phi\in D_0^{1,2}(\BH)$ is a minimizer, we can formally derive its Euler--Lagrange equation from \eqref{eqn: half-plane functional E A_q Q_q}:
\beq
\label{eqn: Euler-Lagrange phi intro}
-\D_\BH \phi = c_q[\phi]\cdot
\begin{cases}
(\phi - x_2)_+^{q-1}, &\mbox{if\;}q\in(1,+\infty),\\ 
\mathds{1}_{\{\phi - x_2> 0\}},&\mbox{if\;}q = 1,
\end{cases}\quad \mbox{where }
c_q[\phi]:=\frac{2q}{q+2} \cdot \frac{E[\phi]}{A_q[\phi]} > 0.
\eeq
Then we treat $\phi$ as the stream function in $\BH$, and define the corresponding vorticity in $\BH$ as $\om:=-\D_\BH\phi$.
By making odd extensions of both $\phi$ and $\om$ to the whole plane, we will obtain a steadily-translating solution to the incompressible Euler equation in $\BR^2$, which moves towards the positive $x_1$-direction with the unit speed.
More precisely, if we define
\[
u(x) := -\na^\perp(\phi-x_2), \qquad
v(x,t) := u(x-(t,0))+(1,0),\qquad
w(x,t) := \om(x-(t,0)),
\]
then formally $u\cdot \na \om = 0$, so $v = v(x,t)$ and $w = w(x,t)$ form a traveling-wave solution (with constant speed $(1,0)$) to the vorticity form of the two-dimensional incompressible Euler equation
\[
\pa_t w + v\cdot\na w = 0,\quad v = -\na^\perp (-\D)^{-1}w,\quad v\to 0\mbox{ as }|x|\to +\infty.
\]
Furthermore, one can show that $\om$ is bounded and compactly supported, and $\om \geq 0$ in $\BH$; besides, the supports of the opposite vortices in the upper and lower half-planes must touch each other over a segment of positive length along the horizontal axis.
This makes the solution a Sadovskii vortex as is defined in \cite{ACJSW26}.
In view of \eqref{eqn: Euler-Lagrange phi intro}, the case $q=1$ should correspond to the Sadovskii vortex patches (see \cite{CJS25a,HT25}), while the case $q = 2$ should give the Lamb--Chaplygin dipoles.
We will see below that this is indeed true.

Compared with the vorticity-based variational formulation
proposed in \cite{ACJSW26} for constructing the Sadovskii vortices (also see \cite{CJS25a}), this new stream-function-based variational problem \eqref{eqn: principal problem} allows us to directly prove finer characterizations of the resulting translating vortices, especially the geometric properties of their vorticity supports.
To that end, we will need a new variational problem, which is a four-dimensional lifting and reformulation of \eqref{eqn: half-plane functional E A_q Q_q} and \eqref{eqn: principal problem}.


Given a minimizer $\phi$, let us define in $\BH$ that
\beq
F(x_1,x_2):= \f{\phi(x_1,x_2)}{x_2}. 
\label{eqn: def of F in terms of phi intro}
\eeq
This quantity $F$ played a key role in our earlier fixed-point construction of the Sadovskii vortex patch \cite{HT25} (also see its application in our recent construction of rotating vortex patches with corners \cite{HTZ26}), which inspires the study in this paper.
It is convenient when studying the vorticity support in $\BH$ because that is the closure of the super level-set $\{F>1\}$.
At least formally, we can derive from \eqref{eqn: Euler-Lagrange phi intro} that $F$ solves
\beq
\label{eqn: equation for F intro}
- \left(\pa_{x_1}^2 + \pa_{x_2}^2 + \f{2}{x_2}\pa_{x_2}\right) F  = c\cdot
\begin{cases}
x_2^{q-2}(F - 1)_+^{q-1}, &\mbox{if\;}q\in(1,+\infty),\\ 
x_2^{-1}\mathds{1}_{\{F-1> 0\}},&\mbox{if\;}q = 1,
\end{cases}
\quad \mbox{in }\BH.
\eeq
Observe that $(\pa_{x_2}^2 + \f{2}{x_2}\pa_{x_2})$ can be treated as the Laplacian in $\BR^3$ applied to a radially symmetric function, so it is natural to define a four-dimensional lift of $F$ in $\BR^4$
\beqo
\tilde{F}(z_1,z_2,z_3,z_4):=F\big(z_1,|(z_2,z_3,z_4)|\big).
\eeqo
Here and in the rest of this paper, we will use the notations $z:=(z_1,z_2,z_3,z_4)\in \BR^4$, $\hat{z}:=(z_2,z_3,z_4)\in \BR^3$, and $r:=|\hat{z}|$.
For future use, let us denote $\CL \phi:=\tilde{F}$, i.e., $\CL$ is the lifting operator defined (at least formally for the moment) by
\beq
\CL\phi(z_1,\hat{z})
:= \f{1}{|\hat{z}|} \phi(z_1,|\hat{z}|)\quad \mbox{whenever }|\hat{z}|>0.
\label{eqn: def of lifting operator L intro}
\eeq
See Section \ref{sec: F and 4D lift} (and also Theorem \ref{thm: 4D lifting and equivalence}) for its rigorous definition.
From \eqref{eqn: equation for F intro}, we can show that in $\BR^4$, $\tilde{F}$ formally solves
\beq
\label{eqn: 4D E-L equation intro}
-\Delta_{\BR^4} \tilde{F}=c\cdot
\begin{cases}
r^{q-2}\big(\tilde{F}-1\big)_+^{q-1}, &\mbox{if\;}q\in(1,+\infty),\\
r^{-1}
\mathds{1}_{\{\tilde{F}-1> 0\}},&\mbox{if\;}q = 1.
\end{cases}
\eeq
Let us remark that, in the case $q=1$, this equation provides a heuristic explanation for a key result in \cite[Lemma 3.2]{HT25} regarding monotonicity of $F$ in $x_2$.

Motivated by \eqref{eqn: 4D E-L equation intro}, we introduce the following functionals in four dimensions (cf.\;\eqref{eqn: half-plane functional E A_q Q_q}):
\begin{equation}
\label{eqn: 4D functionals E A_q Q_q}
\CE[\tilde{F}]:=\f12 \int_{\BR^4}|\na\tilde{F}|^2\,dz,\quad
\CA_q[\tilde{F}]=\int_{\BR^4}r^{q-2}(\tilde{F}-1)_+^q\,dz,\quad
\CQ_q[\tilde{F}]=\f{\CE[\tilde{F}]}{\CA_q[\tilde{F}]^{2/(q+2)}}.
\end{equation}
Let $D^{1,2}(\BR^4)$ be the completion of $C_c^\infty(\BR^4)$ in the $H^1(\BR^4)$-semi-norm; its elements should also belong to $L^4(\BR^4)$ due to the Sobolev embedding in $\BR^4$.
Define
\begin{align}
\BV := &\;\big\{\tilde{F}\in D^{1,2}(\BR^4):\CA_q[\tilde{F}]<+\infty\big\},\label{eqn: def of V}\\
\BV_{sym}
:= &\;\big\{\tilde{F}\in\BV:\tilde{F}(z_1,\CR\hat z)=\tilde{F}(z_1,\hat z)
\mbox{ for all }\CR\in SO(3)\big\}.\label{eqn: def of V_sym}
\end{align}
The $q$-dependence of these classes is omitted for brevity.
We will consider
(cf.\;\eqref{eqn: principal problem})
\beq
\inf_{\tilde{F}\in\BV_{sym}} \CQ_q[\tilde{F}]
\label{eqn: 4D variational problems intro}
\eeq
as well as its counterpart without the symmetry assumption
\beq
\inf_{\tilde{F}\in\BV} \CQ_q[\tilde{F}].
\label{eqn: 4D variational problems no symmetry intro}
\eeq
It is natural to study them since the formal Euler--Lagrange equation for their minimizers takes the form \eqref{eqn: 4D E-L equation intro}.
We will also show below (see Theorem \ref{thm: 4D lifting and equivalence} and Proposition \ref{prop: isometry properties and equivalence after 4D lifting}) that the lifting operator $\CL$ gives a bijection between $D_0^{1,2}(\BH)$ and $\BV_{sym}$, where $\phi \in D_0^{1,2}(\BH)$ and the corresponding $\tilde{F} = \CL\phi\in \BV_{sym}$ satisfy
\[
\CE[\tilde{F}]=4\pi E[\phi],\qquad \CA_q[\tilde{F}]=4\pi A_q[\phi], \qquad \CQ_q[\tilde{F}] = (4\pi)^{\f{q}{q+2}} Q_q[\phi].
\]
This illustrates the equivalence between \eqref{eqn: principal problem} and \eqref{eqn: 4D variational problems intro}.
What is also convenient about \eqref{eqn: 4D variational problems intro} and \eqref{eqn: 4D variational problems no symmetry intro} is that many classic arguments in the calculus of variations can be applied to study them, such as rearrangement, symmetrization, and polarization,
which greatly facilitates the characterization of geometric properties of the vorticity supports of the resulting solutions, especially when $q\in [1,2]$.
We will see that in Section \ref{sec: variational problem} and Section \ref{sec: geometry}.

\subsection{Main results}
Our first main result is concerned with existence and basic properties of the minimizers of the variational problem \eqref{eqn: principal problem}.

\begin{thm}[Existence and basic properties of the minimizers: Proposition \ref{prop: existence}, Lemma \ref{lem: Euler-Lagrange for phi}, Lemma \ref{lem: properties for phi}]
\label{thm: existence and property}

For every $q\in [1,+\infty)$, the variational problem \eqref{eqn: principal problem} has a minimizer in $D_0^{1,2}(\BH)$, and $\lam_q\in (0,+\infty)$.

Let $\phi\in D_0^{1,2}(\BH)$ be a minimizer of \eqref{eqn: principal problem}.
Then it has the following properties.
\begin{enumerate}
\item
$\phi$ solves the Euler--Lagrange equation \eqref{eqn: Euler-Lagrange phi intro} weakly in $\BH$.

\item
$\phi$ is strictly positive in $\BH$, and it has zero trace along $\{x_2=0\}$.
$|\na \phi(x)|\to 0$ as $|x|\to +\infty$.
Moreover, the set $\{\phi>x_2\}\subset \BH$ is non-empty and bounded.

\item
Let $\om:= -\D_\BH \phi$.
Then $\om$ is bounded and compactly supported in $\overline\BH$.

\end{enumerate}
\end{thm}

The next theorem rigorously establishes the relation between the variational problem \eqref{eqn: principal problem} in $\BH$, and the two variational problems \eqref{eqn: 4D variational problems intro} and \eqref{eqn: 4D variational problems no symmetry intro} in $\BR^4$.

\begin{thm}[The four-dimensional lifting and relation between \eqref{eqn: principal problem}, \eqref{eqn: 4D variational problems intro}, and \eqref{eqn: 4D variational problems no symmetry intro}:
Proposition \ref{prop: isometry properties and equivalence after 4D lifting}, Corollary \ref{cor: equivalence between the 2-D problem and 4-D symmetric lifting}, and Proposition \ref{prop: monotonicity in r}]

\label{thm: 4D lifting and equivalence}

Let $q\in [1,+\infty)$.
There exists a unique continuous linear bijection $\CL$ between $D_0^{1,2}(\BH)$ and $\BV_{sym}$, such that for any $\phi\in D_0^{1,2}(\BH)$, $\CL \phi (z_1,\hat{z}) = \f{1}{|\hat{z}|}\phi(z_1,|\hat{z}|)$ almost everywhere in $\{r>0\}$.
For any $\phi\in D_0^{1,2}(\BH)$ and $\tilde{F} = \CL\phi$, it holds that
\[
\CE[\tilde{F}] =4\pi E[\phi],\qquad
\CA_q[\tilde{F}]=4\pi A_q[\phi],\qquad
\CQ_q[\tilde{F}] = (4\pi)^{\f{q}{q+2}} Q_q[\phi].
\]
As a result, any minimizer $\phi$ of \eqref{eqn: principal problem} defines a minimizer of \eqref{eqn: 4D variational problems intro} by $\tilde{F} := \CL\phi$, and vice versa.
In particular, for any $q\in [1,+\infty)$, the variational problem \eqref{eqn: 4D variational problems intro} has a minimizer, and
\[
\inf_{\tilde{F}\in \BV_{sym}} \CQ_q[\tilde{F}]
= (4\pi)^{\f{q}{q+2}}\lam_q.
\]

For $q\in [1,2]$,
any minimizer of \eqref{eqn: 4D variational problems intro} is also a minimizer of \eqref{eqn: 4D variational problems no symmetry intro}.
Conversely, for $q\in [1,2)$, any minimizer of \eqref{eqn: 4D variational problems no symmetry intro} is a minimizer of \eqref{eqn: 4D variational problems intro}; this is also true for $q = 2$ up to an additional translation in $\BR^4$ due to the translation invariance of $\CQ_2$.

\end{thm}

We will see in the rest of the paper that many regularity, symmetry and monotonicity properties can be established for the minimizers of the four-dimensional variational problem \eqref{eqn: 4D variational problems intro}, which, thanks to Theorem \ref{thm: 4D lifting and equivalence}, then lead to parallel characterizations of the corresponding minimizers $\phi$ of \eqref{eqn: principal problem} as well as their vorticity $\om$.
In the sequel, however, we will only state the results in terms of $\phi$ for sake of simplicity.

\begin{thm}[Regularity, symmetry and monotonicity properties:
Lemma \ref{lem: regularity for F}, Remark \ref{rmk: inverse of L when tilde F is continuous and regularity of phi}, Proposition \ref{prop: symmetry and monotonicity in z_1}, Proposition \ref{prop: monotonicity in r}, and Remark \ref{rmk: monotonicity in r for q=2}]

\label{thm: regularity symmetry monotonicity}

Let $q\in [1,+\infty)$.
Assume that $\phi$ is a minimizer of \eqref{eqn: principal problem}.
It enjoys the following regularity properties:
\begin{enumerate}
\item $\phi$ is bounded in $\BH$.
\item
If $q$ is an odd integer, $\phi\in C^{q-1,\al}_{loc}(\overline{\BH})$ and $\phi\in C^{q,\al}_{loc}(\BH)$ for all $\al\in (0,1)$.
If $q=1$, we additionally have $\phi\in C^{0,\alpha}(\overline{\BH})$ for all $\al\in (0,1)$.

\item
If $q$ is an even integer, $\phi\in C^{q,\al}_{loc}(\overline{\BH})$ for all $\al\in (0,1)$.

\item
If $q$ is not an integer, then
$\phi\in C^{\lfloor q\rfloor,q-\lfloor q\rfloor}_{loc}(\overline{\BH})$ and $\phi\in C^{\lfloor q\rfloor+1,q-\lfloor q\rfloor}_{loc}(\BH)$.
\end{enumerate}

Moreover, up to a translation in the $x_1$-direction, $\phi$ is even in $x_1$ and satisfies $\pa_{x_1} \phi<0$ in $\{x_1>0,\,x_2>0\}$.
When $q\in [1,2]$, we also have $\pa_{x_2} (\phi/x_2)<0$ in $\BH$.
\end{thm}

In the special case $q = 2$, one can even prove a complete classification of the minimizers of \eqref{eqn: principal problem}, which in fact corresponds to the well-known Lamb--Chaplygin dipoles in the upper half-plane.

\begin{thm}[The case $q =2$ gives the Lamb--Chaplygin dipoles: Proposition \ref{prop: q = 2} and Remark \ref{rmk: q=2 and Lamb dipole}]
\label{thm: q=2}

Let $J_0$ and $J_1$ denote the Bessel functions of the first kind of order $0$ and $1$, respectively.
Let $j>0$ be the smallest positive zero of $J_1$.
Define $L:[0,+\infty)\to \BR$ as follows:
\[
L(s):=
\begin{cases}
1-\f{2}{J_0(j)}\cdot \f{J_1(js)}{js}, &\mbox{if~}s\in (0,1),\\ 
s^{-2}, &\mbox{if~}s\in [1,+\infty),
\end{cases}
\]
and $L(0) := \lim_{s\to 0^+} L(s)$.

Let $q = 2$, and let $\phi$ be a minimizer of \eqref{eqn: principal problem}.
Then there exists $a \in \BR$ and $R>0$, such that
\[
\phi(x_1,x_2) = x_2 \cdot L\left(\f{1}{R}\sqrt{(x_1-a)^2+x_2^2}\right).
\]
Hence, an odd extension of $\phi$ to $\BR^2$ gives the stream function of a Lamb--Chaplygin dipole with its vorticity in $\BR^2$ given by
\[
\omega(x_1,x_2) = - \frac{2}{J_0(j)}\cdot \frac{j}{R}\cdot J_1\left(\frac{j}{R}\sqrt{(x_1-a)^2+x_2^2}\right)\cdot\frac{x_2}{\sqrt{(x_1-a)^2+x_2^2}}\cdot \mathds{1}_{B_R((a,0))}.
\]
Conversely, all functions $\phi$ of the above form are minimizers of $Q_2$ over $D_0^{1,2}(\BH)$.
Moreover, $\lam_2 = \sqrt{\pi} j$.
\end{thm}

For a minimizer $\phi\in D_0^{1,2}(\BH)$ of \eqref{eqn: principal problem}, we define
\beq
\Om :=\{x\in\BH:\,\phi(x)>x_2\},\qquad \G := \pa \Om\cap\BH.
\label{eqn: def of Omega and Gamma intro}
\eeq
In the terminology of \cite{CJS25b}, $\Omega$ is called the \emph{vorticity core} of $\om = -\D_\BH \phi$ (yet restricted to $\BH$) in view of \eqref{eqn: Euler-Lagrange phi intro}.
We will call $\G$ the \emph{free boundary} of $\phi$ (or of $\om$).
For convenience, let us also introduce the support of vorticity in $\BH$ (or simply called the \emph{vorticity support}) as
\beq
\supp \om = \overline{\Om} = \overline{\{x\in\BH:\, \phi(x) - x_2>0\}}.
\label{eqn: def of vorticity support}
\eeq
Note that this closure is taken in $\BR^2$, so it may contain points along the horizontal axis.

\begin{thm}[Characterizations of $\Om$ and $\G$: Lemma \ref{lem: simply_connected}, Lemma \ref{lem: axis_touching}, Proposition \ref{prop: Omega_characterization}, Lemma \ref{lem: free boundary as a graph}, Proposition \ref{prop: boundary_characterization}, Proposition \ref{prop:perpendicular_q>1}, Proposition \ref{prop:perpendicular_q=1}]

\label{thm: geometric characterizations}

Let $q\in [1,+\infty)$.
Suppose $\phi\in D_0^{1,2}(\BH)$ is a minimizer of \eqref{eqn: principal problem}, such that it is even with respect to $x_1$ (see Theorem \ref{thm: regularity symmetry monotonicity}).
Let $\Om$ and $\G$ be defined as in \eqref{eqn: def of Omega and Gamma intro}.
They have the following properties.

\begin{enumerate}
\item
There exists $r_*>0$ and a bounded continuous function $l:[0,+\infty)\to [0,+\infty)$, which satisfies $l> 0$ on $[0,r_*)$ while $l\equiv 0$ on $[r_*,+\infty)$,
such that
\begin{align*}
\Om = &\;\big\{(x_1,x_2)\in \BH:\,x_2> 0,\ |x_1|< l(x_2)\big\},\\
\overline{\Om}
= &\; \big\{(x_1,x_2)\in\overline{\BH}:\, 0\leq x_2\leq r_*,\ |x_1|\leq l(x_2)\big\},
\\
\G = &\; \big\{(x_1,x_2)\in\BH:\, 0<x_2\leq r_*,\,|x_1|=l(x_2)\big\}.
\end{align*}
In particular, $\Om$ is simply connected, and it touches the $x_1$-axis in the sense that $\overline{\Om}\cap \{x_2=0\} = [-l_0,l_0]\times \{0\}$ with $l_0:=l(0)>0$.

\item $\na (\phi-x_2)\neq 0$ along $\G$.

\item
$\Gamma$ is locally analytic in $\BH$, so $l = l(x_2)$ is locally analytic in $(0,r_*)$.

\item If $q\in[1,2]$, $l'<0$ on $(0,r_*)$.
As a result, there exists an even function $f:[-l_0,l_0]\to [0,r_*]$, such that $\G=\{(x_1,f(x_1))\in \BH:\, x_1\in (-l_0,l_0)\}$, and $f'(x_1)<0$ for $x_1\in (0,l_0)$.

\item
For any $q\in [1,+\infty)$, we have $l'_+(0) = \lim_{x_2\to 0^+} l'(x_2) = 0$, where $l'_+(0)$ denotes the right derivative of $l$ at $x_2=0$.
This implies that $\G$ meets the $x_1$-axis perpendicularly at $(\pm l_0,0)$.
Moreover,
\begin{itemize}
\item
if $q$ is an odd integer but $q \neq 1$, $l\in C_{loc}^{q-1,\al}([0,r_*))$ for all $\al\in (0,1)$;
\item
if $q$ is an even integer, $l\in C^{q,\al}_{loc}([0,r_*))$ for all $\al\in (0,1)$;
\item
if $q$ is not an integer, $l\in C^{\lfloor q\rfloor,q-\lfloor q\rfloor}_{loc}([0,r_*))$;

\item if $q = 1$, let $f:[-l_0,l_0]\to [0,r_*]$ be defined as above.
Then there exist some constants $C_1>C_2>0$ such that, for $x_1\in(l_0/2,l_0)$,
\[
C_2\ln\left(1+\frac{1}{l_0-x_1}\right)\leq -f'(x_1)\leq C_1\ln\left(1+\frac{1}{l_0-x_1}\right).
\]
\end{itemize}
\end{enumerate}

\begin{rmk}
Combining all the results in the preceding theorems, we can conclude that, for any $q\in [1,+\infty)$, the minimizers $\phi$ found here are indeed the Sadovskii vortices as we explained in Section \ref{sec: variational problems}.
In particular, in the case $q=1$, we obtain the Sadovskii vortex patches, while when $q = 2$, we obtain the Lamb--Chaplygin dipoles (Theorem \ref{thm: q=2}).
\end{rmk}

\begin{rmk}
The characterizations of $\G$ in the case $q = 1$ are the same as those in our earlier fixed-point construction of the Sadovskii vortex patch \cite[Theorem 2.2]{HT25}.
\end{rmk}
\end{thm}

Given that both our variational problem \eqref{eqn: principal problem} 
and the one proposed in \cite{ACJSW26} can be used to construct the Sadovskii vortices, it is natural to ask whether there is some relation between them.
To discuss that, let us briefly introduce the variational formulation in \cite{ACJSW26} that is based on the vorticity $\om$.

Denote $\CG:=(-\Delta_\BH)^{-1}$, i.e., the inverse of the minus Laplacian in $\BH$ with zero Dirichlet boundary condition along $\{x_2 = 0\}$.
For any suitable vorticity $\omega$ on $\BH$, define its kinetic energy $K[\omega]$ and its impulse $\mu[\omega]$ in $\BH$ as
\begin{equation}\label{eq:vorticity_energy_impulse}
K[\omega] := \frac12\int_\BH\omega\CG\omega\,dx,\qquad
\mu[\omega] := \int_\BH x_2\omega\,dx,
\end{equation}
respectively.
We also write $N_p[\omega] := \|\omega\|_{L^p(\BH)}$ for $p\in (1,+\infty]$.
The vorticity variational problem in \cite{ACJSW26} then reads
\begin{equation}\label{eq:omega_variational_problem}
S_p=\sup_{\substack{\omega\ge0\\\mu[\omega]\le1,\, N_p[\omega]\le1}}K[\omega].
\end{equation}
Because of the scaling properties of $K$, $\mu$ and $N_p$ (see \eqref{eq:omega_scaling}), \eqref{eq:omega_variational_problem} admits an equivalent quotient formulation (see \cite[Section 2.3]{ACJSW26})
\begin{equation}\label{eq:omega_variational_quotient} S_p=\sup_{\omega\neq 0,\,\omega\geq 0}
\frac{K[\omega]}{\mu[\omega]^{4(p-1)/(3p-2)}N_p[\omega]^{2p/(3p-2)}}.
\end{equation}
It was proved in \cite{ACJSW26} that the supremum in \eqref{eq:omega_variational_problem} is finite and can be achieved by some $\omega$ with $\mu[\omega]=1$ and $N_p[\omega] = 1$, which also maximizes \eqref{eq:omega_variational_quotient}.

Our last result establishes a duality between the variational problems \eqref{eqn: principal problem} and \eqref{eq:omega_variational_quotient}:
every minimizer of \eqref{eqn: principal problem} corresponds
to a maximizer of \eqref{eq:omega_variational_quotient}, and vice versa.

\begin{thm}[Duality]
\label{thm: duality}
Let $q\in [1,+\infty)$.
Define $p=q/(q-1)$ for $q>1$, and $p= +\infty$ for $q=1$.
Then the two variational problems \eqref{eqn: principal problem} and \eqref{eq:omega_variational_quotient} are equivalent in the following sense.
\begin{enumerate}
\item \label{statement: relation between S_p and lam_q}
It holds that
\[
S_p\cdot \lambda_q= \left(\frac{q+2}{4}\right)^{4/(q+2)}\left(\frac{q+2}{2q}\right)^{2q/(q+2)}.
\]

\item \label{statement: from phi to omega and back}
Suppose that $\phi\in D_0^{1,2}(\BH)$ is a minimizer of \eqref{eqn: principal problem}.
For any $t>0$,
\[
\omega := t\cdot
\begin{cases}
(\phi - x_2)_+^{q-1}, &\mbox{if }q\in(1,+\infty),\\ 
\mathds{1}_{\{\phi - x_2> 0\}},&\mbox{if }q = 1,
\end{cases}
\]
is a maximizer of \eqref{eq:omega_variational_quotient},
and it holds that
\[
\phi
= \frac{3p-2}{4(p-1)} \cdot \f{\mu[\omega]}{K[\omega]}\cdot \CG\omega.
\]

\item \label{statement: from omega to phi and back}
Suppose that $\om$ is a maximizer of \eqref{eq:omega_variational_quotient}.
Then
\[
\phi := \frac{3p-2}{4(p-1)} \cdot \frac{\mu[\omega]}{K[\omega]}\cdot \CG\omega
\]
is a minimizer of \eqref{eqn: principal problem}, and it holds that
\[
\omega = t\cdot
\begin{cases}
(\phi - x_2)_+^{q-1}, &\mbox{if }q\in(1,+\infty),\\ 
\mathds{1}_{\{\phi - x_2> 0\}},&\mbox{if }q = 1,
\end{cases}
\]
where
\[
t := \frac{2q}{q+2}\cdot \frac{E[\phi]}{A_q[\phi]}\cdot \frac{4(p-1)}{3p-2}\cdot \frac{K[\omega]}{\mu[\omega]}.
\]
\end{enumerate}
\begin{rmk}
In fact, in order to prove Theorem \ref{thm: duality} in Section \ref{sec: duality}, we will introduce two new maximization variational problems, namely, \eqref{eq:sup_stream_formulation} in terms of $\phi$ and \eqref{eq:omega_formulation_equivalent} in terms of $\om$.
We will show that they are equivalent to \eqref{eqn: principal problem} and \eqref{eq:omega_variational_quotient}, respectively.
We will then introduce a joint maximization variational problem \eqref{eq:joint_variational} in terms of both $\phi$ and $\om$, such that its two marginal maximization sub-problems with respect to $\om$ and $\phi$ are the two new problems \eqref{eq:sup_stream_formulation} and \eqref{eq:omega_formulation_equivalent} respectively.
This explains why we can call the relation between \eqref{eqn: principal problem} and \eqref{eq:omega_variational_quotient} a duality.
\end{rmk}
\end{thm}

When we were finalizing this manuscript, in mid-October 2026, we learned that Guolin Qin, Young-Jin Sim, and Kwan Woo were working on a project studying the geometry and other properties of the maximizers in the variational family \eqref{eq:omega_variational_problem} proposed in \cite{ACJSW26}.
In fact, their work \cite{QSW26} extends the approach and the results of \cite{ACJSW26}, while ours develops the new variational framework inspired by the quantity $F$ in our earlier work \cite{HT25} (up to an additive constant);
by Theorem \ref{thm: duality}, the two papers are studying the same family of vortices up to scaling.
Similar results are achieved on the characterizations of these vortices.
Both works prove the simple connectedness of $\Om$, the orthogonal contact of $\G$ with the $x_1$-axis, and the symmetry and monotonicity of $\om$ and $\phi$ in the $x_1$-variable.
When $q\in [1,2)$ (or equivalently, $p\in (2,+\infty]$ in their setting), both papers show that $\phi/x_2$ strictly decreases in $x_2$ and that $l'(x_2)<0$ on $(0,r_*)$.
For all $q\in [1,+\infty)$ (i.e., $p\in (1,+\infty]$), we prove local analyticity of $\G$, while they obtain a non-degenerate quadratic tangency at the highest point of $\G$.
In the case $q = 1$ (i.e., $p = \infty$), they prove convexity of the Sadovskii vortex patch and strict positive curvature of $\G$.
They provide geometric characterizations of positive super level-sets of $\om$ and their boundaries when $p\in (2,+\infty)$, concluding that $\om$ attains its maximum at a unique point.
They study how the vortices and their free boundaries vary as the parameter $p$ converges, and identify the limit as $p\to 1^+$ and $p\to 2$.
Besides, they numerically computed these vortices with several different values of parameters, where close agreement is shown between the variational Sadovskii vortex patch and the patch numerically obtained in \cite{HT25}.
We acknowledge that these two works were independently developed.

\subsection{More literature on the variational principle for studying vortices}

The variational principle, tracing back to Lord Kelvin \cite{Tho80} (also see \cite{Arn66,Ben76}), provides a powerful tool for constructing non-trivial vortex solutions that are relative equilibria.
There are two complementary perspectives in the variational framework: the stream function method \cite{FB74,Nor75,AY90,Yan91,Yan95,SVS10} and the vorticity method \cite{FT81,Tur83I,Tur83II,Tur85,Bur88,Bad98,CWZ20,CJS25a,ACJSW26,AJQZ26,JQW26}.
For the strengths, limitations, and connections of these methods, see the literature and the references therein.

The variational principle also naturally relates to stability of the constructed relative equilibria in incompressible inviscid flows.
Stability of steady-state solutions to the two-dimensional incompressible Euler equation has been extensively studied using the variational methods \cite{WP85,Bur05,SV09,CWW19,CW21,Wang25};
stability of non-circular rotating vortex patches were also investigated in \cite{Wan86,Tang87,CJKelvin22}.
In recent years, using the variational methods, substantial progress has been made on stability of steady counter-rotating vortex pairs \cite{BNL13,Bur21} in the two-dimensional incompressible Euler equation, the Lamb dipole \cite{AC22,CJY24,ACJ25,ACJQ26} (also see \cite{LSZ26}), and the Hill's spherical vortex \cite{Hill94} in the three-dimensional incompressible Euler equation \cite{Choi24,Sim25}.
For general Sadovskii vortices, as was mentioned before,
\cite{ACJSW26} proved their stability after developing the vorticity-based variational construction mentioned above.

\subsection{Organization of the paper}
In Section \ref{sec: variational problem}, we study the minimizers of the variational problems \eqref{eqn: principal problem}, \eqref{eqn: 4D variational problems intro}, and \eqref{eqn: 4D variational problems no symmetry intro}, including their existence, regularity, symmetry, and monotonicity properties.
Relation between them will be established.
We will also provide the proofs of Theorem \ref{thm: existence and property}, Theorem \ref{thm: 4D lifting and equivalence}, Theorem \ref{thm: regularity symmetry monotonicity}, and Theorem \ref{thm: q=2}.
Section \ref{sec: geometry} is devoted to investigating geometric properties of the set $\Om = \{\phi>x_2\}$ and the free boundary $\G$, where Theorem \ref{thm: geometric characterizations} will be justified.
In Section \ref{sec: duality}, we prove Theorem \ref{thm: duality}  on the duality between our stream-function-based variational formulation \eqref{eqn: half-plane functional E A_q Q_q} and \eqref{eqn: principal problem}, and the vorticity-based variational formulation \eqref{eq:vorticity_energy_impulse} and \eqref{eq:omega_variational_problem} (and also \eqref{eq:omega_variational_quotient}) proposed in \cite{ACJSW26}.

\subsection*{Disclosure of the AI use}
The authors acknowledge the use of ChatGPT 6 Astra when composing the very first draft, yet based on essential ideas inputted by the authors.
In particular, the quantity $F$ (which was inspired by our earlier paper \cite{HT25}), its four dimensional lifting $\tilde{F}$, the equations \eqref{eqn: equation for F intro} and \eqref{eqn: 4D E-L equation intro}, the variational formulations \eqref{eqn: half-plane functional E A_q Q_q}--\eqref{eqn: principal problem} and \eqref{eqn: 4D functionals E A_q Q_q}--\eqref{eqn: 4D variational problems no symmetry intro}, the rearrangement argument in Section \ref{sec: symmetry and monotonicity}, and the characterizations in the cases $q = 1$ and $q=2$, etc., were all obtained by the authors before interacting with the AI.
The draft was then rewritten and polished by the authors completely.
ChatGPT 6.2 Astra was also used for the final-round checking and proofreading before the release of the paper.
The authors take full responsibility for the mathematical content.

\subsection*{Acknowledgement}
Both authors are partially supported by the National Key R\&D Program of China under the grant No.~2021YFA1001500.
JT is also partially supported by the National Natural Science Foundation of China under the grant NSFC No.~12671253.
He would like to thank Prof.~Juncheng Wei, Prof.~Kelei Wang, and Prof.~Yifu Zhou for helpful discussions.

\section{Minimizers of the Variational Problems}
\label{sec: variational problem}

\subsection{Minimizers of the functional $Q_q$}
Let $q\in [1,+\infty)$ and let the functionals $E$, $A_q$, and $Q_q$ be defined as in \eqref{eqn: half-plane functional E A_q Q_q}.
In this part, we shall study the existence of minimizers of the variational problem \eqref{eqn: principal problem} and also their properties.

We start from proving some general properties of elements in $D_0^{1,2}(\BH)$.

\begin{lem}
\label{lem: basic property for D_0 12 and threshold property}
Assume $\phi\in D_0^{1,2}(\BH)$ and $\th >0$.
\begin{enumerate}
\item It holds that
\beq
\label{eqn: Hardy inequality in H}
\int_\BH \frac{\phi^2}{x_2^2}\,dx \leq 4\int_\BH|\pa_{x_2} \phi|^2\,dx.
\eeq

\item $\phi$ has zero trace along $\{x_2 = 0\}$.

\item If we denote $D_\th:=\{x\in \BH:\, \phi(x)> \th x_2\}$, then $|D_\th|\leq 8\th^{-2}E[\phi]$, where $|D_\th|$ denotes the Lebesgue measure of $D_\th$.
\item
For every $q\in [1,+\infty)$, there is a positive constant $C_q<+ \infty$ only depending on $q$, such that
\beq
\label{eq:threshold}
\int_\BH(\phi-\theta x_2)_+^q\,dx
\leq C_q\theta^{-2}E[\phi]^{(q+2)/2}.
\eeq
As a result, $A_q[\phi]<+\infty$.
\end{enumerate}
Consequently, $\lam_q\in (0, +\infty)$, where $\lam_q$ was defined in \eqref{eqn: principal problem}.

\begin{proof}
The inequality \eqref{eqn: Hardy inequality in H} follows from the Hardy's inequality in one dimension.
Indeed, for any $\phi\in C_c^\infty(\BH)$,
\begin{align*}
\int_\BH \frac{\phi^2}{x_2^2}\,dx
= &\;\int_\BR \left\|\f{1}{x_2} \phi(x_1,x_2)\right\|_{L^2_{x_2}(0,+\infty)}^2\,dx_1\\
\leq &\; \int_\BR \left(2 \|\pa_{x_2}\phi(x_1,x_2)\|_{L^2_{x_2}(0,+\infty)}\right)^2\,dx_1
= 4\int_\BH|\pa_{x_2} \phi|^2\,dx.
\end{align*}
This naturally extends to any $\phi\in D_0^{1,2}(\BH)$.
This proves \eqref{eqn: Hardy inequality in H}.
As a result, for any $\phi\in D_0^{1,2}(\BH)$ and $\{\phi_n\}_{n=1}^\infty \subset C_c^\infty(\BH)$ that satisfies $\|\na(\phi-\phi_n)\|_{L^2(\BH)}\to 0$ as $n\to +\infty$, it also holds that $\phi_n$ converges to $\phi$ in $H^1(B_R(0)\cap\BH)$ for any $R>0$.
Hence, the trace of $\phi$ along $\{x_2=0\}$ is well-defined, and it should be zero.

Also by \eqref{eqn: Hardy inequality in H},
\[
|D_\th|\leq \th^{-2} \int_\BH \frac{\phi^2}{x_2^2}\,dx
\leq 4\th^{-2} \int_\BH|\pa_{x_2} \phi|^2\,dx
\leq 8\th^{-2}E[\phi],
\]
and moreover,
\begin{align*}
\int_\BH|\nabla (\phi-\theta x_2)_+ |^2 \,dx
= &\;
\int_{D_\th} |\na (\phi-\theta x_2)|^2 \,dx\\
\leq &\;
2\int_{D_\th} |\na \phi|^2 +\theta^2 \,dx
\leq 4E[\phi]+2\theta^2|D_\th|\leq 20E[\phi].
\end{align*}

To prove \eqref{eq:threshold}, we first assume that $\phi\in C_c^\infty(\BH)$ and we identify $(\phi-\theta x_2)_+$ with its zero extension on $\BR^2$.
If $q\in [2,\infty)$, we use the Sobolev inequality and the H\"{o}lder's inequality to find that
\begin{equation}
\label{eq:finite-support-sobolev}
\big\|(\phi-\theta x_2)_+\big\|_{L^q(\BR^2)}
\leq C_q \big\|\na (\phi-\theta x_2)_+\big\|_{L^{2q/(q+2)}(\BR^2)}
\leq C_q |D_\th|^{1/q} \big\|\na (\phi-\theta x_2)_+ \big\|_{L^2(\BR^2)}.
\end{equation}
If $q\in [1,2)$, we use the H\"{o}lder's inequality and \eqref{eq:finite-support-sobolev} with $q = 2$ to obtain that
\[
\big\|(\phi-\theta x_2)_+\big\|_{L^q(\BR^2)}
\leq |D_\th|^{\f{1}{q}-\f{1}{2}}\big\|(\phi-\theta x_2)_+\big\|_{L^2(\BR^2)}
\leq C |D_\th|^{1/q} \big\|\na (\phi-\theta x_2)_+\big\|_{L^2(\BR^2)}.
\]
Combining these estimates with preceding inequalities, we conclude that in either case,
\[
\big\|(\phi-\theta x_2)_+\big\|_{L^q(\BR^2)}^q
\leq C_q |D_\th| \big\|\na (\phi-\theta x_2)_+\big\|_{L^2(\BR^2)}^q
\leq C_q \th^{-2} E[\phi]^{(q+2)/2},
\]
which proves \eqref{eq:threshold} when $\phi\in C_c^\infty(\BH)$.
By approximation, the same inequality also holds for general $\phi\in D_0^{1,2}(\BH)$.
Taking $\th = 1$ in \eqref{eq:threshold} and using the fact $E[\phi]<+\infty$ yields that $A_q[\phi]<+\infty$.

Finally, \eqref{eq:threshold} implies that $\lam_q > 0$, while $\lam_q < +\infty$ is trivial.
\end{proof}
\end{lem}

We will need some tightness estimates when proving the existence of minimizers of \eqref{eqn: principal problem}.
\begin{lem}
\label{lem:tightness}
Suppose $\phi\in D_0^{1,2}(\BH)$ satisfies $E[\phi]\leq 1$, and that $\phi = \phi(x_1,x_2)$ is non-negative, even in $x_1$ and non-increasing in $|x_1|$.
Let $q\in [1,+\infty)$.
\begin{enumerate}
\item
For any $\d\in (0,1)$,
\beq
\int_{\{x_2<\d\}}(\phi-x_2)_+^q\,dx  \leq C_q\d,
\label{eq:axis-tightness}
\eeq
where $C_q$ depends on $q$.

\item For any $R>0$,
\beq
\label{eq:radial-tightness}
\int_{\{x_2>R\}}(\phi-x_2)_+^q\,dx \leq C_q R^{-2},
\eeq
where $C_q$ depends on $q$.

\item For any $0<\d < R<+\infty$, there exists a constant $C_*>0$ depending only on $\d$ and $R$, such that $(\phi-x_2)_+ = 0$ on $\{|x_1|\geq C_*\}\times [\d,R]$.
\end{enumerate}

\begin{proof}
For convenience, we denote $\va_1:=(\phi-x_2)_+$ and $\va_2:=(\phi-x_2/2)_+$.

First, for any $\d>0$,
\beq
\int_{\{x_2<\d\}}\va_1^2\,dx
\leq \d^2\int_\BH \f{\phi^2}{x_2^2}\,dx
\leq 8\d^2.
\label{eq:axis-tightness prelim}
\eeq
If $q\leq 2$, by the H\"older's inequality and Lemma \ref{lem: basic property for D_0 12 and threshold property},
\[
\int_{\{x_2<\d\}}\va_1^q\,dx
\leq |\{\va_1>0\}|^{(2-q)/2} \left(\int_{\{x_2<\d\}}\va_1^2\,dx\right)^{q/2} \leq 8\d^q.
\]
If $q>2$, we use \eqref{eq:axis-tightness prelim}, the interpolation inequality, and Lemma \ref{lem: basic property for D_0 12 and threshold property} (with $q$ there replaced by $2q$) to derive that
\[
\int_{\{x_2<\d\}}\va_1^q\,dx
\leq \left(\int_{\{x_2<\d\}}\va_1^2\,dx\right)^{\f{q}{2(q-1)}}
\left(\int_\BH \va_1^{2q}\,dx\right)^{\f{q-2}{2(q-1)}}
\leq \big(8\d^2\big)^{\f{q}{2(q-1)}} C_{2q}^{\f{q-2}{2(q-1)}}
\leq C_q \d^{\f{q}{q-1}}.
\]
Hence, for $\d\in (0,1)$, \eqref{eq:axis-tightness} holds.

To prove the second statement, we observe that on $\{\va_1>0\}\cap \{x_2>R\}$, one has $\phi>x_2>R$, $\phi\leq 2\va_2$, and $\va_1\leq \va_2$.
Hence,
\[
\int_{\{x_2>R\}}\va_1^q\,dx
\leq R^{-2}\int_\BH\phi^2 \va_1^q\,dx
\leq 4R^{-2}\int_\BH \va_2^{q+2}\,dx \leq C_q R^{-2}.
\]
In the last inequality, we applied Lemma \ref{lem: basic property for D_0 12 and threshold property} (with $q$ there replaced by $q+2$).

Finally, for fixed $0<\delta<R<+\infty$, let us denote $I:=[\delta/2,2R]$.
For $x_1>0$, the monotonicity in $x_1$ gives that
\[
\phi(x_1,x_2)
\leq \f{2}{x_1}\int_{x_1/2}^{x_1}\phi(y_1,x_2)\,dy_1
=: \r(x_1,x_2).
\]
By the Cauchy--Schwarz inequality and Lemma \ref{lem: basic property for D_0 12 and threshold property},
\begin{align*}
\int_I |\r(x_1,x_2)|^2 \,dx_2
\leq &\; \f{2}{x_1}
\int_{x_1/2}^{x_1}\|\phi(y_1,x_2)\|_{L_{x_2}^2(I)}^2 \,dy_1
\\
\leq &\; \f{2}{x_1}\cdot (2R)^2
\int_{[x_1/2,x_1]\times I} \f{\phi^2}{x_2^2} \,dx
\leq \f{8R^2}{x_1}\cdot 8E[\phi],
\end{align*}
and 
\begin{align*}
\int_I |\pa_{x_2}\r(x_1,x_2)|^2 \,dx_2
\leq &\; \f{2}{x_1}
\int_{x_1/2}^{x_1}\| \pa_{x_2}\phi(y_1,x_2)\|_{L^2(I)}^2 \,dy_1
\leq \f{4}{x_1}E[\phi].
\end{align*}
Therefore, $\|\r(x_1,\cdot)\|_{H^1(I)}^2\leq C(1+R^2)x_1^{-1}$.
Then the embedding $H^1(I)\hookrightarrow C^0(I)$ in one dimension gives $\phi(x_1,x_2)\le C_{\delta,R}x_1^{-1/2}$ for all $x_2\in [\d, R]$.
Hence, there exists some $C_*>0$ that depends only on $\d$ and $R$, such that for all $|x_1|\geq C_*$ and $x_2\in [\d,R]$, $\phi(x_1,x_2)\leq \d\leq x_2$, which proves the last claim.
\end{proof}
\end{lem}

The following properties of the functionals $E$, $A_q$ and $Q_q$ are straightforward.
\begin{lem}\label{lem: scaling of phi functional}
Let $\phi\in D_0^{1,2}(\BH)$.
For $a\in \BR$ and $t>0$, denote $\phi_{a,t}(x):=t\phi((x-(a,0))/t)$.
Then
\[ 
E[\phi_{a,t}]=t^2E[\phi],\qquad
A_q[\phi_{a,t}]=t^{q+2}A_q[\phi],\qquad
Q_q[\phi_{a,t}]=Q_q[\phi].
\] 
The last equality should be understood as follows: when $Q_q[\phi] = +\infty$, $Q_q[\phi_{a,t}] = +\infty$, and vice versa.
\begin{proof}
It follows from a simple change of variable.
\end{proof}
\end{lem}

Now we are ready to show the existence of minimizers of \eqref{eqn: principal problem}.

\begin{prop}
\label{prop: existence}
For every $q\in [1,+\infty)$, the functional $Q_q$ defined in \eqref{eqn: half-plane functional E A_q Q_q} has a minimizer in $D_0^{1,2}(\BH)$ that attains $\lam_q$.
Here $\lam_q$ was defined in \eqref{eqn: principal problem}.

\begin{proof}
Fix $q\in [1,+\infty)$.
Denote $L_q:=\sup_{E[\phi]=1}A_q[\phi]$.
Lemma \ref{lem: basic property for D_0 12 and threshold property} gives that $L_q\in (0,\infty)$, and by the scaling properties in Lemma \ref{lem: scaling of phi functional}, $\lam_q=L_q^{-2/(q+2)}$.
Take a maximizing sequence $\{\phi_n\}_{n=1}^\infty \subset D_0^{1,2}(\BH)$.
Without loss of generality, we may assume that $\phi_n$ is non-negative on $\BH$, even in $x_1$, and non-increasing in $|x_1|$.
Indeed, given a general maximizing sequence $\{\va_{0,n}\}_{n=1}^\infty \subset D_0^{1,2}(\BH)$, we can always take their positive parts $(\va_{0,n})_+$, and then perform a Steiner rearrangement in $x_1$ to obtain a new sequence $\{\va_n\}_{n=1}^\infty$.
It is clear that $A_q[\va_n] = A_q[\va_{0,n}]$, while $E[\va_n]\leq E[\va_{0,n}] = 1$ thanks to the P\'olya--Szeg\"{o} inequality \cite{PS51}.
In view of Lemma \ref{lem: scaling of phi functional}, if we take $t_n :=E[\va_n]^{-1/2} \geq 1$ and define $\phi_n(x) := t_n \va_n(x/t_n)$, then $E[\phi_n] = 1$
and $A_q[\phi_n] \geq A_q[\va_n]$.
This gives a desired maximizing sequence $\{\phi_n\}_{n = 1}^\infty$ which are non-negative on $\BH$, even in $x_1$, and non-increasing in $|x_1|$.

For any $a_1<a_2$ and $0<b_1<b_2<\infty$, Lemma \ref{lem: basic property for D_0 12 and threshold property} together with the fact $E[\phi_n] = 1$ implies that
\[
\int_{[a_1,a_2]\times [b_1,b_2]} \phi_n^2 \,dx
\leq b_2^2 \int_{[a_1,a_2]\times [b_1,b_2]} \f{\phi_n^2}{x_2^2} \,dx
\leq 8b_2^2.
\]
Hence, $\{\phi_n\}_{n=1}^\infty$ is uniformly bounded in $H^1([a_1,a_2]\times [b_1,b_2])$ for any $a_1<a_2$ and $0<b_1<b_2<\infty$.
Recall that $q\in [1,+\infty)$.
By the Banach--Alaoglu theorem and the compact embedding $H^1 \mathrel{\overset{\scriptscriptstyle c}{\hookrightarrow}} L^q$ on any bounded rectangles, there exists a subsequence, which we assume to be $\{\phi_n\}_{n=1}^\infty$ itself, such that it converges weakly to $\phi$ in $D_0^{1,2}(\BH)$, and converges strongly in $L^q_{loc}(\BH)$, and converges also almost everywhere on $\BH$.
By the weak lower semi-continuity, $E[\phi]\leq 1$.
It is also clear that $\phi$ is non-negative on $\BH$, even in $x_1$ and non-increasing in $|x_1|$.

We claim that $A_q[\phi_n]\to A_q[\phi]$ as $n\to +\infty$.
Indeed, since $E[\phi_n] = 1$ and $E[\phi] \leq 1$, thanks to Lemma \ref{lem:tightness}, for any $\e>0$, there exist $\d\in (0,1)$, $R>1$ and $C_*>0$, which all depend on $q$ and $\e$ but not on $n$, such that
\[
\int_{\BH\setminus [-C_*,C_*]\times [\d,R]} (\phi_n-x_2)_+^q\,dx
\leq \e
\]
for all $n\in \BZ_+$, and the same estimate also holds if $\phi_n$ is replaced by $\phi$.
On $[-C_*,C_*]\times [\d,R]$, the argument in the previous paragraph implies that
\[
\lim_{n\to +\infty} \int_{[-C_*,C_*]\times [\d,R]} (\phi_n-x_2)_+^q\,dx
= \int_{[-C_*,C_*]\times [\d,R]} (\phi-x_2)_+^q\,dx.
\]
Combining these facts, we proved the claimed convergence, which implies $A_q[\phi] = L_q$.

If $E[\phi] = 1$, $\phi\in D_0^{1,2}(\BH)$ is a maximizer of $\sup_{E[\phi]=1}A_q[\phi]$, and it is thus a minimizer of  \eqref{eqn: principal problem}.
It is non-negative on $\BH$, even in $x_1$ and non-increasing in $|x_1|$.
If $E[\phi]<1$, we consider $\phi_t(x): = t\phi(x/t)$ with $t = E[\phi]^{-1/2}>1$.
By Lemma \ref{lem: scaling of phi functional}, it satisfies $E[\phi_t] = 1$ but $A_q[\phi_t] = t^{q+2}L_q > L_q$, which contradicts the definition of $L_q$.
\end{proof}
\end{prop}

We can further justify the Euler--Lagrange equation for the minimizers.

\begin{lem}
\label{lem: Euler-Lagrange for phi}
Let $\phi\in D_0^{1,2}(\BH)$ be a minimizer of \eqref{eqn: principal problem}.
Then $\phi$ solves
\beq
\label{eqn: Euler-Lagrange for phi}
-\Delta_\BH \phi = c_q[\phi]\cdot
\begin{cases}
(\phi - x_2)_+^{q-1}, &\mbox{if\;}q\in(1,+\infty),\\ 
\mathds{1}_{\{\phi - x_2> 0\}},&\mbox{if\;}q = 1,
\end{cases}
\eeq
weakly in $\BH$,
where
\beq
c_{q}[\phi] := \frac{2q}{q+2} \cdot \frac{E[\phi]}{A_q[\phi]}.
\label{eqn: constant c}
\eeq
When $q=1$, the set $\{\phi=x_2\}$ has zero Lebesgue measure.

\begin{proof}
When $q>1$, we take the first variation of $Q_q$ at $\phi$ to yield that, for any $h\in C_c^\infty(\BH)$, 
\[
\f{\d E}{\d \phi}[h] - \f{2}{q+2}\cdot \f{E[\phi]}{A_q[\phi]} \cdot \f{\d A_q}{\d \phi}[h] = 0.
\]
Then \eqref{eqn: Euler-Lagrange for phi} follows from the calculation
\[
\f{\d E}{\d \phi}[h] = \int_\BH \na \phi \cdot \na h\,dx,
\qquad
\f{\d A_q}{\d \phi}[h]=q\int_\BH (\phi-x_2)_+^{q-1}\cdot h\,dx.
\]

When $q=1$, we instead take the one-sided directional derivative in the direction of $h\in C_c^\infty(\BH)$ and obtain that
\beq
\f{\d E}{\d \phi}[h] - \f{2}{q+2}\cdot \f{E[\phi]}{A_q[\phi]} \cdot (A_1)_+'[\phi;h] \geq 0,
\label{eqn: one-sided directional derivative prelim}
\eeq
where
\beq
(A_1)_+'[\phi;h] := \lim_{\e\to 0^+} \f{A_1[\phi+\e h]-A_1[\phi]}{\e}
=
\int_{\{\phi>x_2\}}h\,dx +\int_{\{\phi=x_2\}}h_+\,dx.
\label{eqn: 1st variation of A_q when q is 1}
\eeq
Hence,
for any $h\in C_c^\infty(\BH)$,
\begin{align*}
0 \leq &\; \left(\f{\d E}{\d \phi}[h] + \f{\d E}{\d \phi}[-h]\right) - \f{2}{q+2}\cdot \f{E[\phi]}{A_q[\phi]} \Big((A_1)_+'[\phi;h]+ (A_1)_+'[\phi;-h]\Big),
\\
= &\; 0 - \f{2}{q+2}\cdot \f{E[\phi]}{A_q[\phi]} \left(0+ \int_{\{\phi=x_2\}}h_+\,dx + \int_{\{\phi=x_2\}}(-h)_+\,dx \right)
\\
= &\; - \f{2}{q+2}\cdot \f{E[\phi]}{A_q[\phi]}  \int_{\{\phi=x_2\}}|h|\,dx.
\end{align*}
Since this holds for arbitrary $h\in C_c^\infty(\BH)$, the set $\{\phi=x_2\}$ must have zero Lebesgue measure.
Combining this with \eqref{eqn: one-sided directional derivative prelim} and \eqref{eqn: 1st variation of A_q when q is 1} and taking the smooth test function to be $\pm h$, we immediately obtain \eqref{eqn: Euler-Lagrange for phi} in the case $q=1$.
\end{proof}
\end{lem}

In the next lemma, we establish some basic properties of the minimizers.

\begin{lem}
\label{lem: properties for phi}
A minimizer $\phi\in D_0^{1,2}(\BH)$ of \eqref{eqn: principal problem} has the following properties:
\begin{enumerate}
\item
$\phi$ is strictly positive in $\BH$, and it has zero trace along $\{x_2=0\}$.

\item
Let $\tilde{\phi}$ be the odd extension of $\phi$ to the whole plane.
Then
$\tilde{\phi}\in C^{1,\al}_{loc}(\BR^2)$ for every $\al\in (0,1)$, and $|\na \tilde{\phi}(x)|\to 0$ as $|x|\to +\infty$.

\item The set $\Om=\{\phi>x_2\}\subset \BH$ is non-empty and bounded.
If we define the corresponding vorticity as
\[
\om(x) := c_q[\phi]\cdot
\begin{cases}
(\phi - x_2)_+^{q-1}, &\mbox{if }q\in(1,+\infty),\\ 
\mathds{1}_{\{\phi - x_2> 0\}},&\mbox{if }q = 1,
\end{cases}
\]
Then $\om$ is bounded, non-negative and compactly supported in $\overline\BH$.
\end{enumerate}

\begin{proof}
That $\phi$ has zero trace along $\{x_2 = 0\}$ follows from Lemma \ref{lem: basic property for D_0 12 and threshold property}.

Let $\phi_+$ denote the positive part of $\phi$.
It is not difficult to find that $E[\phi_+]\leq E[\phi]$ and $A_q[\phi] = A_q[\phi_+]$, since $(\phi-x_2)_+ = (\phi_+-x_2)_+$.
By the minimality of $\phi$, $E[\phi_+] = E[\phi]$ must hold, which implies $\phi\geq 0$ almost everywhere in $\BH$.

Let $\om$ be defined as above.
For convenience, let us also make an odd extension of $\om$ to the whole plane $\BR^2$, denoted by $\tilde{\om}$.
By Lemma \ref{lem: basic property for D_0 12 and threshold property}, $\tilde{\om} \in L^p(\BR^2)$ for all $p\in [1,+\infty)$.

We claim that $-\D \tilde{\phi} = \tilde{\om}$ holds weakly in $\BR^2$, where $\tilde{\phi}$ is the odd extension of $\phi$ to the whole plane.
Indeed, for any $\eta\in C^\infty_c(\BR^2)$,
\[
\int_{\BR^2}\tilde{\om}\eta\,dx =
\int_{\BH}\om(x)\big(\eta(x_1,x_2)-\eta(x_1,-x_2)\big)\,dx.
\]
Define $\zeta(x_1,x_2) := \eta(x_1,x_2)-\eta(x_1,-x_2)$ in $\overline{\BH}$.
Let $\varrho\in C^\infty(\BR)$ be a smooth cutoff function on $\BR$, such that $\varrho\in [0,1]$ on $\BR$, $\varrho\equiv 0$ on $(-\infty,1/2]$, $\varrho\equiv 1$ on $[1,+\infty)$, and $\sup_\BR |\varrho'| \leq C$ for some universal constant $C>0$.
For $\e>0$, denote $\varrho_\e(x): = \varrho(x/\e)$.
Then by the dominated convergence theorem and Lemma \ref{lem: Euler-Lagrange for phi},
\begin{align*}
\int_{\BR^2}\tilde{\om}\eta\,dx
= &\;
\int_{\BH}\om \zeta \,dx
= \lim_{\e\to 0^+}\int_{\BH} \om\,\varrho_\e(x_2) \zeta \,dx
=
\lim_{\e\to 0^+}\int_{\BH} \na \phi \cdot \na\big(\varrho_\e(x_2)\zeta\big)\,dx
\\
= &\;
\int_{\BH} \na \phi \cdot \na \zeta\,dx
+
\lim_{\e\to 0^+}\int_{\BH} \pa_{x_2} \phi\, \varrho_\e'(x_2) \zeta\,dx.
\end{align*}
The last limit vanishes because $\na \phi\in L^2(\BH)$, $|\varrho_\e'\zeta|\leq C$, and $\varrho_\e'\zeta$ is only supported in $\supp\zeta\cap \{x_2\in [0,\e]\}$.
Therefore,
\begin{align*}
\int_{\BR^2}\tilde{\om}\eta\,dx
=
\int_{\BR^2} \na \tilde{\phi} \cdot \na \eta\,dx,
\end{align*}
which proves the claim.

By the elliptic regularity theory, $\tilde{\phi}\in C^{1,\al}_{loc}(\BR^2)$ for every $\al\in (0,1)$, since $\tilde{\om}\in L^p(\BR^2)$ for all $p\in [1,+\infty)$.
This proves that $\phi \in C^{1,\al}_{loc}(\overline{\BH})$.
The strict positivity of $\phi$ in $\BH$ follows from the strong maximum principle \cite[Theorem 8.19]{GT01} as well as its non-negativity proved above.

Now fix $p>2$.
By virtue of the interior elliptic estimates \cite[Theorem 9.11]{GT01}, for any $x\in \BR^2$,
\beq
\sup_{B_1(x)}\big|\na\tilde{\phi}\big|
\leq C_p\left(
\big\|\na\tilde{\phi}\big\|_{L^2(B_2(x))}+\|\tilde{\om}\|_{L^p(B_2(x))}\right).
\label{eqn: interior Lipschitz estimate for phi}
\eeq
Since $\na \tilde{\phi}\in L^2(\BR^2)$ and $\tilde{\om}\in L^p(\BR^2)$,
$|\na \tilde{\phi}(x)|\to 0$ as $|x|\to +\infty$,
which implies that $|\na \phi(x)|\to 0$ as $|x|\to +\infty$.
In particular, there exists $R>0$ which depends on $\phi$ and $\om$, such that $|\na \tilde{\phi}(x)|< 1/2$ whenever $x\in \BR^2\setminus B_R(0)$.
In view of
\[
\phi(x_1,x_2)-x_2 = \int_0^{x_2}\pa_{x_2}\phi(x_1,s) - 1\,ds,
\]
this implies that the set $\Om=\{\phi > x_2\}$ is bounded.
On the other hand, the set $\Om$ must be non-empty, since otherwise $A_q[\phi] = 0$.
It then follows that $\om$ is bounded and compactly supported in $\overline{\BH}$.
\end{proof}
\end{lem}

\subsection{The four-dimensional lifting and minimizers of the functional $\CQ_q$ in $\BV_{sym}$}
\label{sec: F and 4D lift}

Recall that $q\in [1,+\infty)$, and the functional $\CE$, $\CA_q$, and $\CQ_q$ are defined in \eqref{eqn: 4D functionals E A_q Q_q}.
The function spaces $\BV$ and $\BV_{sym}$ are defined in \eqref{eqn: def of V} and \eqref{eqn: def of V_sym}, respectively.
In this part, we shall study the four-dimensional variational problem \eqref{eqn: 4D variational problems intro} which assumes the radial symmetry in the last three dimensions.
Its equivalence with \eqref{eqn: principal problem} will also be established.

Recall that the lifting operator $\CL$ was introduced only formally in \eqref{eqn: def of lifting operator L intro}.
Now let us define it rigorously.
First, for $\phi\in C^\infty_c(\BH)$, i.e., $\phi$ is smooth in $\BH$ with $\overline{\{\phi>0\}}\subset \BH$ being compact, we define $\CL \phi:\BR^4 \to \BR$ by
\beq
\CL \phi(z_1,\hat{z}):=
\begin{cases}
\f{1}{|\hat{z}|}\phi(z_1,|\hat{z}|)&\mbox{if }|\hat{z}| >0,\\
0&\mbox{if }\hat{z} = 0.
\end{cases}
\label{eqn: def of lifting operator L}
\eeq
In the next lemma, we will show that $\CL$ can be naturally extended to become a linear isometry (up to a multiplicative constant) between $D_0^{1,2}(\BH)$ and $\BV_{sym}$.
As a result, equivalence between the variational problems \eqref{eqn: principal problem} and \eqref{eqn: 4D variational problems intro} can also be established.

\begin{prop}
\label{prop: isometry properties and equivalence after 4D lifting}
Assume that $q\in [1,+\infty)$.
Let the lifting operator $\CL$ be defined on $C_c^\infty(\BH)$ as in \eqref{eqn: def of lifting operator L}.
\begin{enumerate}

\item $\CL$ can be uniquely extended to a continuous linear mapping from $D_0^{1,2}(\BH)$ to $\BV_{sym}$, which is still denoted by $\CL$.
For any $\phi\in D_0^{1,2}(\BH)$ and $\tilde{F}:=\CL \phi \in \BV_{sym}$, we have
\beq
\CE[\tilde{F}] =4\pi E[\phi],\qquad
\CA_q[\tilde{F}]=4\pi A_q[\phi],\qquad
\CQ_q[\tilde{F}] = (4\pi)^{\f{q}{q+2}} Q_q[\phi],
\label{eqn: relation between the functionals for phi and for tilde F}
\eeq
and $\tilde{F}(z_1,\hat{z}) = \f{1}{|\hat{z}|}\phi(z_1,|\hat{z}|)$ almost everywhere in $\{r>0\}$.
\item For any $\tilde{F}\in \BV_{sym}$, there exists a unique $\phi\in D_0^{1,2}(\BH)$, such that $\tilde{F} =\CL\phi$.
This $\phi$ can be represented by
\beq
\phi(x_1,x_2)=\f{x_2}{|\BS^2|}\int_{\BS^2} \tilde{F}(x_1,x_2\xi)\,d\xi,\quad (x_1,x_2)\in \BH.
\label{eqn: formula for L inverse}
\eeq

\end{enumerate}
As a result, $\CL$ is a linear isometry (up to a multiplicative constant) between $D_0^{1,2}(\BH)$ and $\BV_{sym}$.

\begin{proof}
Given $\phi\in C^\infty_c(\BH)$,
we have $\tilde{F} = \CL \phi \in C_c^\infty(\BR^4)$ by the definition of $\CL$.
We calculate that
\begin{align*}
\int_{\BR^4} |\na \tilde{F}(z)|^2\,dz
= &\; \int_\BR \int_{\BS^2} \int_0^\infty \left( |\pa_{z_1} \tilde{F}(z_1,r,0,0)|^2 + |\pa_{r} \tilde{F}(z_1,r,0,0)|^2\right)\cdot r^2\,dr \, d\xi \,dz_1
\\
= &\; 4\pi \int_\BR \int_0^\infty |\pa_{z_1} \phi(z_1,r)|^2 + \f{|r\pa_{x_2}\phi(z_1,r)-\phi(z_1,r)|^2}{r^2}\,dr \,dz_1
\\
= &\; 4\pi \int_\BH |\na \phi|^2 -\f{2}{x_2} \pa_{x_2}\phi \cdot \phi + \f{1}{x_2^2}\phi^2\,dx
\\
= &\; 4\pi \int_\BH |\na \phi|^2\,dx - 4\pi \int_\BH \pa_{x_2}\left(\f{1}{x_2} \phi^2\right) dx
=4\pi \int_\BH |\na \phi|^2\,dx.
\end{align*}
In other words, $\CE[\tilde{F}] =4\pi E[\phi]$, which is an isometry property of $\CL$ (up to a multiplicative constant) from $C_c^\infty(\BH)$ to its image.

Note that the norms on $D_0^{1,2}(\BH)$ and $\BV_{sym}$ are given by $(2E[\cdot])^{1/2}$ and $(2\CE[\cdot])^{1/2}$, respectively.
By a standard density argument, $\CL$ can be uniquely extended to the whole $D_0^{1,2}(\BH)$ as a continuous linear mapping from $D_0^{1,2}(\BH)$ to $\BV_{sym}$, such that $\CE[\tilde{F}] =4\pi E[\phi]$ for any $\phi\in D_0^{1,2}(\BH)$ and $\tilde{F}:=\CL \phi$.
To show that $\tilde{F}(z_1,\hat{z}) = \f{1}{|\hat{z}|}\phi(z_1,|\hat{z}|)$ almost everywhere in $\{r>0\}$,
we take an approximating sequence $\{\phi_n\}_{n=1}^\infty\subset C_c^\infty(\BH)$ such that $\na \phi_n\to \na \phi$ in $L^2(\BH)$.
By Lemma \ref{lem: basic property for D_0 12 and threshold property},
$\f1{x_2}\phi_n\to \f{1}{x_2}\phi$ in $L^2(\BH)$, so up to a subsequence, the convergence is almost everywhere in $\BH$.
Define $\tilde{F}_n: = \CL \phi_n$.
Then $\na \tilde{F}_n \to \na \tilde{F}$ in $L^2(\BR^4)$.
By the Sobolev inequality, $\tilde{F}_n\to \tilde{F}$ in $L^4(\BR^4)$, so up to a subsequence, the convergence is almost everywhere in $\BR^4$.
This implies that $\tilde{F}(z_1,\hat{z}) = \f{1}{|\hat{z}|}\phi(z_1,|\hat{z}|)$ almost everywhere in $\{r>0\}$.

For
$\phi\in D_0^{1,2}(\BH)$ and $\tilde{F}:=\CL\phi\in \BV_{sym}$,
\begin{align*}
\int_{\BR^4}r^{q-2}(\tilde{F}-1)_+^q\,dz
= &\; \int_\BR \int_{\BS^2} \int_{0}^\infty r^{q-2}(\tilde{F}(z_1,r\xi)-1)_+^q \cdot r^2\,dr\,d\xi\,dz_1\\
= &\; 4\pi \int_\BR \int_{0}^\infty \left(x_2\cdot \f{1}{x_2}\phi(x_1,x_2)-x_2\right)_+^q dx_2\,dx_1
= 4\pi \int_\BH (\phi-x_2)_+^q \,dx,
\end{align*}
which gives $\CA_q[\tilde{F}]=4\pi A_q[\phi]$.
Combining this with $\CE[\tilde{F}] =4\pi E[\phi]$ and the definitions of $\CQ_q$ and $Q_q$, we obtain that $\CQ_q[\tilde{F}] = (4\pi)^{q/(q+2)} Q_q[\phi]$.

Next we prove the second statement.
Given $\tilde{F}\in \BV_{sym}$, we can take an approximating sequence $\{\tilde{F}_n\}_{n = 1}^\infty \subset C^\infty_c(\BR^4)$, such that $\na \tilde{F}_n\to \na \tilde{F}$ in $L^2(\BR^4)$.
Without loss of generality, we may assume $\tilde{F}_n\in C^\infty_c(\BR^4\setminus \{\hat{z}=0\})\cap \BV_{sym}$.
Indeed, we define
\[
\tilde{F}_{n,sym}(z_1,\hat{z}):=\f{1}{|\BS^2|}\int_{\BS^2} \tilde{F}_n(z_1,|\hat{z}|\xi)\,d\xi,
\]
and derive by the Cauchy--Schwarz inequality that
\[
\big\|\pa_{z_1} \big(\tilde{F}_{n,sym}-\tilde{F}\big)\big\|_{L^2(\BR^4)}^2 \leq \big\|\pa_{z_1} \big(\tilde{F}_{n}-\tilde{F}\big)\big\|_{L^2(\BR^4)}^2,
\]
and
\begin{align*}
\big\|\na_{\hat{z}} \big(\tilde{F}_{n,sym}-\tilde{F}\big) \big\|_{L^2(\BR^4)}^2
= &\; \int_\BR \int_{\BS^2} \int_0^\infty \left|\pa_{r}\left(\f{1}{|\BS^2|}\int_{\BS^2} \big(\tilde{F}_{n}-\tilde{F}\big)(z_1,r\xi)\,d\xi\right)\right|^2 r^2 \,dr\,d\zeta \,dz_1 \\
= &\; \int_\BR |\BS^2| \int_0^\infty \left| \f{1}{|\BS^2|} \int_{\BS^2} \xi\cdot \na_{\hat{z}} \big(\tilde{F}_{n}-\tilde{F}\big)(z_1,r\xi)\,d\xi\right|^2 r^2 \,dr \,dz_1 \\
\leq &\; \int_\BR \int_0^\infty \int_{\BS^2} \big|\xi\cdot \na_{\hat{z}} \big(\tilde{F}_{n}-\tilde{F}\big)(z_1,r\xi)\big|^2\,d\xi \, r^2 \,dr \,dz_1 \\
\leq  &\; \big\|\na_{\hat{z}} \big(\tilde{F}_{n}-\tilde{F}\big)\big\|_{L^2(\BR^4)}^2.
\end{align*}
Hence, $\{\tilde{F}_{n,sym}\}_{n=1}^\infty\subset \BV_{sym}$ is also an approximating sequence.
Then we take the smooth cutoff function $\varrho\in C^\infty(\BR)$  defined in the proof of Lemma \ref{lem: properties for phi}, and let $\varrho_\e(x):=\varrho(x/\e)$ for $\e>0$.
Then
\begin{align*}
&\; \big\|\na_{z} \big(\varrho_\e(|\hat{z}|)\tilde{F}_{n,sym}-\tilde{F}_{n,sym}\big) \big\|_{L^2(\BR^4)} \\
\leq &\; \big\|(1-\varrho_\e(|\hat{z}|))\na_{z} \tilde{F}_{n,sym}\big\|_{L^2(\BR^4)} + \big\|\na_{z} \varrho_\e(|\hat{z}|)\tilde{F}_{n,sym}\big\|_{L^2(\BR^4)}
\\
\leq &\; \big\|\na_{z} \tilde{F}_{n,sym}\big\|_{L^2(\{r\leq \e\})}
+ C\big\|\e^{-1} \tilde{F}_{n,sym}\big\|_{L^2(\{r\leq \e\})}
\end{align*}
Since $\tilde{F}_{n,sym}\in C^\infty_c(\BR^4)$, it is not difficult to show that both terms in the last line vanish as $\e\to 0^+$.
Hence, there exists $\e_n>0$, such that
\[
\big\|\na_{z} \big(\varrho_{\e_n}(|\hat{z}|)\tilde{F}_{n,sym}-\tilde{F}_{n,sym}\big) \big\|_{L^2(\BR^4)} \leq n^{-1}.
\]
Therefore $\{\varrho_{\e_n}(|\hat{z}|)\tilde{F}_{n,sym}(z)\}_{n=1}^\infty\subset C^\infty_c(\BR^4\setminus \{\hat{z}=0\}) \cap \BV_{sym}$ is also an approximating sequence.
This proves the claim.

In what follows, we shall still use $\{\tilde{F}_{n}\}_{n = 1}^\infty$ to denote the approximating sequence of $\tilde{F}$, where $\{\tilde{F}_{n}\}_{n = 1}^\infty \subset C^\infty_c(\BR^4\setminus \{\hat{z}=0\})\cap \BV_{sym}$.
Let $\phi_n(x_1,x_2):=x_2 \tilde{F}_{n}(x_1,x_2,0,0)$ in $\BH$, which gives $\tilde{F}_n = \CL \phi_n$.
Since $\tilde{F}_n$ is supported away from the axis $\{\hat{z} = 0\}$, $\phi_n \in C_c^\infty(\BH)$.
Since $\CE[\tilde{F}_m-\tilde{F}_n] =4\pi E[\phi_m-\phi_n]$ for all $m,n\in \BZ_+$, $\{\na \phi_n\}_{n=1}^\infty$ forms a Cauchy sequence in $L^2(\BH)$, so there exists some $\phi\in D_0^{1,2}(\BH)$, such that $\na \phi_n\to \na \phi$ in $L^2(\BH)$.
By the continuity of $\CL$ and the fact $\na \tilde{F}_n\to \na\tilde{F}$ in $L^2(\BR^4)$, we know that $\CL \phi = \tilde{F}$.
The uniqueness of such $\phi$ follows from the isometry property.
Since $\CL \phi = \tilde{F}$, $\phi(z_1,|\hat{z}|) = |\hat{z}|\tilde{F}(z_1,\hat{z})$ almost everywhere in $\BR^4$, so this $\phi$ can be represented by \eqref{eqn: formula for L inverse}.

This completes the proof.
\end{proof}
\end{prop}

As an immediate corollary, we obtain the following.
\begin{cor}\label{cor: equivalence between the 2-D problem and 4-D symmetric lifting}
There exist minimizers of \eqref{eqn: 4D variational problems intro}.
Any minimizer $\phi\in D_0^{1,2}(\BH)$ of \eqref{eqn: principal problem} defines a minimizer of \eqref{eqn: 4D variational problems intro} by $\tilde{F} := \CL\phi\in \BV_{sym}$, and vice versa.
In particular,
\[
\inf_{\tilde{F}\in \BV_{sym}} \CQ_q[\tilde{F}] = (4\pi)^{\f{q}{q+2}}\inf_{\phi\in D_0^{1,2}(\BH)} Q_q[\phi] = (4\pi)^{\f{q}{q+2}}\lam_q.
\]
\end{cor}

Parallel to Lemma \ref{lem: scaling of phi functional}, we can show the following properties of the functionals $\CE$, $\CA_q$, and $\CQ_q$ under scaling and translation.
We omit its proof as it only needs a simple change of variable.

\begin{lem}\label{lem: scaling of tilde F functional}
Let $\tilde{F}\in \BV$.
For $a\in \BR$ and $t>0$, denote $\tilde{F}_{a,t}(z):=\tilde{F}((z-(a,0,0,0))/t)$.
Then
\[
\CE[\tilde{F}_{a,t}]=t^2\CE[\tilde{F}],\qquad
\CA_q[\tilde{F}_{a,t}]=t^{q+2}\CA_q[\tilde{F}],\qquad
\CQ_q[\tilde{F}_{a,t}]=\CQ_q[\tilde{F}].
\]
The last equality should be understood as follows: when $\CQ_q[\tilde{F}] = +\infty$, $\CQ_q[\tilde{F}_{a,t}] = +\infty$.
Note that if $\tilde{F}\in \BV_{sym}$, we have $\tilde{F}_{a,t} \in \BV_{sym}$ for all $a\in \BR$ and $t>0$.
\end{lem}

Now we can study the minimizers of \eqref{eqn: 4D variational problems intro}.

\begin{lem}
\label{lem: Euler-Lagrange for tilde F}
For every $q\in [1,+\infty)$, the functional $\CQ_q$ defined in \eqref{eqn: 4D functionals E A_q Q_q} has a minimizer in $\BV_{sym}$.
Let $\tilde{F}\in\BV_{sym}$ be such a minimizer.
\begin{enumerate}
\item There exists a unique $\phi\in D_0^{1,2}(\BH)$ such that $\CL \phi = \tilde{F}$, and $\phi$ is a minimizer of \eqref{eqn: principal problem}.

\item
$\tilde{F}$ is a weak solution to
\begin{equation}\label{eqn: Euler-Lagrange for F}
-\Delta_{\BR^4} \tilde{F}
= \tilde{c}_q[\tilde{F}] \cdot
\begin{cases}
r^{q-2}\big(\tilde{F}-1\big)_+^{q-1}, &\mbox{if\;}q\in(1,+\infty),\\
r^{-1}
\mathds{1}_{\{\tilde{F}-1> 0\}},&\mbox{if\;}q = 1,
\end{cases}
\end{equation}
in $\BR^4$, where 
\beqo
\tilde{c}_q[\tilde{F}] := \f{2q}{q+2}\cdot \f{\CE[\tilde{F}]}{\CA_q[\tilde{F}]}> 0.
\eeqo
In fact,
\begin{equation}\label{eqn: integral representation of tilde F}
\tilde{F}(z)=\frac1{4\pi^2}\int_{\mathbb R^4}\frac{g(z')}{|z-z'|^2}\,dz',
\qquad
g(z):=
\tilde{c}_q[\tilde{F}]\cdot
\begin{cases}
r^{q-2}\big(\tilde{F}-1\big)_+^{q-1}, &\mbox{if\;}q\in(1,+\infty),\\
r^{-1}
\mathds{1}_{\{\tilde{F}-1> 0\}},&\mbox{if\;}q = 1.
\end{cases}
\end{equation}

\item $\tilde{F}$ is strictly positive, bounded and continuous on $\BR^4$,
and $\tilde{F}(z)\to 0$ as $|z|\to\infty$.
The set $\{\tilde{F}>1\}$ is non-empty and bounded.
As a result, $r^{2-q} g(z)$ is bounded and compactly supported in $\BR^4$.

\end{enumerate}

\begin{rmk}
\label{rmk: relation between the two constants c_q}
By Proposition \ref{prop: isometry properties and equivalence after 4D lifting}, when $\tilde{F} = \CL\phi$, $\tilde{c}_q[\tilde{F}]=c_q[\phi]$, where $c_q[\phi]$ was defined in \eqref{eqn: constant c}.
\end{rmk}

\begin{proof}
The existence of minimizers and the corresponding $\phi=\CL^{-1}\tilde{F}$ follow from Proposition \ref{prop: isometry properties and equivalence after 4D lifting}.
The proof of the Euler--Lagrange equation \eqref{eqn: Euler-Lagrange for F} is similar to that of Lemma \ref{lem: Euler-Lagrange for phi}.
We only note that one should take smooth test functions in $C_c^\infty(\BR^4)\cap \BV_{sym}$ when calculating the first variation.
We omit the details.

Take $\phi=\CL^{-1}\tilde{F}\in D_0^{1,2}(\BH)$.
As in Lemma \ref{lem: properties for phi}, we still define $\tilde{\phi}$ to be the odd extension of $\phi$ on $\BR^2$.
Recall the interior regularity $\tilde{\phi}\in C^{1,\al}_{loc}(\BR^2)$ for any $\al\in (0,1)$ as well as the fact $|\na \tilde{\phi}(x)|\to 0$ as $|x|\to +\infty$; see Lemma \ref{lem: properties for phi}.
Since $\tilde{F} = \CL \phi$, by Proposition \ref{prop: isometry properties and equivalence after 4D lifting}, 
with $r:=|\hat{z}|$,
\beq
\tilde{F}(z)=
\begin{cases}
\displaystyle \frac1{r}\int_0^r\pa_{x_2}\tilde{\phi}(z_1,t)\,dt,&\mbox{if }\hat{z}\neq 0,\\[10pt]
\pa_{x_2}\tilde{\phi}(z_1,0), &\mbox{if }\hat{z} = 0.
\end{cases}
\label{eqn: formula for tilde F}
\eeq
From these facts, one can readily deduce the following:
\begin{enumerate}[(i)]

\item
$\tilde{F}$ is bounded and continuous in $\BR^4$, with $\tilde{F}(z)\to 0$ as $|z|\to +\infty$.
This follows from \eqref{eqn: formula for tilde F} and the properties of $\na \tilde{\phi}$.

\item $\{\tilde{F}>1\}$ is non-empty and bounded in $\BR^4$.
Indeed, the boundedness follows from \eqref{eqn: formula for tilde F} and the decay of $\na \tilde{\phi}$ mentioned above.
The set is non-empty because $\Om=\{\phi>x_2\}$ is non-empty.

\item \label{property: properties of g}
For $g$ defined in \eqref{eqn: integral representation of tilde F}, $r^{2-q} g(z)$ is bounded and compactly supported in $\BR^4$.
This follows from the boundedness of $\tilde{F}$ and the fact $\supp g=\overline{\{\tilde{F}>1\}}$.

\end{enumerate}

Thanks to \eqref{property: properties of g}, for any $q\in [1,+\infty)$, $g\in L^1\cap L^p(\BR^4)$ for all $p<3$, and $g$ is compactly supported.
Using the fundamental solution to the four-dimensional Laplacian,
\[
\tilde{F}(z) - \f{1}{4\pi^2|z|^2}*g(z)\mbox{ is well-defined and harmonic in }\BR^4.
\]
Since this function decays as $|z|\to +\infty$, by the Liouville's theorem, we obtain \eqref{eqn: integral representation of tilde F}.

Finally, the strict positivity of $\tilde{F}$ follows immediately from
\eqref{eqn: integral representation of tilde F}.
\end{proof}
\end{lem}

In the next lemma, we study the regularity of the minimizer $\tilde{F}$ of \eqref{eqn: 4D variational problems intro}.
We will need the notion of Morrey spaces: for a $C^1$-domain $D\subset \BR^4$ and $\lam \geq 0$, we let 
\cite[Section 5.1]{GM12}
\[
\CM^{2,\lam}(D) := \left\{u\in L^2(D):\, \sup_{z\in D,\,\r>0} \r^{-\lam}\int_{B_\r(z)\cap D}|u(w)|^2\,dw < +\infty \right\},
\]
which is equipped with the norm
\[
\|u\|_{\CM^{2,\lam}(D)}:= \left(\sup_{z\in D,\,\r>0} \r^{-\lam}\int_{B_\r(z)\cap D}|u(w)|^2\,dw\right)^{1/2}.
\]

\begin{lem}
\label{lem: regularity for F}
Assume that $q\in [1,+\infty)$.
Let $\tilde{F}$ be a minimizer of \eqref{eqn: 4D variational problems intro}.
Then it has the following regularity properties:
\begin{enumerate}
\item
If $q$ is an odd integer, $\tilde{F}\in C^{q-1,\al}_{loc}(\BR^4)$ and $\tilde{F}\in C^{q,\al}_{loc}(\{r>0\})$ for all $\al\in (0,1)$.
If $q=1$, we additionally have $\tilde{F}\in C^{0,\alpha}(\BR^4)$ for all $\al\in (0,1)$.

\item
If $q$ is an even integer, $\tilde{F}\in C^{q,\al}_{loc}(\BR^4)$ for all $\al\in (0,1)$.

\item
If $q$ is not an integer, 
then
$\tilde{F}\in C^{\lfloor q\rfloor,q-\lfloor q\rfloor}_{loc}(\BR^4)$ and $\tilde{F}\in C^{\lfloor q\rfloor+1,q-\lfloor q\rfloor}_{loc}(\{r>0\})$.

\end{enumerate}

\begin{rmk}
\label{rmk: inverse of L when tilde F is continuous and regularity of phi}
Since the minimizer $\tilde{F}\in \BV_{sym}$ is shown to be continuous in $\BR^4$, the representation \eqref{eqn: formula for L inverse} of $\phi:=\CL^{-1}\tilde{F}$ can be simplified to become
\[
\phi(x_1,x_2)=x_2\tilde{F}(x_1,x_2,0,0),\quad (x_1,x_2)\in \overline{\BH}.
\]
Then the regularity results for $\phi$ in Theorem \ref{thm: regularity symmetry monotonicity} follow from the above claims for $\tilde{F}$, Lemma \ref{lem: properties for phi} and Lemma \ref{lem: Euler-Lagrange for tilde F}.
Indeed, by Lemma \ref{lem: Euler-Lagrange for tilde F}, $\tilde{F}(z) \leq C|z|^{-2}$ whenever $|z|\gg 1$, which implies that $\phi$ is bounded in $\BH$.
Moreover, to show $\phi\in C^{0,\al}(\overline{\BH})$ in the case $q = 1$, we will also need the fact $|\na \tilde{\phi}(x)|\to 0$ as $|x|\to +\infty$ in Lemma \ref{lem: properties for phi}.
\end{rmk}

\begin{proof}
We first study the regularity of $\tilde{F}$ when $q\in [1,2)$.
Let $g$ be given as in \eqref{eqn: integral representation of tilde F}.
In this case, by Lemma \ref{lem: Euler-Lagrange for tilde F},
$r^{2-q} g(z)$ is bounded and compactly supported in $\BR^4$.
For any $z = (z_1,\hat{z})\in \BR^4$ and any $\r>0$,
\[
\int_{B_\r(z)}|g(w)|^2\,dw
= \int_{B_\r(z)}|\hat{w}|^{2q-4}\left(|\hat{w}|^{2-q}g(w)\right)^2 dw
\leq C \int_{z_1-\r}^{z_1+\r}\int_{B_\r(\hat{z})}|\hat{w}|^{2q-4}\, d\hat{w} \,dw_1,
\]
where $C>0$ depends on $q$, $\tilde{c}_q[\tilde{F}]$, and $\|\tilde{F}\|_{L^\infty}$.
If $|\hat{z}|\leq 2\r$,
\[
\int_{B_\r(\hat{z})}|\hat{w}|^{2q-4}\, d\hat{w}
\leq
\int_{B_{3\r}(0)}|\hat{w}|^{2q-4}\, d\hat{w}
\leq C\r^{2q-1},
\]
while otherwise, if $|\hat{z}|> 2\r$,
\[
\int_{B_\r(\hat{z})}|\hat{w}|^{2q-4}\, d\hat{w}
\leq
\int_{B_\r(\hat{z})}\r^{2q-4}\, d\hat{w}
\leq C\r^{2q-1}.
\]
Hence, for any $z\in \BR^4$ and $\r>0$,
\begin{equation}
\label{eqn: Morrey estimate for g}
\int_{B_\r(z)}|g(w)|^2\,dw \leq C\r^{2q},
\end{equation}
where $C>0$ depends on $q$, $\tilde{c}_q[\tilde{F}]$, and $\|\tilde{F}\|_{L^\infty}$.
This implies that, for any $z_0\in \BR^4$ and $R>0$,
\[
g|_{B_R(z_0)}\in \CM^{2,2q}(B_R(z_0)),\mbox{ with }\|g\|_{\CM^{2,2q}(B_R(z_0))}\leq C,
\]
where $C$ only depends on $q$, $\tilde{c}_q[\tilde{F}]$, and $\|\tilde{F}\|_{L^\infty}$.

On the other hand, since $g$ is compactly supported, $g\in L^2(\BR^4)$, so
$\|\na^2 \tilde{F}\|_{L^2(\BR^4)}\leq C\|g\|_{L^2(\BR^4)}\leq C$,
where $C>0$ depends on $q$, $\tilde{c}_q[\tilde{F}]$, $|\{\tilde{F}>1\}|$, and $\|\tilde{F}\|_{L^\infty}$.
We note that this is even true for all $q\geq 1$.
Hence, $\pa_{z_i}\tilde{F}\in H^1(\BR^4)$ $(i = 1,2,3,4)$ is a weak solution to
$-\D_{\BR^4} (\pa_{z_i}\tilde{F}) = \mathrm{div}_z(g e_i)$
in $\BR^4$, where $e_i \in \BR^4$ is the unit vector pointing towards the positive direction of the $z_i$-axis.
When $2q<4$, \cite[Theorem 5.17]{GM12} together with the preceding estimates
gives an interior estimate for $\na \pa_{z_i}\tilde{F}$ in the Morrey space: for any $z_0\in \BR^4$,
\beq
\|\na \pa_{z_i}\tilde{F}\|_{\CM^{2,2q}(B_{1}(z_0))}
\leq C\left(\|\na \pa_{z_i}\tilde{F}\|_{L^2(B_{2}(z_0))} + \|g\|_{\CM^{2,2q}(B_{2}(z_0))}\right)
\leq C,
\label{eqn: Morrey estimate for 2nd derivative of tilde F}
\eeq
where $C>0$ depends on $q$, $\tilde{c}_q[\tilde{F}]$, $|\{\tilde{F}>1\}|$, and $\|\tilde{F}\|_{L^\infty}$.
By the Poincar\'{e}'s inequality, for any $z_0\in\BR^4$ and any $\r\in (0,1]$,
\beq
\int_{B_\r(z_0)} \left|\na \tilde{F}(w)-\overline{\big(\na \tilde{F}\big)}_{B_\r(z_0)}\right|^2\,dw
\leq C\r^2\int_{B_\r(z_0)} \left|\na^2 \tilde{F}(w)\right|^2\,dw \leq C\r^{2+2q},
\label{eqn: BMO and Campanato estimate for grad tilde F}
\eeq
where $C>0$ depends on $q$, $\tilde{c}_q[\tilde{F}]$, $|\{\tilde{F}>1\}|$, and $\|\tilde{F}\|_{L^\infty}$.
Here $\overline{(\na \tilde{F})}_{B_\r(z_0)}$ denotes the average of $\na \tilde{F}$ on $B_\r(z_0)$.
Since $\na \tilde{F}\in L^2(\BR^4)$, this estimate also holds for all $\r>1$, possibly with a larger constant $C$ which additionally depends on $\|\na \tilde{F}\|_{L^2}$.

When $q = 1$, \eqref{eqn: BMO and Campanato estimate for grad tilde F} implies that $\na \tilde{F}\in BMO(\BR^4)$.
The John--Nirenberg inequality together with the fact $\na \tilde{F}\in L^2(\BR^4)$ implies that,
there exists some $C>0$ which depends on $p$, $q$, $\tilde{c}_q[\tilde{F}]$, $|\{\tilde{F}>1\}|$, $\|\tilde{F}\|_{L^\infty}$, and $\|\na \tilde{F}\|_{L^2}$, such that $\|\na\tilde{F}\|_{L^p(B_1(z_0))}\leq C$ for all $z_0\in \BR^4$.
Then the Sobolev embedding and the fact $\tilde{F}\in L^\infty(\BR^4)$ imply that, for all $\al\in (0,1)$, $\tilde{F}\in C^{0,\al}(B_1(z_0))$ for all $z_0\in \BR^4$ with the $C^{0,\al}$-seminorm being uniform-in-$z_0$.
This local regularity result can be upgraded to a global one since $\tilde{F}\in L^\infty(\BR^4)$.
This proves $\tilde{F}\in C^{0,\al}(\BR^4)$ for all $\al\in (0,1)$.
Since $g$ is bounded away from the axis $\{r = 0\}$, we find that $\tilde{F}\in W_{loc}^{2,p}(\{r>0\})$ for every finite $p$, and by Sobolev embedding, $\tilde{F}\in C_{loc}^{1,\alpha}(\{r>0\})$ for all $\al\in (0,1)$.

In the case $q\in (1,2)$, by \cite[Theorem 5.5]{GM12}, \eqref{eqn: BMO and Campanato estimate for grad tilde F} implies that
$\na \tilde{F}\in C^{0,q-1}(B_1(z_0))$ for all $z_0\in \BR^4$ with a uniform $C^{0,q-1}$-seminorm.
One can also upgrade it to the global regularity claim $\na \tilde{F}\in C^{0,q-1}(\BR^4)$ by showing that $\na \tilde{F}\in L^\infty(\BR^4)$; indeed, for any $z_0\in \BR^4$,
\[
|\na \tilde{F}(z_0)|
\leq C\left(\|\na \tilde{F}\|_{L^2(B_1(z_0))} + \|\na \tilde{F}\|_{\dot{C}^{0,q-1}(B_1(z_0))}\right).
\]
For the regularity away from the axis $\{r=0\}$, since $F$ is already Lipschitz in $\BR^4$, $g\in C_{loc}^{0,q-1}(\{r>0\})$.
Then the Schauder estimate gives $\tilde{F}\in C_{loc}^{2,q-1}(\{r>0\})$.

Lastly, we consider the case $q\geq 2$.
By Lemma \ref{lem: Euler-Lagrange for tilde F}, $g$ is bounded and compactly supported in $\BR^4$, so we have $\tilde{F}\in C_{loc}^{1,\al}(\BR^4)$ for all $\al\in (0,1)$ in the first place.
Denote $r_q(z) := |\hat{z}|^{q-2}$ and $h_q(s):=(s-1)_+^{q-1}$.
Then \eqref{eqn: Euler-Lagrange for F} can be rewritten as $-\D_{\BR^4}\tilde{F} = c\cdot r_q(z) h_q(\tilde{F})$.
We proceed in three cases.
\begin{enumerate}[(i)]
\item If $q\geq 2$ is not an integer, we may assume $q\in (k,k+1)$ for some $k\in \BZ_+$.
Then $r_q \in C^{k-2,q-k}_{loc}(\BR^4)$ and $h_q \in C^{k-1,q-k}_{loc}(\BR)$.
We can start from the fact $\tilde{F}\in C_{loc}^{1,\al}(\BR^4)$ and bootstrap with the Schauder estimates.
We will finally obtain $\tilde{F}\in C^{k,q-k}_{loc}(\BR^4)$ and $\tilde{F}\in C^{k+1,q-k}_{loc}(\{r>0\})$.

\item
If $q = 2k$ for some $k\in \BZ_+$, $r_q\in C^\infty_{loc}(\BR^4)$ and $h_q\in C_{loc}^{2k-2,1}(\BR)$.
Similar bootstrapping argument leads to $\tilde{F}\in C^{2k,\al}_{loc}(\BR^4)$ for all $\al\in (0,1)$.

\item
If $q = 2k+1$ for some $k\in \BZ_+$, $r_q\in C^{2k-2,1}_{loc}(\BR^4)$ and $h_q\in C_{loc}^{2k-1,1}(\BR)$.
The same bootstrapping argument as above gives $\tilde{F}\in C^{2k,\al}_{loc}(\BR^4)$ and $\tilde{F}\in C^{2k+1,\al}_{loc}(\{r>0\})$ for all $\al\in (0,1)$.
\end{enumerate}

Summarizing all the results above yields the desired statements for all $q\geq 1$.
\end{proof}
\end{lem}

\subsection{Symmetry and monotonicity}
\label{sec: symmetry and monotonicity}
In this part, we study the symmetry and monotonicity of the minimizer $\tilde{F}$ of \eqref{eqn: 4D variational problems intro} and the corresponding minimizer $\phi:=\CL^{-1}\tilde{F}$ of \eqref{eqn: principal problem}.
We start from the analysis in the $z_1$-variable.

\begin{prop}
\label{prop: symmetry and monotonicity in z_1}
Assume that $q\in [1,+\infty)$.
Let $\tilde{F}$ be a minimizer of \eqref{eqn: 4D variational problems intro}.
Then up to a translation in the $z_1$-direction, $\tilde{F}$ is even in $z_1$, and for all $\hat{z}\in \BR^3$, the function $z_1\mapsto \tilde{F}(z_1,\hat{z})$ is strictly decreasing on $[0,+\infty)$.
Moreover, for $q>1$, $\pa_{z_1}\tilde{F}(z_1,\hat z)<0$ in $\{z_1>0\}$, while for $q=1$, $\pa_{z_1}\tilde{F}(z_1,\hat z)<0$ holds in $\{z_1>0,\,|\hat{z}|>0\}$.

As a result, for any $q\in [1,+\infty)$, if $\phi$ is a minimizer of \eqref{eqn: principal problem},
then up to a translation in the $x_1$-direction, $\phi$ is even in $x_1$ and satisfies $\pa_{x_1} \phi<0$ in $\{x_1>0,\,x_2>0\}$.

\begin{proof}

For $b\in\BR$, we polarize $\tilde{F}$ with respect to the half-space $\{z_1 > b\}$ by defining \cite[Section 5]{BS00}
\[
\CP_b \tilde{F}(z) :=
\begin{cases}
\max\{\tilde{F}(z),\,\tilde{F}(2b-z_1,\hat{z})\},&\mbox{if }z_1\geq b,\\
\min\{\tilde{F}(z),\,\tilde{F}(2b-z_1,\hat{z})\},&\mbox{if }z_1< b.
\end{cases}
\]
Here $z=(z_1,\hat{z})$ with $z_1\in \BR$ and $\hat{z}\in \BR^3$.
By \cite[Lemma 5.3]{BS00}, $\CE[\CP_b\tilde{F}] = \CE[\tilde{F}]$, and it is also clear that $\CA_q[\CP_b\tilde{F}] = \CA_q[\tilde{F}]$.
Hence, $\CP_b\tilde{F}\in \BV_{sym}$, and it is also a minimizer of \eqref{eqn: 4D variational problems intro}.
Therefore, it satisfies the Euler--Lagrange equation \eqref{eqn: Euler-Lagrange for F} as well.
Let $W := \CP_b \tilde{F}-\tilde{F}$ in $\BR^4$.
It is clear that $W= 0$ on $\{z_1=b\}$, $W\geq 0$ on the right half-plane $\{z_1>b\}$, and by \eqref{eqn: Euler-Lagrange for F}, it weakly solves
\[
-\D W = c\cdot r^{q-2}\left(h_q\big(\CP_b \tilde{F}\big)-h_q\big(\tilde{F}\big)\right)\geq 0\quad \mbox{on }\{z_1 > b\},
\]
where $h_q(s)=(s-1)_+^{q-1}$ for $q>1$ and $h_1(s)= \mathds{1}_{\{s-1> 0\}}$ for $q=1$.
By the strong maximum principle \cite[Theorem 8.19]{GT01},
either $W > 0$ in $\{z_1 > b\}$
or $W\equiv 0$ in $\{z_1 > b\}$.
The former case gives:
\begin{enumerate}[(i)]
\item \label{trichotomy: left is larger} $\tilde{F}(z_1,\hat{z}) < \tilde{F}(2b-z_1,\hat{z})$ for all $z_1>b$ and $\hat{z}\in \BR^3$.
\end{enumerate}
In the latter case, $\tilde{F}(z_1,\hat{z}) \geq \tilde{F}(2b-z_1,\hat{z})$ for all $z_1>b$ and $\hat{z}\in \BR^3$, so we can apply the same argument as above to $\tilde{F}(z)-\tilde{F}(2b-z_1,\hat{z})$ in $\{z_1>b\}$ to obtain that, either
\begin{enumerate}[(i)]
\setcounter{enumi}{1}
\item \label{trichotomy: equal} $\tilde{F}(z_1,\hat{z}) = \tilde{F}(2b-z_1,\hat{z})$ for all $z_1>b$ and $\hat{z}\in \BR^3$; or
\item \label{trichotomy: right is larger} $\tilde{F}(z_1,\hat{z}) > \tilde{F}(2b-z_1,\hat{z})$ for all $z_1>b$ and $\hat{z}\in \BR^3$.
\end{enumerate}

Consider the function $z_1\mapsto \tilde{F}(z_1,0)$, which is  continuous by Lemma \ref{lem: regularity for F}.
By Lemma \ref{lem: Euler-Lagrange for tilde F}, it is strictly positive and continuous on $\BR$, and $\tilde{F}(z_1,0)\to 0$ as $z_1\to \pm \infty$.
Hence, there exists at least a pair of distinct $z_1,z_1'\in \BR$, such that $\tilde{F}(z_1,0) = \tilde{F}(z_1',0)$.
Let $b:= (z_1+z_1')/2$ in the argument above, and we find that $\tilde{F}(z_1,0)=\tilde{F}(2b-z_1,0)$, so the case \eqref{trichotomy: equal} of the above trichotomy must hold,
and thus $\tilde{F}$ is symmetric with respect to $\{z_1=b\}$.
We further claim that there is at most one $b_*\in \BR$ such that $\tilde{F}$ is symmetric with respect to $\{z_1=b_*\}$, as otherwise, $\tilde{F}$ would be periodic in $z_1$, which contradicts its decay property established in Lemma \ref{lem: Euler-Lagrange for tilde F}.

In the rest of this proof, without loss of generality, let us assume $b_* = 0$ up to a translation in the $z_1$-direction.
Then for any $b>0$,
either case \eqref{trichotomy: left is larger} or case \eqref{trichotomy: right is larger} holds.
The case \eqref{trichotomy: right is larger} is not possible, since when combined with the symmetry of $\tilde{F}$ with respect to $\{z_1 = 0\}$, it implies that
\[
\tilde{F}(z_1,\hat{z}) > \tilde{F}(2b-z_1,\hat{z}) = \tilde{F}(z_1-2b,\hat{z}),
\]
which contradicts the decay of $\tilde{F}$ as $z_1\to +\infty$.
Therefore, we must have \eqref{trichotomy: left is larger}, and thus
\[
\tilde{F}(z_1,\hat{z}) < \tilde{F}(2b-z_1,\hat{z}) = \tilde{F}(z_1-2b,\hat{z}).
\]
Since $b>0$ is arbitrary, $z_1\mapsto \tilde{F}(z_1,\hat{z})$ is decreasing on $[0,+\infty)$ for any $\hat{z}\in \BR^3$.

For $q>1$, by Lemma \ref{lem: regularity for F} and its proof, $\pa_{z_1} \tilde{F}$ is continuous in $\BR^4$ and it solves $-\D_{\BR^4} (\pa_{z_1} \tilde{F}) = \pa_{z_1} g$ weakly, where $g$ was defined in \eqref{eqn: integral representation of tilde F}.
Thanks to the monotonicity of $\tilde{F}$ proved above, $\pa_{z_1}\tilde{F}\leq 0$ and $\pa_{z_1}g\leq 0$ in $\{z_1 > 0\}$, and neither of them is identically zero by Lemma \ref{lem: Euler-Lagrange for tilde F}.
Then the strong maximum principle gives $\pa_{z_1}\tilde{F}<0$ in $\{z_1 > 0\}$.
For $q = 1$, a similar argument applies to $\pa_{z_1}\tilde{F}$ in $\{z_1>0,\, r>0\}$ where $\pa_{z_1}\tilde{F}$ is continuous by Lemma \ref{lem: regularity for F}.

The statement on $\phi$ immediately follows from $\pa_{x_1}\phi (x)=x_2 \pa_{z_1}\tilde{F}(x_1,x_2,0,0)$ by Proposition \ref{prop: isometry properties and equivalence after 4D lifting}.
\end{proof}
\end{prop}

For a minimizer $\tilde{F}$ of \eqref{eqn: 4D variational problems intro}, the next proposition aims at proving its monotonicity in the radial direction in the last three dimensions when $q\in [1,2)$.
The key idea lies in a rearrangement argument.
It is then immediately clear that the same proof applies to any minimizer of the more general variational problem \eqref{eqn: 4D variational problems no symmetry intro} with no symmetry assumption for $q\in [1,2)$.
This inspires us to establish the relation between \eqref{eqn: 4D variational problems intro} and \eqref{eqn: 4D variational problems no symmetry intro} for $q\in [1,2]$, and state the result in a more general form.

\begin{prop}
\label{prop: monotonicity in r}
Assume that $q\in [1,2]$.
\begin{enumerate}
\item It holds that
$\inf_{\tilde{F}\in\BV} \CQ_q[\tilde{F}] = \inf_{\tilde{F}\in\BV_{sym}} \CQ_q[\tilde{F}]$.
As a result,
any minimizer of \eqref{eqn: 4D variational problems intro} is also a minimizer of \eqref{eqn: 4D variational problems no symmetry intro}.

\item Let $\tilde{F}$ be a minimizer of \eqref{eqn: 4D variational problems no symmetry intro}.
Then it solves the Euler--Lagrange equation \eqref{eqn: Euler-Lagrange for F} weakly in $\BR^4$.

\item \label{statement: monotonicity in r for q below 2} If $q\in [1,2)$, every minimizer $\tilde{F}$ of $\CQ_q$ over $\BV$ should also belong to $\BV_{sym}$, i.e., any minimizer of \eqref{eqn: 4D variational problems no symmetry intro} is also a minimizer of \eqref{eqn: 4D variational problems intro}.
Moreover, such $\tilde{F}$ satisfies $\hat{z}\cdot \na_{\hat{z}} \tilde{F}<0$ in $\{r>0\}$.
\end{enumerate}

\begin{proof}

Given an arbitrary $\tilde{F}\in \BV$, we take its positive part $(\tilde{F})_+$, and then perform a Schwarz rearrangement in $\hat{z}$ for each $z_1\in \BR$.
Denote the resulting function by $\tilde{F}_{sym}$.
Then $\CE[\tilde{F}] \geq \CE[(\tilde{F})_+] \geq \CE[\tilde{F}_{sym}]$ by \cite[Theorem 8.2]{BS00},
and $\CA_q[\tilde{F}] = \CA_q[(\tilde{F})_+] \leq \CA_q[\tilde{F}_{sym}]$ since $r\mapsto r^{q-2}$ is non-increasing.
Hence, $\tilde{F}_{sym}\in D^{1,2} (\BR^4)= \BV$ and $\CQ_q[\tilde{F}]\geq \CQ_q[\tilde{F}_{sym}]$.
This implies $\inf_{\tilde{F}\in\BV} \CQ_q[\tilde{F}] \geq \inf_{\tilde{F}\in\BV_{sym}}\CQ_q[\tilde{F}]$, so the equality must hold.
This proves the first statement.

When $\tilde{F}$ is a minimizer of $\CQ_q$ over $\BV$, the Euler--Lagrange equation follows from a similar argument as Lemma \ref{lem: Euler-Lagrange for phi} and Lemma \ref{lem: Euler-Lagrange for tilde F}.
We omit the details.

In what follows, we consider $q\in [1,2)$.
For a minimizer $\tilde{F}$ of $\CQ_q$ over $\BV$, we take its positive part $(\tilde{F})_+$ and
perform a Schwarz rearrangement in $\hat{z}$ as above.
We denote the resulting function by $\tilde{F}_{sym}$.
It still hold that $\CE[\tilde{F}] \geq \CE[(\tilde{F})_+] \geq \CE[\tilde{F}_{sym}]$ and $\CA_q[\tilde{F}] = \CA_q[(\tilde{F})_+] \leq \CA_q[\tilde{F}_{sym}]$.
On one hand, this implies that $\tilde{F}_{sym} \in \BV_{sym}$ is also a minimizer of $\CQ_q$ over $\BV$.
On the other hand, thanks to the minimality of $\tilde{F}$, all the equalities here must be achieved.
This implies that $\tilde{F}\geq 0$ and $(\tilde{F}-1)_+ = (\tilde{F}_{sym}-1)_+$ almost everywhere.
Indeed, the non-negativity of $\tilde{F}$ follows from $\CE[\tilde{F}] = \CE[(\tilde{F})_+]$.
To show the second claim, we observe that
\[
(s-1)_+^q =
\begin{cases}
\displaystyle \int_1^\infty q(t-1)^{q-1}\mathds{1}_{\{s>t\}}\,dt, &\mbox{if }q\in(1,+\infty),\\[12pt]
\displaystyle \int_1^\infty \mathds{1}_{\{s>t\}}\,dt, &\mbox{if }q=1.
\end{cases}
\]
Hence,
\[
\CA_q[\tilde{F}] =
\begin{cases}
\displaystyle \int_1^\infty q(t-1)^{q-1} \left(\int_\BR \int_{\{\tilde{F}(z_1,\cdot)>t\}} r^{q-2}\,d\hat{z}\,dz_1\right) \,dt, &\mbox{if }q\in(1,+\infty),\\[12pt]
\displaystyle \int_1^\infty \left(\int_\BR \int_{\{ \tilde{F}(z_1,\cdot)>t\}} r^{q-2}\,d\hat{z}\,dz_1\right) \,dt, &\mbox{if }q=1.
\end{cases}
\]
By the definition of the Schwarz rearrangement and the strict monotonicity of $r\mapsto r^{q-2}$ when $q\in [1,2)$, we find that, for each $z_1\in \BR$ and $t> 1$,
\beq
\int_{\{\tilde{F}(z_1,\cdot)>t\}} r^{q-2}\,d\hat{z}
\leq \int_{\{\tilde{F}_{sym}(z_1,\cdot)>t\}} r^{q-2}\,d\hat{z},
\label{eqn: rearrangment inequality on each slice}
\eeq
where
the equality is achieved if and only if the symmetric difference $\{\tilde{F}(z_1,\cdot)>t\}\D \{\tilde{F}_{sym}(z_1,\cdot)>t\}$ has measure zero in $\BR^3$.
Therefore, $\CA_q[\tilde{F}] = \CA_q[\tilde{F}_{sym}]$ requires that the equality in \eqref{eqn: rearrangment inequality on each slice} holds for almost every $(z_1,t)\in \BR\times [1,+\infty)$.
This implies that $\{\tilde{F}> t\}\D \{\tilde{F}_{sym}>t\}$ has measure zero for almost every $t\in [1,+\infty)$.
Since
\[
|(s_1-1)_+-(s_2-1)_+|
= \int_1^\infty \big|\mathds{1}_{\{s_1>t\}}-\mathds{1}_{\{s_2>t\}}\big|\,dt
\]
we find that
\begin{align*}
\big\|(\tilde{F}-1)_+-(\tilde{F}_{sym}-1)_+\big\|_{L^1(\BR^4)}
= &\; \int_1^\infty \left\|\mathds{1}_{\{\tilde{F}>t\}}-\mathds{1}_{\{\tilde{F}_{sym}>t\}}\right\|_{L^1(\BR^4)}\,dt
\\
= &\; \int_1^\infty \big|\{\tilde{F}>t\}\D \{\tilde{F}_{sym}>t\}\big|\,dt = 0,
\end{align*}
which implies the desired claim.

Since both $\tilde{F}$ and $\tilde{F}_{sym}$ are minimizers of $\CQ_q$ over $\BV$, by the Euler--Lagrange equation \eqref{eqn: Euler-Lagrange for F} and the fact $(\tilde{F}-1)_+ = (\tilde{F}_{sym}-1)_+$ almost everywhere, we find that $\tilde{F}-\tilde{F}_{sym}\in D^{1,2}(\BR^4)$ is harmonic in $\BR^4$, so $\tilde{F}=\tilde{F}_{sym}$ almost everywhere on $\BR^4$.

Since $\tilde{F} = \tilde{F}_{sym}\in \BV_{sym}$ is a minimizer of \eqref{eqn: 4D variational problems intro},
by Lemma \ref{lem: regularity for F}, $\tilde{F}\in C^{1,\al}_{loc}(\{r>0\})$ for any $\al\in (0,1)$.
Define $F(z_1,r): = \f{1}{r}(\CL^{-1}\tilde{F}_{sym})(z_1,r)$ for all $(z_1,r)\in \BH$.
Since $\tilde{F}_{sym}$ is obtained by a Schwarz rearrangement, we have $\pa_r F \leq 0$ in $\BH$.
By \eqref{eqn: Euler-Lagrange for F}, $\pa_r F$ satisfies in $\BH$
\[
-\left(\pa_{z_1}^2 + \pa_r^2 +\f{2}{r}\pa_r - \f{2}{r^2}\right)\big(\pa_r F\big)
\leq 0.
\]
Applying the strong maximum principle \cite[Theorem 8.19]{GT01} on compact smooth subsets of $\BH$, we obtain that either $\pa_r F < 0$ in $\BH$ or $\pa_r F \equiv 0$ in $\BH$.
Obviously, the latter is impossible.
This implies that $\hat{z}\cdot \na_{\hat{z}} \tilde{F}<0$ whenever $\hat{z}\neq 0$.
\end{proof}
\end{prop}

\subsection{The case $q=2$: the Lamb--Chaplygin dipole}
\label{sec: q = 2}

In the special case $q = 2$, thanks to the full symmetry of the problem \eqref{eqn: 4D variational problems no symmetry intro} in all four dimensions, we can even prove a complete characterization of its minimizers, which turn out to be unique up to translation and proper scaling.
In fact, among them, those minimizers that lie in $\BV_{sym}$ correspond to the well-known Lamb--Chaplygin dipoles.

\begin{prop}
\label{prop: q = 2}
Let $J_0$ and $J_1$ denote the Bessel functions of the first kind of order $0$ and $1$, respectively.
Let $j>0$
be the smallest positive zero of $J_1$.
Define $L:[0,+\infty)\to \BR$ as follows:
\beq
\label{eqn: q=2 profile}
L(s):=
\begin{cases}
1-\f{2}{J_0(j)}\cdot \f{J_1(js)}{js}, &\mbox{if~}s\in (0,1),\\ 
s^{-2}, &\mbox{if~}s\in [1,+\infty),
\end{cases}
\eeq
and $L(0) := \lim_{s\to 0^+} L(s)$.

For any minimizer $\tilde{F}$ of $\CQ_2$ over $\BV$, there exists $z_*\in \BR^4$ and $R>0$, such that $\tilde{F}(z) = L(|z-z_*|/R)$.
Conversely, all functions $\tilde{F}$ of this form are minimizers of $\CQ_2$ over $\BV$.
Moreover, $\inf_{\tilde{F}\in \BV} \CQ_2[\tilde{F}]= 2\pi j$.

\begin{rmk}
\label{rmk: q=2 and Lamb dipole}
When and only when $z_* = (a,0,0,0)$ for some $a\in \BR$, $\tilde{F}\in \BV_{sym}$.
In this case, $\tilde{F}$ corresponds to a minimizer $\phi = \CL^{-1}\tilde{F}$ of the functional $Q_2$, which can be explicitly written as
\[
\phi(x_1,x_2) = x_2 \cdot L\left(\f{1}{R}\sqrt{(x_1-a)^2+x_2^2}\right).
\]
By taking its odd extension to the whole $\BR^2$, this becomes the stream function of a Lamb--Chaplygin dipole with its vorticity supported in $\overline{B_R((a,0))}$.
Then Theorem \ref{thm: q=2} follows; note that the statement $\lam_2 = \sqrt{\pi} j$ there follows from \eqref{eqn: relation between the functionals for phi and for tilde F}.
\end{rmk}

\begin{rmk}
\label{rmk: monotonicity in r for q=2}
When $q=2$, if $\tilde{F}$ is a minimizer of $\CQ_2$ that belongs to $\BV_{sym}$, it is not difficult to deduce from the explicit characterizations above that $\hat{z}\cdot \na_{\hat{z}} \tilde{F}<0$ in $\{r>0\}$ (cf.\;Proposition \ref{prop: monotonicity in r}\eqref{statement: monotonicity in r for q below 2}).
\end{rmk}

\begin{proof}
By Proposition \ref{prop: monotonicity in r}, the functional $\CQ_2$ has minimizers in $\BV$, and a minimizer $\tilde{F}$ should satisfy
\beq
-\D_{\BR^4}\tilde{F}= c(\tilde{F}-1)_+,\qquad
c :=\f{\CE[\tilde{F}]}{\CA_2[\tilde{F}]}>0.
\label{eqn: E-L equation for tilde F q = 2}
\eeq
By the interior elliptic estimates,
\[
\|\tilde{F}\|_{L^\infty(B_1(z))} \leq C\left(\|\tilde{F}\|_{L^4(B_2(z))} + c\|(\tilde{F}-1)_+\|_{L^4(B_2(z))}\right) \leq C\|\tilde{F}\|_{L^4(B_2(z))}.
\]
By the Sobolev embedding, $\tilde{F}\in L^4(\BR^4)$, so the right-hand side decays uniformly as $|z|\to +\infty$.
As a result, $|\tilde{F}(z)|\to 0$ as $|z|\to +\infty$, which implies that $\{\tilde{F}>1\}$ is bounded.
Following the arguments in Lemma \ref{lem: Euler-Lagrange for tilde F} and Lemma \ref{lem: regularity for F}, we find that $\tilde{F}>0$ in $\BR^4$ and $\tilde{F}\in C^{2,\al}_{loc}(\BR^4)$ for all $\al\in (0,1)$.

Thanks to the form of the Euler--Lagrange equation \eqref{eqn: E-L equation for tilde F q = 2}, the polarization argument in the proof of Proposition \ref{prop: symmetry and monotonicity in z_1} applies in all directions.
More precisely, for each unit vector $\tau\in \BS^3$, there is a unique $b_\tau\in \BR$, such that for any $z$ lying in the hyperplane $P_\tau:=\{z\cdot \tau = b_\tau\}$, the function $s\mapsto \tilde{F}(z+s\tau)$ is even on $\BR$ and strictly decreasing in $|s|$.
Let $z_*\in \BR^4$ be a global maximum of $\tilde{F}$; indeed, the maximum can be achieved thanks to the regularity and decay of $\tilde{F}$.

We claim that $z_*\in P_\tau$ for all $\tau\in \BS^3$.
Indeed, if not, i.e., $z_*\not \in P_\tau$ for some $\tau\in \BS^3$, we would find that $s\mapsto \tilde{F}(z_*+s\tau)$ is strictly monotone in a neighborhood of $s = 0$, which contradicts the assumption that $z_*$ is a global maximum of $\tilde{F}$.
Therefore, such $z_*\in \BR^4$ is unique, and $\tilde{F}$ is radial with respect to $z_*$, i.e., $\tilde{F}(z) = L_*(|z-z_*|)$ for some positive function $L_* = L_*(s)$ defined on $[0,+\infty)$.
By \eqref{eqn: E-L equation for tilde F q = 2}, $L_*>0$ should solve
\[
-(s^3 L_*'(s))'=c s^3(L_*(s)-1)_+,\quad \mbox{with }\lim_{s\to +\infty} L_*(s) = 0.
\]
Moreover, aiming for a sufficiently smooth $\tilde{F}$ (see Lemma \ref{lem: regularity for F}), we also need $L'_*(0) = 0$.
Integrating on both sides of the above equation gives $L_*'\leq 0$, so $L_*$ is decreasing on $[0,+\infty)$.
Note that $\{\tilde{F}>1\}$ is non-empty, so $\{L_*>1\}\neq \varnothing$ and it must be of the form $[0,R)$ due to the monotonicity and continuity of $L_*$ as well as its decay as $s\to +\infty$.
More precisely, here $R := \inf\{s\geq 0:\, L_*(s)\leq 1\}$.
We have that $R>0$ and $L_*(R) = 1$.
Hence, it holds in $[R,+\infty)$ that $-(s^3 L_*'(s))'=0$, which gives $L_*(s) = R^2/s^2$.
Hence, $L_*'(R) = -2/R$, and this further implies $L_*'(s) < 0$ on $(0,R]$ by integrating the equation.
On $[0,R]$, $(L_*-1)$ is bounded and solves the radial Dirichlet eigenvalue problem, so
\[
L_*(s) - 1=C\cdot \frac{J_1(\sqrt{c} s)}s,
\]
where $C\in \BR$ is to be determined.
Since $L_*-1>0$ on $[0,R)$, we must have $\sqrt{c}R=j$ and $C>0$.
Matching with the condition $L_*'(R) = -2/R$ and using
$J_1'(j)=J_0(j)<0$ and $J_1(j) = 0$, we can determine the coefficient $C$, which yields
\[
L_*(s) = 1 -\f{2}{J_0(j)}\cdot \frac{J_1(j s/R)}{j s/R}\quad \mbox{on }[0,R].
\]
This proves the desired form of $\tilde{F}$.

Recall we proved in Lemma \ref{lem: scaling of tilde F functional} the scaling invariance of the functional $\CQ_2$.
It is also straightforward to show that $\CQ_2=\CQ_2[\tilde{F}]$ enjoys an invariance under arbitrary translation of $\tilde{F}$ in $\BR^4$.
As a result, for any $z_*\in \BR^4$ and $R>0$, the function $L(|z-z_*|/R)$ gives a minimizer of $\CQ_2$ over $\BV$.

Finally, we test \eqref{eqn: E-L equation for tilde F q = 2} with $\tilde{F}$ and find that
\[
\int_{\BR^4} |\na \tilde{F}|^2\,dz = c\int_{\BR^4} \tilde{F}(\tilde{F}-1)_+\,dz = c\int_{\BR^4} (\tilde{F}-1)_+^2 \,dz + c\int_{\BR^4} (\tilde{F}-1)_+\,dz.
\]
On the other hand, integrating \eqref{eqn: E-L equation for tilde F q = 2} on $B_{R}(z_*)$ and using the fact $L_*'(R) = -2/R$ yields that
\[
c\int_{\BR^4} (\tilde{F}-1)_+\,dz
= \int_{B_R(z_*)} -\D_{\BR^4}\tilde{F}\,dz
= \int_{\pa B_R(z_*)} -\f{\pa \tilde{F}}{\pa n}\,d\s(z)
= |\BS^3| R^3\cdot \f{2}{R}.
\]
Here $n$ denotes the unit outer normal vector on $\pa B_R(z_*)$.
Using the definitions of $\CE[\tilde{F}]$, $\CA_2[\tilde{F}]$ and $c$, as well as the facts $|\BS^3| = 2\pi^2$ and $\sqrt{c}R = j$, we find that
\[
\CE[\tilde{F}] = c\int_{\BR^4} (\tilde{F}-1)_+\,dz = 4\pi^2 R^2 = \f{4\pi^2 j^2}{c} = \f{\CA_2[\tilde{F}]}{\CE[\tilde{F}]}\cdot 4\pi^2 j^2,
\]
which implies
\[
\CQ_2[\tilde{F}] = \f{\CE[\tilde{F}]}{\CA_2[\tilde{F}]^{1/2}}= 2\pi j.
\]
The proof is thus completed.
\end{proof}
\end{prop}

\section{The Vorticity Core and the Free Boundary}
\label{sec: geometry}
Now that we have established the existence of the minimizer $\phi\in D_0^{1,2}(\BH)$ of the problem \eqref{eqn: principal problem} for every $q\in[1,+\infty)$, in this section, we turn to study geometric properties of vorticity core $\Om := \{x\in \BH:\,\phi(x)>x_2\}$ and the free boundary $\G := \pa \Om \cap \BH$, which were defined in \eqref{eqn: def of Omega and Gamma intro}.

Recall that any minimizer $\phi\in D_0^{1,2}(\BH)$ of \eqref{eqn: principal problem} should satisfy (see Lemma \ref{lem: Euler-Lagrange for phi})
\beq\label{eqn: minimizer_EL repeat}
-\Delta_\BH \phi = c\cdot
\begin{cases}
(\phi - x_2)_+^{q-1}, &\mbox{if }q\in(1,+\infty),\\ 
\mathds{1}_{\{\phi - x_2> 0\}},&\mbox{if }q = 1,
\end{cases}\quad \mbox{where }
c = c_q[\phi]= \frac{2q}{q+2} \cdot \f{E[\phi]}{A_q[\phi]}.
\eeq
It can be understood as the stream function in $\BH$, with the corresponding vorticity given by $\om = -\Delta_\BH \phi$.
By Proposition \ref{prop: symmetry and monotonicity in z_1}, up to some horizontal shifting, $\phi$ must be even in $x_1$ and strictly decreasing in $|x_1|$;
we shall call such $\phi$ a \emph{centered minimizer}. 
In this section, we will only consider the centered minimizers.

We also recall the definition of the vorticity support $\overline{\Om}$ in \eqref{eqn: def of vorticity support}.
By Lemma \ref{lem: properties for phi}, $\overline{\Om}$ is a non-empty, bounded, and closed set in $\BR^2$, contained in $\overline{\BH}$.

\subsection{Characterization of the vorticity core}
This part will be devoted to providing characterizations of the set $\Om = \{\phi - x_2>0\}$ and its closure.
We first show that $\Om$ is simply connected.

\begin{lem}\label{lem: simply_connected}
Let $q\in[1,+\infty)$ and let $\phi$ be a centered minimizer of \eqref{eqn: principal problem}.
Define $\Om\subset \BH$ as in \eqref{eqn: def of Omega and Gamma intro}.
Then there exists some bounded function $l:(0,+\infty)\to [0,+\infty)$ such that
\beq
\Om =\big\{(x_1,x_2)\in \BH:\,x_2> 0,\ |x_1|< l(x_2)\big\}.
\label{eqn: introducing function l}
\eeq
Moreover, $\Om$ is simply connected.

\begin{proof}
By Proposition \ref{prop: symmetry and monotonicity in z_1}, a centered minimizer $\phi$ is strictly decreasing in $|x_1|$.
By Lemma \ref{lem: properties for phi}, $\Om$ is bounded.
Then it follows immediately that there exists a bounded function $l:(0,+\infty)\to [0,+\infty)$ such that \eqref{eqn: introducing function l} holds.

In order to prove that $\Om$ is simply connected, thanks to \eqref{eqn: introducing function l},
it suffices to show that
$\{x_2>0:\, l(x_2) > 0\}$ is connected.
Indeed, if this is true, given any closed curve $\g:[0,1]\to \Om$, we denote $\g(s) = (x_1(s),x_2(s))$ for $s\in [0,1]$.
Then a homotopy $t\mapsto \g_t\subset \Om$ for $t\in [0,1]$ defined by $\g_t(s):=((1-t)x_1(s),x_2(s))$ continuously changes $\g$ into $\g_1$ in $\Om$.
The image of $\g_1$ lies in $\{0\}\times \{x_2>0:\, l(x_2) > 0\}$, so it can be further shrunk continuously to a single point due to the connectedness of the set $\{x_2>0:\, l(x_2) > 0\}$.

For $q\in[1,2]$,
the connectedness of the set $\{x_2>0:\, l(x_2) > 0\}$ follows directly from Proposition \ref{prop: monotonicity in r} and Proposition \ref{prop: q = 2}.
In fact, in this case, the function $x_2\mapsto \phi(x_1,x_2)/x_2$ is strictly decreasing in $(0,+\infty)$.
Hence, the function $l$ is decreasing in $(0,+\infty)$, which implies the desired claim.

Next consider $q>2$, and
we prove by contradiction.
Suppose that $\{x_2>0:\, l(x_2) > 0\}$ is not connected.
Then there exist two disjoint non-empty open sets $D_{1,0},D_{2,0}\subset (0,+\infty)$, such that
$\{x_2>0:\, l(x_2) > 0\} = D_{1,0}\cup D_{2,0}$.
Define $D_i:= \Om\cap (\BR\times D_{i,0})$ for $i = 1,2$.
Then $D_1$ and $D_2$ are disjoint non-empty open sets in $\BH$, and $\Om = D_1 \cup D_2$.
Define
\[
h_i := (\phi - x_2)_+\cdot \mathds{1}_{D_i},\quad i=1,2.
\]
Apparently, $h_1,h_2\in D_0^{1,2}(\BH)$, $\|h_1\|_{L^q(\BH)},\|h_2\|_{L^q(\BH)}>0$, and $\|h_1\|_{L^q(\BH)}^q + \|h_2\|_{L^q(\BH)}^q = A_q[\phi]$. For some constant $a_1,a_2>0$ to be determined and for sufficiently small $\e>0$ such that $\e a_1,\e a_2 \in(0,1)$, we consider a perturbed candidate
$\phi_{\e} := \phi + \e a_1 h_1 - \e a_2 h_2$.
We compute that
\begin{align*}
A_q[\phi_\e]&= \int_{D_1} (\phi + \e a_1 h_1-x_2)^q\,dx + \int_{D_2} (\phi- \e a_2 h_2-x_2)^q\,dx\\
&= (1+\e a_1)^q \|h_1\|_{L^q(\BH)}^q + (1 - \e a_2)^q \|h_2\|_{L^q(\BH)}^q,
\end{align*}
and
\begin{align*}
 E[\phi_\e] &= E[\phi] + \sum_{i=1,2}\left((-1)^{i-1}\e a_i\int_{D_i} \nabla h_i \cdot \nabla \phi\,dx + \e^2a_i^2 E[h_i]\right) \\
 &= E[\phi] + \sum_{i=1,2}\left((-1)^{i-1}\e a_i\int_{D_i} h_i \cdot (-\Delta)\phi\,dx + \frac{1}{2}\e^2a_i^2 \int_{D_i} h_i \cdot (-\Delta)h_i\,dx\right)\\
 &= E[\phi] + \sum_{i=1,2}\left((-1)^{i-1}\e a_i + \frac{1}{2}\e^2a_i^2\right)c\|h_i\|_{L^q(\BH)}^q,
\end{align*}
where $c > 0$ is given in \eqref{eqn: minimizer_EL repeat}.
It follows that
\[
\left. \f{d}{d\e} A_q[\phi_\e] \right|_{\e=0} = q\Big(a_1\|h_1\|_{L^q}^q - a_2\|h_2\|_{L^q}^q\Big),\quad
\left. \f{d^2}{d\e^2} A_q[\phi_\e]  \right|_{\e=0} = q(q-1)\Big(a_1^2\|h_1\|_{L^q}^q + a_2^2\|h_2\|_{L^q}^q\Big),\\
\]
and
\[
\left. \f{d}{d\e} E[\phi_\e] \right|_{\e=0} = c\Big(a_1\|h_1\|_{L^q}^q - a_2\|h_2\|_{L^q}^q\Big),\quad
\left. \f{d^2}{d\e^2} E[\phi_\e] \right|_{\e=0}
= c\Big(a_1^2\|h_1\|_{L^q}^q + a_2^2\|h_2\|_{L^q}^q\Big).
\]
Since $\phi$ is a minimizer of \eqref{eqn: principal problem}, for any $a_1,a_2>0$, we must have
\[
\left.\frac{d}{d\e} Q_q[\phi_\e]\right|_{\e=0} = 0.
\]
However, if we choose $a_1 := \|h_2\|_{L^q}^q$ and $a_2 :=\|h_1\|_{L^q}^q$, then a direct calculation yields, for $q>2$,
\[
\left.\frac{d^2}{d\e^2} Q_q[\phi_\e]\right|_{\e=0} = -(q-2)c \|h_1\|_{L^q}^q\|h_2\|_{L^q}^qA_q[\phi]^{q/(q+2)} < 0.
\]
This contradicts the fact that $\phi$ minimizes \eqref{eqn: principal problem}.
The lemma is thus proved.
\end{proof}
\end{lem}

Next, we argue that $\overline{\Om}$ intersects with the $x_1$-axis at least along a non-trivial segment, i.e., the vorticity support touches the horizontal axis.
For $q\in[1,2]$, this is immediate.
Indeed,
for every centered minimizer $\phi$, by Proposition \ref{prop: monotonicity in r} and Proposition \ref{prop: q = 2}, the function $\phi(x)/x_2$ is decreasing in $x_2$, so $\overline{\Om}$ must contain its projection onto the $x_1$-axis, which is a finite segment due to \eqref{eqn: introducing function l}.
Nevertheless, the following lemma, which essentially restates \cite[Lemma 4.9]{ACJSW26} (see also \cite{CJS25a,CJS25b}), establishes the desired axis-touching property for all $q\in[1,+\infty)$ by showing that $\Om$ contains at least a small half-disk centered at the origin.
We present the proof for completeness.

\begin{lem}
\label{lem: axis_touching}
For all $q\in [1,+\infty)$, every centered minimizer $\phi$ of \eqref{eqn: principal problem} satisfies $\pa_{x_2}\phi(0,0)>2$.
As a result, for every centered minimizer $\phi$, there exists some $\delta>0$ such that $\{x\in \BH:\, |x|< \d \} \subset \Om$.

\begin{proof}
Recall that $\omega = -\Delta\phi$. Let us define
\[
\eta(x) := \frac{1}{2\pi}\int_{\BH}\ln\left((x_1-y_1)^2 + (x_2+y_2)^2\right)\cdot  \omega(y)\, dy,
\]
and thus
\[
\pa_{x_2}\eta(x) = \frac{1}{\pi}\int_{\BH} \frac{x_2 + y_2}{(x_1-y_1)^2 + (x_2+y_2)^2} \cdot \omega(y) \,dy.
\]
It is straightforward to check that $\eta$ and $\pa_{x_2} \eta$ are both harmonic in $\BH$, and $\pa_{x_2} \eta(x_1,0) \equiv \pa_{x_2}\phi(x_1,0)$.
Since the function $\phi(x)/x_2$ is decreasing in $|x_1|$ for all $x_2>0$ and $\phi(x_1,0)\equiv 0$, it follows that
\[
\pa_{x_2} \eta(0,0) = \pa_{x_2}\phi(0,0) = \sup_{x_1\in \R}\, \pa_{x_2}\phi(x_1,0).
\]
Moreover, since $\pa_{x_2}\eta(x)\geq 0$ on $\BH$ and $\pa_{x_2}\eta(x)\to 0$ as $|x|\to +\infty$, the strong maximum principle gives
\[
\pa_{x_2}\eta(x) < \sup_{x_1\in \R}\, \pa_{x_2}\eta(x_1,0) = \pa_{x_2}\eta(0,0) = \pa_{x_2}\phi(0,0).
\]

Next, we use the fact $\pa_{x_1}\phi(x_1,0)\equiv 0$ and the divergence theorem to derive that
\begin{align*}
\int_\BH\omega \pa_{x_2}\phi\, dx
& = \int_\BH -\Delta\phi\cdot  \pa_{x_2}\phi\, dx
= \f{1}{2}\int_\R(\pa_{x_2}\phi(x_1,0))^2\, dx_1 \\
& = \f{1}{2}\int_\R \pa_{x_2} \eta(x_1,0) \pa_{x_2}\phi(x_1,0) - \pa_{x_1} \eta(x_1,0) \pa_{x_1}\phi(x_1,0)\, dx_1\\
& = \f{1}{2}\int_\BH -\di\Big(\pa_{x_2} \eta \na \phi + \pa_{x_2}\phi \na \eta \Big) + \pa_{x_2}\big(\na \eta\cdot \na \phi\big) \, dx\\
& = \f{1}{2} \int_\BH \pa_{x_2} \eta\cdot (-\Delta)\phi +  \pa_{x_2}\phi\cdot (-\Delta)\eta \, dx \\
& = \f{1}{2} \int_\BH \om \pa_{x_2} \eta\, dx.
\end{align*}
We also have
\[
\int_\BH\omega \pa_{x_2}\phi\, dx - \int_\BH \om\,dx
= \int_\BH\omega \pa_{x_2}(\phi-x_2)\, dx
= \f{c}{q} \int_{\{\phi-x_2>0\}}  \pa_{x_2}\big((\phi-x_2)^q\big)\, dx
= 0.
\]
Hence,
\[
1 = \f{\int_\BH\omega \pa_{x_2}\phi\, dx}{\int_\BH \om\,dx}
= \f{1}{2}\cdot \f{\int_\BH \om \pa_{x_2} \eta\, dx}{\int_\BH \om\,dx}< \f{1}{2}\sup_{x_1\in \R}\, \pa_{x_2}\eta(x_1,0)
= \frac{1}{2}\pa_{x_2}\phi(0,0).
\]
This proves $\pa_{x_2}\phi(0,0)>2$.

Since $\phi\in C^1(\overline{\BH})$ by Lemma \ref{lem: properties for phi}, it immediately follows that $\pa_{x_2}\phi(x)>1$ for $|x|< \delta$ for some $\delta>0$, which further implies $\{x\in \BH:\, |x|<\delta \} \subset \Om$.
\end{proof}
\end{lem}

\begin{prop}
\label{prop: Omega_characterization}
Given $q\in[1,+\infty)$, let $\phi$ be a centered minimizer of \eqref{eqn: principal problem}, and
define $\Om$ as in \eqref{eqn: def of Omega and Gamma intro}.
Let $l:(0,+\infty)\to [0,+\infty)$ be defined as in Lemma \ref{lem: simply_connected}.
Then the following holds.
\begin{enumerate}
\item
The function $l$ can be extended to $[0,+\infty)$ as a continuous function.

\item There exists some $r_*>0$, such that
$l> 0$ on $[0,r_*)$ while $l\equiv 0$ on $[r_*,+\infty)$, and
\begin{equation}
\label{eqn: vorticity_support_characterization}
\overline{\Om}
= \big\{(x_1,x_2)\in\overline{\BH}:\, 0\leq x_2\leq r_*,\ |x_1|\leq l(x_2)\big\}.
\end{equation}
\end{enumerate}

\begin{proof}
By Lemma \ref{lem: properties for phi}, $\Om$ is bounded.
Let $r_* := \sup\{x_2>0: (x_1,x_2)\in \Omega\} \in (0,+\infty)$.
By Lemma \ref{lem: simply_connected} and Lemma \ref{lem: axis_touching}, $\{0\}\times (0,r_*)\subset \Om$, and there exists $l_0\in (0,+\infty)$, such that $\overline{\Om}\cap \{(x_1,0):\, x_1\in \BR\} = [-l_0,l_0]\times \{0\}$.
We additionally define $l(0) : = l_0$.
Then by Lemma \ref{lem: simply_connected}, $l > 0$ on $[0,r_*)$ and $l \equiv 0$ on $[r_*,+\infty)$.

In what follows, we prove $l\in C([0,+\infty))$ and \eqref{eqn: vorticity_support_characterization}.
Let $\tilde{\phi}$ be the odd extension of $\phi$ to the whole $\BR^2$ as in Lemma \ref{lem: properties for phi}, and define
\beq
F(x_1,x_2) :=
\begin{cases}
\f1{x_2}\phi(x_1,x_2) &\mbox{if }x_2>0,\\
\pa_{x_2}\tilde{\phi}(x_1,0) & \mbox{if }x_2 = 0.
\end{cases}
\label{eqn: def of F}
\eeq
In fact, with $\tilde{F}:= \CL \phi$ that enjoys the regularity in Lemma \ref{lem: regularity for F}, we have $F(x_1,x_2) = \tilde{F}(x_1,x_2,0,0)$ for all $(x_1,x_2)\in \overline{\BH}$; see Lemma \ref{lem: properties for phi} and Proposition \ref{prop: isometry properties and equivalence after 4D lifting}.
By Lemma \ref{lem: regularity for F}, $F$ is continuous in $\overline{\BH}$.
By Proposition \ref{prop: symmetry and monotonicity in z_1}, $F(x_1,x_2)$ is even in $x_1$ and strictly decreasing in $|x_1|$ for all $x_2\geq 0$.
Combining the definition of $l$ in \eqref{eqn: introducing function l} with the continuity and strict monotonicity of $F$, we find that for any $x_2\in (0,r_*]$,
\begin{equation}\label{eq:F_level_set}
F(x_1,x_2)
\begin{cases}
>1,&\mbox{if }x_1\in (-l(x_2),l(x_2)),\\
=1,&\mbox{if }x_1 = \pm l(x_2),\\
<1,&\mbox{if }x_1\in [-l(x_2),l(x_2)]^c.
\end{cases}
\end{equation}
Since $\overline{\Om} = \overline{\{x\in \BH: \, F(x)>1\}}$, \eqref{eq:F_level_set} also hold for $x_2 = 0$ because of the definition $l(0) = l_0$ and also the continuity and strict monotonicity of $F$.
Then \eqref{eqn: vorticity_support_characterization} follows from \eqref{eq:F_level_set} as well as the continuity and strict monotonicity of $F$.

If $l$ is not continuous at some $x_2^*\in [0,r_*]$, then
\[
l^+:= \limsup_{x_2\to x_2^*} l(x_2) > \liminf_{x_2\to x_2^*} l(x_2) =: l^-.
\]
By the continuity of $F$, $F(l^+,x_2^*) = 1 = F(l^-,x_2^*)$, which contradicts the strict monotonicity of $F$.
This shows $l\in C[0,r_*]$.
Since $l\equiv 0$ on $[r_*,+\infty)$, we conclude that $l\in C([0,+\infty))$.
\end{proof}
\end{prop}

\subsection{Characterizations of the free boundary}
In this part, we study the free boundary $\G = \pa \Om \cap \BH$ of a centered minimizer $\phi$ of \eqref{eqn: principal problem}.
The following lemma is straightforward given the results above.
\begin{lem}
\label{lem: free boundary as a graph}
Given $q\in[1,+\infty)$, let $\phi$ be a centered minimizer of \eqref{eqn: principal problem}, and let
$\Om$ and $\G$ be defined as in \eqref{eqn: def of Omega and Gamma intro}.
Define $l$ and $r_*$ as in Lemma \ref{lem: simply_connected} and  Proposition \ref{prop: Omega_characterization}.
Let $F$ be given by \eqref{eqn: def of F}.

\begin{enumerate}
\item It holds that
\begin{equation}\label{eqn: boundary_characterization}
\G = \big\{(x_1,x_2)\in\BH:\, 0<x_2\leq r_*,\,|x_1|=l(x_2)\big\} = \big\{x\in \BH:\, F(x)= 1\big\}.
\end{equation}

\item Let $\psi: = \phi-x_2$.
Then $\na \psi(x)\neq 0$ along $\G$.

\item $l\in C^1_{loc}(0,r_*)$.

\item For $q\in[1,2]$, $l'<0$ on $(0,r_*)$.
As a result, with $l_0=l(0)$, there exists an even function $f:[-l_0,l_0]\to [0,r_*]$, such that $\G=\{(x_1,f(x_1))\in \BH:\, x_1\in (-l_0,l_0)\}$, and $f'(x_1)<0$ for $x_1\in (0,l_0)$.
Besides, $\Om=\{(x_1,x_2)\in \BH:\, x_1\in (-l_0,l_0),\, x_2\in (0,f(x_1))\}$.
\end{enumerate}

\begin{proof}
The claim \eqref{eqn: boundary_characterization} follows directly from \eqref{eqn: introducing function l}, \eqref{eqn: vorticity_support_characterization}, and the fact $F(x)$ is decreasing in $|x_1|$.

To prove $\na \psi \neq 0$ on $\G$, we take $x = (x_1,x_2)\in \G$.
If $x_1\neq 0$ (in this case $x_2 \in (0,r_*)$), by Proposition \ref{prop: symmetry and monotonicity in z_1}, $\pa_{x_1}F(x) \neq 0$, so $\pa_{x_1}\psi(x) = x_2 \pa_{x_1}F(x) \neq 0$.
If $x_1 = 0$ (in fact, in this case, $x_2 = r_*$), by Proposition \ref{prop: Omega_characterization}, the set $\BH\setminus \overline{\Om}$ satisfies the interior ball condition at $x = (0,x_2)$, and by \eqref{eqn: minimizer_EL repeat} and the definition of $\Om$, $\psi$ is non-positive and harmonic in $\BH\setminus \overline{\Om}$ while $\psi = 0$ along its boundary.
Hence, by the Hopf's lemma, $\pa_{x_2}\psi(x) < 0$ at $x=(0,x_2)$, so $\na \psi(x)\neq 0$ there.

By Lemma \ref{lem: regularity for F}, we at least have $F\in C^1_{loc}(\BH)$.
For $x_2\in (0,r_*)$, by \eqref{eqn: boundary_characterization} and the fact $\pa_{x_1} F(l(x_2),x_2) < 0$ due to Proposition \ref{prop: symmetry and monotonicity in z_1}, we use the implicit function theorem to obtain that $l\in C^1_{loc}(0,r_*)$.

For $q\in[1,2]$, by Proposition \ref{prop: symmetry and monotonicity in z_1}, Proposition \ref{prop: monotonicity in r}, and Proposition \ref{prop: q = 2}, $\pa_{x_1}F(x_1,x_2)<0$ and $\pa_{x_2}F(x_1,x_2)<0$ for all $x_1,x_2>0$.
By \eqref{eq:F_level_set} and the implicit function theorem, we obtain that, for any $x_2\in(0,r_*)$,
\[
l'(x_2) = -\f{\pa_{x_2}F(l(x_2),x_2)}{\pa_{x_1}F(l(x_2),x_2)} <0,
\]
which implies that $l$ is strictly decreasing on $[0,r_*]$.
The desired $f$ can be defined as $f(x_1):=l^{-1}(|x_1|)$ on $[-l_0,l_0]$, and its properties can be derived from those of $l$.
This completes the proof.
\end{proof}
\end{lem}

We now show that $\G$ is a locally analytic curve in $\BH$.

\begin{prop}[Local analyticity of the free boundary]
\label{prop: boundary_characterization}
Given $q\in[1,+\infty)$, let $\phi$ be a centered minimizer of \eqref{eqn: principal problem}, and let
$\Om$ and $\G$ be defined as in \eqref{eqn: def of Omega and Gamma intro}.
Then $\Gamma$ is locally analytic in $\BH$.
This combined with Lemma \ref{lem: free boundary as a graph} implies $l = l(x_2)$ is locally analytic in $(0,r_*)$, where $l$ and $r_*$ are determined as in Proposition \ref{prop: Omega_characterization}.

\begin{proof}
Let $F$ be defined as in \eqref{eqn: def of F}.

First we consider the case $q = 1$.
By Proposition \ref{prop: monotonicity in r} and Proposition \ref{prop: q = 2}, $\pa_{x_2}F<0$ in $\BH$; by Lemma \ref{lem: regularity for F}, $F\in C^{1,\al}_{loc}(\BH)$ for any $\al\in (0,1)$.
Hence, by the implicit function theorem, the function $f$ introduced in Lemma \ref{lem: free boundary as a graph} belongs to $C_{loc}^{1,\al}(-l_0,l_0)$.
Using an identical argument as in \cite[Theorem 5.2 and Lemma 5.3]{HT25}, one can show that $f$ is locally analytic in $(-l_0,l_0)$.
This implies the desired local analyticity of $\G$, and thus that of $l$ in $(0,r_*)$ as $l'<0$.

For $q>1$, by Lemma \ref{lem: regularity for F} and Proposition \ref{prop: q = 2}, $F\in C^{2,\b}_{loc}(\BH)$ with $\b:=\min\{q-1,1\}$.
Define $\psi := \phi - x_2 = x_2(F-1)$ as in Lemma \ref{lem: free boundary as a graph}, so that $\G=\{x\in \BH:\,\psi(x)=0\}$.
We have $\psi\in C^{2,\b}_{loc}(\BH)$.
Let $u := -\na^\perp \psi$.
Then $u\in C^{1,\b}_{loc}(\BH)$, $\di u = 0$, $u\cdot \na \psi = 0$ in $\BH$, and $u\cdot n = 0$ along $\pa \BH$ where $n := (0,-1)$ denotes the unit outer normal vector along $\pa \BH$.
By \eqref{eqn: minimizer_EL repeat}, $\om:=-\Delta \psi = c(\psi)_+^{q-1}$, so $u$ and $\om$ satisfies the steady transport equation $u\cdot \na \om = 0$ in $\BH$.
Let $v(x,t) := u(x-(t,0))+(1,0)$ and $w(x,t) := \om(x-(t,0))$.
Then $v$ and $w$ solve
\[
\pa_t w(x,t) + v(x,t)\cdot \na w(x,t) = 0,\quad
v(x,t) = -\na^\perp (-\D_\BH)^{-1} w(x,t),
\]
and $v\cdot n = 0$ along $\pa \BH$.
This implies that $v$ is a solution to the 2-D incompressible Euler equation in $\BH$.
Given an arbitrary $x_*\in \G$, let $X = X(t)$ solve
\[
\f{dX}{dt} = u(X(t)),\quad X(0) = x_*.
\]
Then $\psi(X(t))$ is constant in time, which implies that $X(t)\in \G$.
Moreover, by Lemma \ref{lem: properties for phi}, $|u| = |\na \psi|\to 1$ as $|x|\to +\infty$, so $u\in C(\overline{\BH})$, which implies that $X = X(t)$ is locally bounded.
Let $Y(t) := X(t)+(t,0)$. 
It satisfies
\[
\f{dY}{dt} = v(Y(t),t),\quad Y(0) = x_*,
\]
i.e., $Y=Y(t)$ is a particle trajectory in the flow $v = v(x,t)$ which satisfies $v(\cdot,t)\in C_{loc}^{1,\b}(\overline{\BH})$ with $\b\in (0,1]$.
Since $\na u$ is locally bounded in $\BH$ (and so is $\na v$), by \cite[Theorem 1.1]{CVW15}, $Y = Y(t)$ is analytic in $t$, so $X =X(t)$ is analytic as well.
Since Lemma \ref{lem: free boundary as a graph} gives that $u = -\na^{\perp}\psi \neq 0$ along $\G$, $\G$ is locally analytic.

The local analyticity of $l$ in $(0,r_*)$ follows from the local analyticity of $\G$ and the facts \eqref{eqn: boundary_characterization} and $l\in C^1_{loc}(0,r_*)$ from Lemma \ref{lem: free boundary as a graph}.
\end{proof}
\end{prop}

Next we prove that, for all $q\in[1,+\infty)$ and every minimizer $\phi$ of \eqref{eqn: principal problem}, the free boundary $\G$ meets with the $x_1$-axis perpendicularly, i.e., the two contact angles between $\Gamma = \pa\Omega \cap\BH$ and the $x_1$-axis at $(\pm l_0,0)$ are both of 90 degrees, where $l_0 = l(0)$.
Given
\eqref{eqn: boundary_characterization}, it suffices to show that $l'_+(0) =\lim_{x_2\to0^+} l'(x_2)= 0$, where $l'_+$ denotes the right-derivative.
The case $q>1$ is relatively easier due to the higher regularity of $\phi$ and its four dimensional lifting $\tilde{F}$, while the case $q=1$ requires a more careful analysis.
We will handle these two cases separately.

\begin{prop}[The 90-degree contact angles, $q\in (1,+\infty)$]
\label{prop:perpendicular_q>1}
Given $q\in(1,+\infty)$, let $\phi$ be a centered minimizer of \eqref{eqn: principal problem}.
Let $l$ be defined as in Lemma \ref{lem: simply_connected} and Proposition \ref{prop: Omega_characterization}.
Then $l'_+(0) = 0$, where $l'_+(0)$ denotes the right derivative of $l$ at $x_2=0$.
Moreover,
\begin{enumerate}
\item If $q$ is an odd integer, $l\in C_{loc}^{q-1,\al}([0,r_*))$ for all $\al\in (0,1)$;

\item If $q$ is an even integer, $l\in C^{q,\al}_{loc}([0,r_*))$ for all $\al\in (0,1)$;

\item If $q$ is not an integer, $l\in C^{\lfloor q\rfloor,q-\lfloor q\rfloor}_{loc}([0,r_*))$.
\end{enumerate}

\begin{proof}
Let $F$ be defined as in \eqref{eqn: def of F}, but this time we also extend it evenly to the whole $\BR^2$.
Let $\tilde{F}:= \CL \phi$.
By Lemma \ref{lem: regularity for F}, for all $q>1$, at least we have $\tilde{F}\in C^1_{loc}(\BR^4)$.
Hence, we have $F(x_1,x_2) = \tilde{F}(x_1,x_2,0,0)$; see Lemma \ref{lem: properties for phi} and Remark \ref{rmk: inverse of L when tilde F is continuous and regularity of phi}.

We also make an even extension of $l$ to $\BR$.
By \eqref{eqn: boundary_characterization} and the continuity of $F$, for any $x_2\in [-r_*,r_*]$, $F(l(x_2),x_2) = 1$, and in particular, $F(l_0,0) = 1$.
By Proposition \ref{prop: symmetry and monotonicity in z_1}, $\pa_{z_1}\tilde{F}(z_1,\hat z)<0$ in $\{z_1>0\}$, so $\pa_{x_1} F(x_1,x_2)<0$ in $\{x_1>0\}$.
Also recall that, in Lemma \ref{lem: regularity for F}, we established the local regularity of $\tilde{F}$ in $\BR^4$, and thus the local regularity of $F$ of $\BR^2$.
Hence, by the implicit function theorem,
there exists $\d\in (0,r_*)$ such that the following holds.
\begin{itemize}
\item
If $q$ is an odd integer, $l\in C^{q-1,\al}(-\d,\d)$ for all $\al\in (0,1)$;

\item
If $q$ is an even integer, $l\in C^{q,\al}(-\d,\d)$ for all $\al\in (0,1)$;

\item
If $q$ is not an integer, $l\in C^{\lfloor q\rfloor,q-\lfloor q\rfloor}(-\d,\d)$.
\end{itemize}
Since $q>1$ and $l = l(x_2)$ is even on $(-\d,\d)$, in all these cases, we have $l'(0) = 0$.
Then the desired claims follow by restricting the above regularity results on $x_2\geq 0$ and then combining with the local analyticity of $l$ in $(0,r_*)$ due to Proposition \ref{prop: boundary_characterization}.
\end{proof}
\end{prop}

\begin{prop}[The 90-degree contact angles, $q=1$]
\label{prop:perpendicular_q=1}
Let $q = 1$, and let $\phi$ be a centered minimizer of \eqref{eqn: principal problem}.
Define $l$ and $r_*$ as in Lemma \ref{lem: simply_connected} and Proposition \ref{prop: Omega_characterization}.
Then $l'_+(0) = \lim_{x_2\to 0^+} l'(x_2) = 0$.
As a result, $l\in C^1_{loc}([0,r_*))$.

More specifically, let $f:[-l_0,l_0]\to [0,r_*]$ be defined as in Lemma \ref{lem: free boundary as a graph}.
Then there exist some constants $C_1>C_2>0$ such that, for $x_1\in(l_0/2,l_0)$,
\begin{equation}\label{eq:f_derivative_asymptotic}
C_2\ln\left(1+\frac{1}{l_0-x_1}\right)\leq -f'(x_1)\leq C_1\ln\left(1+\frac{1}{l_0-x_1}\right).
\end{equation}
\end{prop}

We will need a few quantitative estimates to prove this result.
Let us fix $q = 1$ in the rest of this subsection, and
assume that $\phi$ is a centered minimizer of \eqref{eqn: principal problem}.
Recall that $\phi$ satisfies \eqref{eqn: minimizer_EL repeat}.
By virtue of Lemma \ref{lem: scaling of phi functional},
by suitably rescaling $\phi$, we may assume $c=1$ in \eqref{eqn: minimizer_EL repeat} without loss of generality.
As a result, $\phi$ has the integral representation
\begin{align*}
\phi(x_1,x_2) &= \frac{1}{4\pi}\int_\Omega \ln\frac{(x_1-y_1)^2+(x_2+y_2)^2}{(x_1-y_1)^2+(x_2-y_2)^2}\, dy\\
&=  \frac{1}{4\pi}\int_{-l_0}^{l_0}\int_0^{f(y_1)} \ln\frac{(x_1-y_1)^2+(x_2+y_2)^2}{(x_1-y_1)^2+(x_2-y_2)^2}\, dy_2\, dy_1,
\end{align*}
and the corresponding $F=\phi/x_2$ defined in \eqref{eqn: def of F} reads
\begin{equation}\label{eq:F_integral_formula}
F(x_1,x_2) = \frac{1}{4\pi x_2}\int_{-l_0}^{l_0}\int_0^{f(y_1)} \ln\frac{(x_1-y_1)^2+(x_2+y_2)^2}{(x_1-y_1)^2+(x_2-y_2)^2}\, dy_2 \,dy_1.
\end{equation}
Here we used Lemma \ref{lem: free boundary as a graph}.
Also recall that $f$ is even on $[-l_0,l_0]$, $f(0) = r_*$ and $f'<0$ on $(0,l_0)$, and $f$ satisfies $F(x_1,f(x_1)) \equiv 1$ on $[-l_0,l_0]$.
By Proposition \ref{prop: boundary_characterization}, $f$ is locally analytic in $(-l_0,l_0)$.

The next few lemmas provide upper and lower bounds for the derivatives of $F$, which will be used to prove \eqref{eq:f_derivative_asymptotic}.
Most of their proofs are based on a direct analysis of the integral formula in \eqref{eq:F_integral_formula} and can be found in \cite{HT25}.

\begin{lem}
\label{lem:F_derivative_bound_1}
There exists some universal constant $C_*>0$, which does not depend on $\phi$, such that, for all $x_1,x_2>0$,
\[
 0< -\pa_{x_1}F(x_1,x_2) \leq C_* \left(1 + \ln\left (1+\frac{f(0)}{x_2}\right)\right),
\]
and for all $(x_1,x_2)\in \BH$,
\[
0<-\pa_{x_2}F(x_1,x_2) \leq C_*.
\]

\begin{proof}
The strict positivity of $-\pa_{x_1}F(x_1,x_2)$ and $-\pa_{x_2}F(x_1,x_2)$ in the indicated regions are shown in Proposition \ref{prop: symmetry and monotonicity in z_1} and Proposition \ref{prop: monotonicity in r}, while the claimed upper bounds follow directly from \cite[Lemma 4.1 and Lemma 4.4]{HT25}.
In particular, one can check the proofs there in \cite{HT25} to see that the constant $C_*$ does not depend on $f$ or $l_0$ in \eqref{eq:F_integral_formula} (and thus not on $\phi$ either).
\end{proof}
\end{lem}

\begin{lem}\label{lem:F_derivative_bound_2}
There exists some constant $C>0$ that depends on $\phi$ such that, for all $x_1\in[0,l_0]$ and $x_2\in (0,f(0)]$,
$-\pa_{x_1}F(x_1,x_2) \geq  Cx_1$.

\begin{proof}
The argument is similar to the proof of \cite[Lemma 4.2]{HT25}.
We use \eqref{eq:F_integral_formula} and the relation between $f$ and $l$ (see Lemma \ref{lem: free boundary as a graph}) to compute that
\begin{align*}
&\;-\pa_{x_1}F(x_1,x_2) \\
= &\; -\frac{1}{4\pi x_2}\int_0^{f(0)}\int_{-l(y_2)}^{l(y_2)} \pa_{x_1} \left(\ln\frac{(x_1-y_1)^2+(x_2+y_2)^2}{(x_1-y_1)^2+(x_2-y_2)^2}\right) dy_1 \,dy_2\\
= &\; \frac{1}{4\pi x_2}\int_0^{f(0)}\int_{-l(y_2)}^{l(y_2)} \pa_{y_1} \left(\ln\frac{(x_1-y_1)^2+(x_2+y_2)^2}{(x_1-y_1)^2+(x_2-y_2)^2}\right) dy_1 dy_2\\
= &\; \frac{1}{4\pi x_2}\int_0^{f(0)} \ln\left(\frac{(x_1-l(y_2))^2+(x_2+y_2)^2}{(x_1-l(y_2))^2+(x_2-y_2)^2}\cdot \frac{(x_1+l(y_2))^2+(x_2-y_2)^2}{(x_1+l(y_2))^2+(x_2+y_2)^2}\right) dy_2\\
= &\; \frac{1}{4\pi x_2}\int_0^{f(0)} \ln\left(1 + \frac{16x_1x_2l(y_2)y_2}{\big((x_1-l(y_2))^2+(x_2-y_2)^2\big)\big((x_1+l(y_2))^2+(x_2+y_2)^2\big)}\right) dy_2.
\end{align*}
For $x_1\in[0,l_0]$ and $x_2\in (0,f(0)]$, since $y_2\in [0,f(0)]$ and $l(y_2)\in [0,l_0]$,
it follows that
\begin{align*}
-\pa_{x_1}F(x_1,x_2)
&\geq \f{1}{4\pi x_2}\int_0^{f(0)} \ln\left(1 + \f{4x_1x_2l(y_2)y_2}{(l_0^2+f(0)^2)^2}\right) dy_2\\
&\geq \f{1}{4\pi x_2}\int_0^{f(0)} \f{2x_1x_2l(y_2)y_2}{(l_0^2+f(0)^2)^2}\, dy_2\\
&= \f{x_1}{2\pi}\int_0^{f(0)} \frac{l(y_2)y_2}{(l_0^2+f(0)^2)^2}\, dy_2 =: Cx_1,
\end{align*}
where
\[
C = \frac{1}{2\pi}\int_0^{f(0)} \frac{l(y_2)y_2}{(l_0^2+f(0)^2)^2}\, dy_2 >0.
\]
In the second inequality above, we used the fact that $\ln(1+a)\geq a/2$ for $a\in [0,1]$.
\end{proof}
\end{lem}

The next lemma provides a non-degenerate lower bound for the function $f$, which is useful in deriving finer lower bounds for $-\pa_{x_1}F$ and $-\pa_{x_2}F$.

\begin{lem}\label{lem:f_lower_bound}
There exists some constant $d>0$ that depends on $\phi$ such that, for $x_1\in[-l_0,l_0]$,
$f(x_1)\geq d(l_0 - |x_1|)$.

\begin{proof}
By the evenness and monotonicity of $f$ and the mean value theorem, it suffices to show that $-f'(x_1) \geq 2d$ for $x_1\in (l_0/2,l_0)$ with some $d>0$ that depends on $\phi$. In fact, we have by Lemma \ref{lem:F_derivative_bound_1}, Lemma \ref{lem:F_derivative_bound_2}, and the implicit function theorem that, for $x_1\in[l_0/2,l_0)$,
\[
-f'(x_1) = \frac{-\pa_{x_1}F(x_1,f(x_1))}{-\pa_{x_2}F(x_1,f(x_1))}\geq \frac{Cx_1}{C_*}
\geq \frac{Cl_0}{2C_*}>0,
\]
which implies the desired lower bound for $f$ with $d = Cl_0/(4C_*)$.
\end{proof}
\end{lem}

\begin{lem}\label{lem:F_derivative_bound_3}
Let $d>0$ be the constant given in Lemma \ref{lem:f_lower_bound}.
There exists some constant $C_d>0$ that only depends on $d$ such that, for all $x_1\in[0,l_0)$ and $x_2\in (0,f(0)]$,
\[
-\pa_{x_1}F(x_1,x_2)\geq C_d\,\frac{l_0x_1}{l_0^2 + f(0)^2} \ln\left(1 + \frac{l_0^2}{(l_0-x_1)^2+x_2^2}\right),
\]
and
\[
-\pa_{x_2}F(x_1,x_2) \geq C_d\min\left\{1\,,\,\frac{l_0^3}{f(0)^3}\right\}.
\]

\begin{proof}
With the lower bound for $f$ in Lemma \ref{lem:f_lower_bound},
these desired estimates can be obtained by following the proofs of \cite[Lemma 4.2 and Lemma 4.3]{HT25} (with a simple adaptation due to the scaling issues).
\end{proof}
\end{lem}

We are now ready to prove Proposition \ref{prop:perpendicular_q=1}.

\begin{proof}[Proof of Proposition \ref{prop:perpendicular_q=1}]
It follows from Lemma \ref{lem:F_derivative_bound_1}, Lemma \ref{lem:f_lower_bound}, Lemma \ref{lem:F_derivative_bound_3}, and the implicit function theorem that, for $x_1\in(0,l_0)$,
\[
-f'(x_1)
= \frac{-\pa_{x_1}F(x_1,f(x_1))}{-\pa_{x_2}F(x_1,f(x_1))}
\leq \frac{C_*(1 + \ln(1+\frac{f(0)}{d(l_0-x_1)}))}{C_d\min\{1,\,l_0^3/f(0)^3\}}
\leq C_1 \ln\left (1+\frac{1}{l_0-x_1}\right),
\]
where $C_1>0$ depends on $l_0$, $f(0)$,  $d$, and thus essentially depends on $\phi$.
This proves the upper bound in \eqref{eq:f_derivative_asymptotic}.

The above estimate and the fact $f(l_0)=0$ in fact imply that, for $x_1\in (0,l_0)$,
\begin{equation}\label{eq:f_upper_bound}
f(x_1)\leq C_1\left((l_0-x_1)\ln\left (1+\frac{1}{l_0-x_1}\right) + \ln\left(1+l_0-x_1\right)\right)\leq \tilde C(l_0-x_1)\ln\left (1+\frac{1}{l_0-x_1}\right).
\end{equation}
On the other hand, Lemma \ref{lem:F_derivative_bound_1}, Lemma \ref{lem:F_derivative_bound_3}, and the implicit function theorem also imply that, for $x_1\in(l_0/2,l_0)$,
\[
-f'(x_1) = \frac{-\pa_{x_1}F(x_1,f(x_1))}{-\pa_{x_2}F(x_1,f(x_1))}
\geq \frac{C_d}{C_*}\cdot \frac{l_0^2/2}{l_0^2 + f(0)^2} \ln\left(1 + \frac{l_0^2}{(l_0-x_1)^2+f(x_1)^2}\right).
\]
Using the upper bound of $f$ in \eqref{eq:f_upper_bound}, we further obtain
\begin{align*}
-f'(x_1) &\geq \frac{C_d}{2C_*}\cdot \frac{l_0^2}{l_0^2 + f(0)^2} \ln\left(1 + \frac{l_0^2}{(l_0-x_1)^2\left(1+\tilde C^2\left[\ln\left(1+\frac{1}{l_0-x_1}\right)\right]^2\right)}\right)\\
&\geq C_2 \ln\left (1+\frac{1}{l_0-x_1}\right),
\end{align*}
where $C_2>0$ also depends on $l_0$, $f(0)$, and $d$, and thus essentially depends on $\phi$.
This proves the lower bound in \eqref{eq:f_derivative_asymptotic}.

Finally, the claim regarding $l$ follows from the fact that $l'(x_2) = 1/f'(l(x_2))$ for all $x_2\in (0,r_*)$ due to the definition of $f$ in Lemma \ref{lem: free boundary as a graph}.
\end{proof}

\section{Duality with the Vorticity Variational Problem}
\label{sec: duality}
In this section, we shall prove Theorem \ref{thm: duality} by establishing the duality between our stream-function formulation \eqref{eqn: principal problem} and the vorticity formulation \eqref{eq:omega_variational_problem} proposed in \cite{ACJSW26}.
We start from reformulating these two problems.

\subsection{Reformulations of the variational problems}
Let $q\in [1,+\infty)$.
We consider the following variational problem:
\begin{equation}
\label{eq:sup_stream_formulation}
\Lambda_q := \sup_{\phi\in D_0^{1,2}(\BH),\, E[\phi]\leq 1} A_q[\phi]^{1/q} 
\end{equation}
We can show that this is equivalent to \eqref{eqn: principal problem}.

\begin{prop}\label{prop:phi_reformulation}
For all $q\in[1,+\infty)$, the two variational problems \eqref{eqn: principal problem} and \eqref{eq:sup_stream_formulation} are equivalent in the following sense.
\begin{enumerate}
\item \label{statement: relation between Lam_q and lam_q}
It holds that $\Lambda_q = \lambda_q^{-(q+2)/(2q)}$.

\item \label{statement: from min of streamfunction problem to max of equivalent problem}
If $\phi\in D_0^{1,2}(\BH)$ is a minimizer of \eqref{eqn: principal problem}, then
\[
\hat\phi(x) = \frac{1}{\sqrt{E[\phi]}}\,\phi\left(\sqrt{E[\phi]}\cdot x\right)
\]
is a maximizer of \eqref{eq:sup_stream_formulation}.

\item \label{statement: from max of equivalent problem to min of streamfunction problem}
If $\phi\in D_0^{1,2}(\BH)$ is a maximizer of \eqref{eq:sup_stream_formulation}, then it is a minimizer of \eqref{eqn: principal problem} with $E[\phi] =1$.
\end{enumerate}
\begin{proof}
This immediately follows from the scaling properties in Lemma \ref{lem: scaling of phi functional}.
We omit the proof.
\end{proof}
\end{prop}

To reformulate the variational problem \eqref{eq:omega_variational_problem},
we recall some notations (see \eqref{eq:vorticity_energy_impulse})
\[
K[\omega]=\frac12\int_\BH\omega \CG\omega\,dx,\qquad \mu[\omega]=\int_\BH x_2\omega\,dx,\qquad N_p[\omega]=\|\omega\|_{L^p(\BH)},
\]
where $p\in (1,+\infty]$.
In \cite{ACJSW26}, the variational problem \eqref{eq:omega_variational_problem} is studied, which we repeat here for convenience:
\begin{equation}\label{eq:omega_formulation}
S_p=\sup_{\substack{\omega\ge0\\\mu[\omega]\le1,\, N_p[\omega]\le1}}K[\omega].
\end{equation}
It is proved that it has a maximizer.
In fact, a key step is to establish the following estimate \cite[Lemma 2.4]{ACJSW26}:
for any nonnegative $\omega$ with finite \(\mu[\omega]\) and
\(N_p[\omega]\),
\begin{equation}\label{eq:energy_bound_by_mu_N}
 K[\omega] \leq C_p \mu[\omega]^{4(p-1)/(3p-2)}N_p[\omega]^{2p/(3p-2)},
\end{equation}
where $C_p>0$ only depends on $p$.
Then the existence of the maximizer follows from a standard compactness and weak convergence argument.
In what follows, we will always assume that $\omega$ considered here admits
finite $\mu[\omega]$ and $N_p[\omega]$.

It is straightforward to verify that, for any $a,b>0$, if we let $\omega_{a,b}(x) := a\omega(x/b)$, then
\begin{equation}\label{eq:omega_scaling}
K[\omega_{a,b}] = a^2b^4 K[\omega], \qquad \mu[\omega_{a,b}] = ab^3 \mu[\omega],\qquad N_p[\omega_{a,b}] = ab^{2/p} N_p[\omega].
\end{equation}
Hence, as is mentioned before, 
\eqref{eq:omega_formulation} can be equivalently reformulated into the scaling-invariant form \eqref{eq:omega_variational_quotient} (cf.\;\cite[Section 2.3]{ACJSW26}), which we also repeat here:
\begin{equation}\label{eq:omega_quotient_formulation}
 S_p=\sup_{\omega\ne0,\,\omega\geq 0} \frac{K[\omega]}{\mu[\omega]^{4(p-1)/(3p-2)}N_p[\omega]^{2p/(3p-2)}}.
\end{equation}
By a standard calculation, it can be shown that any maximizer $\omega$ of \eqref{eq:omega_quotient_formulation} should satisfy the corresponding Euler--Lagrange equation
\begin{equation}\label{eq:maximizer_of_omega_quotient}
\omega = \begin{cases}
\kappa_p^{-1/(p-1)} (\CG \omega - W_px_2)_+^{1/(p-1)},
       &\mbox{if }p\in(1,+\infty),\\ 
N_p[\omega]\,\mathds{1}_{\{\CG \omega- W_px_2> 0\}},&\mbox{if } p = +\infty,
\end{cases}
\end{equation}
where for $p\in (1,+\infty)$,
\[
W_p = \frac{4(p-1)}{3p-2} \cdot \frac{K[\omega]}{\mu[\omega]},\quad \kappa_p = \frac{2p}{3p-2}\cdot \frac{K[\omega]}{N_p[\omega]^p},
\]
and where, for $p=+\infty$,
\[
W_\infty = \f{4}{3}\cdot \f{K[\om]}{\mu[\om]}.
\]
In fact,
an analog of \eqref{eq:maximizer_of_omega_quotient} under the normalization $\mu[\omega]=N_p[\omega]=1$ has been obtained in \cite[Equation (3.1) and Lemma 4.3]{ACJSW26} for any maximizer of \eqref{eq:omega_formulation}.

For $p\in (1,+\infty]$, we introduce the following variational problem:
\begin{equation}\label{eq:omega_formulation_equivalent}
M_p := \sup_{\substack{\omega\ge0,\, N_p[\omega]\le1}} 2\sqrt{K[\omega]}-\mu[\omega].
\end{equation}
We shall prove that it is equivalent to \eqref{eq:omega_quotient_formulation}.

\begin{prop}\label{prop:omega_reformulation} For all $p\in(1,+\infty]$, the two variational problems \eqref{eq:omega_quotient_formulation} and \eqref{eq:omega_formulation_equivalent} are equivalent in the following sense.
\begin{enumerate}
\item \label{statement: relation between M_p and S_p}
It holds that
\[
M_p = \left(\frac{4(p-1)}{3p-2}\right)^{2-2/p}\frac{2p}{3p-2}\cdot S_p^{(3p-2)/(2p)}.
\]

\item \label{statement: from max of vorticity quotient to max of equivalent problem}
If $\omega$ is a 
maximizer of \eqref{eq:omega_quotient_formulation} with $N_p[\omega]=1$, then
\beq
\hat\omega(x) =  t^{-2/p}\omega(x/t),\quad
t = \frac{4(p-1)}{3p-2}\cdot \frac{\sqrt{K[\omega]}}{\mu[\omega]}
\label{eqn: rescaled maximizer omega}
\eeq
is a
maximizer of \eqref{eq:omega_formulation_equivalent}.

\item \label{statement: from max of equivalent problem to max of vorticity quotient}
If $\omega$ is a 
maximizer of \eqref{eq:omega_formulation_equivalent}, then it satisfies $N_p[\omega]=1$ and maximizes \eqref{eq:omega_quotient_formulation}.
\end{enumerate}

\begin{proof}
Using the scaling properties \eqref{eq:omega_scaling} and
the fact that $N_p[\omega_t] = N_p[\omega]$ with $\omega_t(x):= t^{-2/p}\omega(x/t)$ for all $t>0$,
we derive that
\begin{align*}
 M_p &= \sup_{\om\geq 0,\, N_p[\om]\leq 1}\left(\sup_{t>0} 2\sqrt{K[\om_t]}-\mu[\om_t]\right) \\
 &= \sup_{\substack{\om\neq 0,\,\om\geq 0\\ N_p[\om]\leq 1}} \left(\sup_{t>0}\, t^{2-2/p}\cdot2\sqrt{K[\omega]}-t^{3-2/p}\mu[\omega]\right) \\
 &= \sup_{\substack{\om\neq 0,\,\om\geq 0\\ N_p[\om]\leq 1}} \left(\f{4(p-1)}{3p-2}\right)^{2-2/p}\frac{2p}{3p-2} \left(\f{K[\om]}{\mu[\om]^{4(p-1)/(3p-2)}}\right)^{(3p-2)/(2p)}\\
 &= \left(\f{4(p-1)}{3p-2}\right)^{2-2/p}\f{2p}{3p-2} \left(\sup_{\substack{\om\neq 0,\,\om\geq 0\\ N_p[\om]\leq 1}} \frac{K[\om]N_p[\om]^{2p/(3p-2)}}{\mu[\om]^{4(p-1)/(3p-2)}N_p[\om]^{2p/(3p-2)}}\right)^{(3p-2)/(2p)} \\
 &= \left(\f{4(p-1)}{3p-2}\right)^{2-2/p}\frac{2p}{3p-2} \left(\sup_{\om\neq 0,\,\om\geq 0} \frac{K[\om]}{\mu[\om]^{4(p-1)/(3p-2)}N_p[\om]^{2p/(3p-2)}}\right)^{(3p-2)/(2p)},
\end{align*}
i.e.,
\[
M_p = \left(\frac{4(p-1)}{3p-2}\right)^{2-2/p}\frac{2p}{3p-2}\cdot S_p^{(3p-2)/(2p)}>0.
\]
It also follows that, if $\omega$ is a maximizer of \eqref{eq:omega_quotient_formulation} with $N_p[\omega]=1$ (by scaling), then
$\hat{\om}$ defined by \eqref{eqn: rescaled maximizer omega}
is a maximizer of \eqref{eq:omega_formulation_equivalent}.
Conversely, if $\omega$ is a maximizer of \eqref{eq:omega_formulation_equivalent}, then it satisfies $N_p[\omega]=1$ and
\[
2\sqrt{K[\omega]}-\mu[\omega]
= \left(\frac{4(p-1)}{3p-2}\right)^{2-2/p}\frac{2p}{3p-2} \left(\frac{K[\omega]}{\mu[\omega]^{4(p-1)/(3p-2)}N_p[\omega]^{2p/(3p-2)}}\right)^{(3p-2)/(2p)},
\]
so it also maximizes \eqref{eq:omega_quotient_formulation}.
\end{proof}
\end{prop}

\subsection{A joint variational problem and its two sub-problems}
From now on, we always set $p=q/(q-1)$ for $q\in(1,+\infty)$, and $p=+\infty$ for $q=1$.
We would like to show that there is a duality between \eqref{eq:sup_stream_formulation} and \eqref{eq:omega_formulation_equivalent}.
To this end, we investigate a joint variational problem
\begin{equation}\label{eq:joint_variational}
J_p=
\sup_{\substack{E[\phi]\leq 1 \\ \om\geq 0,\, N_p[\om]\leq 1}}
    \int_\BH\phi\omega\,dx-\mu[\omega].
\end{equation}
Note that here $\phi$ and $\om$ should be viewed as independent quantities.

\begin{lem}
$J_p \in [0,+\infty)$.
\begin{proof}
That $J_p\geq 0$ is trivial.
Using integration by parts and the estimate \eqref{eq:energy_bound_by_mu_N}, we derive that 
\begin{align*}
\int_\BH\phi\omega\,dx &= \int_\BH\phi(-\Delta_\BH)\CG\omega\,dx = \int_\BH\nabla\phi\cdot \nabla\CG\omega\,dx \\
&\leq 2E[\phi]^{1/2}E[\CG\omega]^{1/2}= 2E[\phi]^{1/2}K[\omega]^{1/2} \\
&\leq
C_p E[\phi]^{1/2}\mu[\omega]^{2(p-1)/(3p-2)}N_p[\omega]^{p/(3p-2)}
\leq \mu[\omega] + C_p E[\phi]^{(3p-2)/(2p)}N_p[\omega],
\end{align*}
where $C_p>0$ only depends on $p$.
Hence, $J_p\leq C_p <+\infty$.
\end{proof}
\end{lem}

As a result, we can take maximizations in different orders
in \eqref{eq:joint_variational} and obtain that
\begin{equation}\label{eq:switching_order}
\sup_{E[\phi]\leq 1}  \left(\sup_{\omega\ge0,\, N_p[\omega]\leq 1}\int_\BH\phi\omega\,dx-\mu[\omega]\right) = J_p = \sup_{\omega\ge0,\, N_p[\omega]\le1} \left(\sup_{E[\phi]\leq 1} \int_\BH\phi\omega\,dx-\mu[\omega]\right).
\end{equation}
We will prove that, in fact, the left-hand side of \eqref{eq:switching_order} corresponds to the stream-function problem \eqref{eq:sup_stream_formulation}, while the right-hand side of \eqref{eq:switching_order} corresponds to the vorticity problem \eqref{eq:omega_formulation_equivalent}.

\begin{lem}[The sub-problem of optimizing $\omega$]
\label{lem:omega_subproblem}
Given $\phi\in  D_0^{1,2}(\BH) $ with $A_q[\phi]>0$, it holds that
\[
\sup_{\substack{\omega\ge0,\, N_p[\omega]\le1}}
       \int_\BH\phi\omega \,dx - \mu[\omega] =A_q[\phi]^{1/q}.
\]
A maximizer $\omega_\phi\in L^p(\BH)$ is given by
\[
\omega_\phi = \begin{cases}
 A_q[\phi]^{-(q-1)/q}\,(\phi - x_2)_+^{q-1},
       &\mbox{if }q\in(1,+\infty),\\ 
 \mathds{1}_{\{\phi - x_2> 0\}},&\mbox{if }q = 1,
 \end{cases}
\]
and it satisfies $N_p[\omega_\phi]=1$. Moreover, this maximizer is unique for $q\in(1,+\infty)$.
In the case $q=1$, if $\phi$ satisfies that the set $\{\phi=x_2\}$ has zero Lebesgue measure, then the maximizer is also unique.

\begin{proof}
It is straightforward to verify that $\omega_\phi$ given above satisfies $N_p[\omega_\phi]=1$, and
\[
 \int_\BH\phi\omega_\phi\,dx- \mu[\omega_\phi] = \int_\BH(\phi-x_2)\omega_\phi\,dx = A_q[\phi]^{-(q-1)/q}\int_\BH(\phi-x_2)_+^q\,dx = A_q[\phi]^{1/q}.
\]
On the other hand, for any $\omega\geq 0$ with $N_p[\omega]\le1$, H\"older's inequality implies
\begin{align*}
\int_\BH\phi\omega \,dx - \mu[\omega]
= &\; \int_\BH(\phi-x_2)\omega\,dx \leq \int_\BH(\phi-x_2)_+\omega\,dx \\
\leq &\; \left(\int_\BH(\phi-x_2)_+^q\,dx\right)^{1/q} N_p[\omega] \leq A_q[\phi]^{1/q}.
\end{align*}
If all the inequalities above are equalities, it must hold that $N_p[\omega]=1$ and
\begin{equation}\label{eq:equality case}
\int_\BH(\phi-x_2)\omega\,dx = \int_\BH(\phi-x_2)_+\omega\,dx = \left(\int_\BH(\phi-x_2)_+^q\,dx\right)^{1/q}.
\end{equation}
For $q\in(1,\infty)$, this also means
\[
\int_\BH\omega_{\phi}^{p/q}\omega\,dx
= N_p[\omega_\phi]^{p/q} N_p[\omega].
\]
By the equality condition for H\"older's inequality, $\om$ must be a scalar multiple of $\om_\phi$ almost everywhere, which further implies
that $\omega = \omega_\phi$ almost everywhere.

As for the case $q=1$, the first equality in \eqref{eq:equality case} implies $\omega=0$ almost everywhere in $\{\phi<x_2\}$, and the second equality in \eqref{eq:equality case} implies $\omega=1$ almost everywhere in $\{\phi>x_2\}$. Therefore, if the set $\{\phi=x_2\}$ has zero Lebesgue measure, we again obtain that $\omega = \omega_\phi$ almost everywhere. The lemma is thus proved.
\end{proof}
\end{lem}

\begin{lem}[The sub-problem of optimizing $\phi$]
\label{lem:phi_subproblem}
Given $\omega \geq 0$ with $K[\omega]>0$, it holds that
\[
 \sup_{E[\phi]\le1}\int_\BH\phi\omega\,dx=2\sqrt{K[\omega]}.
\]
Moreover, there exists a unique maximizer $\phi_\omega\in D_0^{1,2}(\BH)$ given by
\[
\phi_\omega=\frac{\CG\omega}{\sqrt{K[\omega]}},
\]
and it satisfies $E[\phi_\omega]=1$.

\begin{proof}
It is clear that $\phi_\omega$ given above satisfies $E[\phi_\omega]=1$ and
\[
\int_\BH\phi_\om \omega\,dx = 2\sqrt{K[\omega]}.
\]
On the other hand, for any $\phi\in D_0^{1,2}(\BH)$ with $E[\phi]\leq1$,
\begin{align*}
\int_\BH\phi\omega\,dx = &\; \int_\BH\nabla\phi\cdot \nabla\CG\omega\,dx = \sqrt{K[\omega]}\int_\BH\nabla\phi\cdot \nabla\phi_\omega\,dx \\
= &\; \sqrt{K[\omega]}\big(E[\phi_\omega]+E[\phi]-E[\phi-\phi_\omega]\big)
\leq 2\sqrt{K[\omega]}.
\end{align*}
The equality is achieved if and only if $\phi = \phi_\om$ almost everywhere.
This proves the lemma.
\end{proof}
\end{lem}

Combining Lemma \ref{lem:omega_subproblem} and Lemma \ref{lem:phi_subproblem} with \eqref{eq:switching_order}, we obtain the relation between \eqref{eq:sup_stream_formulation} and \eqref{eq:omega_formulation_equivalent} as follows.

\begin{cor}\label{cor:variational_equivalence}
Let $p=q/(q-1)$ for $q\in(1,+\infty)$, and $p=+\infty$ for $q=1$. The two variational problems \eqref{eq:sup_stream_formulation} and \eqref{eq:omega_formulation_equivalent} are equivalent in the following sense.
\begin{enumerate}
\item \label{statement: relation between Lam_q J_p M_p}
We have $\Lambda_q = J_p = M_p$, i.e.,
\[
\sup_{E[\phi]\leq 1} A_q[\phi]^{1/q}
= \sup_{\substack{E[\phi]\leq 1\\ \om\geq 0,\, N_p[\omega]\le1}}
\int_\BH\phi\omega\,dx-\mu[\omega]
= \sup_{\om\ge0,\, N_p[\om]\le1} 2\sqrt{K[\omega]}-\mu[\omega].
\]

\item \label{statement: from phi maximizer to omega maximizer}
If $\phi\in D_0^{1,2}(\BH)$ is a maximizer of \eqref{eq:sup_stream_formulation}, then
\begin{equation}\label{eq:phi_to_omega}
\omega = \begin{cases}
 A_q[\phi]^{-(q-1)/q}\,(\phi - x_2)_+^{q-1},
       &\mbox{if }q\in(1,+\infty),\\ 
\mathds{1}_{\{\phi - x_2> 0\}},&\mbox{if }q = 1,
\end{cases}
\end{equation}
is a maximizer of \eqref{eq:omega_formulation_equivalent}, and the pair $(\phi,\om)$ is a maximizer of the joint problem \eqref{eq:joint_variational}.

\item \label{statement: from omega maximizer to phi maximizer}
If $\omega$ is a maximizer of \eqref{eq:omega_formulation_equivalent}, then
\begin{equation}\label{eq:omega_to_phi}
 \phi = \frac{\CG\omega}{\sqrt{K[\omega]}}.
\end{equation}
is a maximizer of \eqref{eq:sup_stream_formulation}, and the pair $(\phi,\om)$ is a maximizer of the joint problem \eqref{eq:joint_variational}.

\item If $(\phi,\omega)$ is a maximizer of \eqref{eq:joint_variational}, then $\phi$ is a maximizer of \eqref{eq:sup_stream_formulation}, $\omega$ is a maximizer of \eqref{eq:omega_formulation_equivalent}, and they satisfy \eqref{eq:phi_to_omega} and \eqref{eq:omega_to_phi}.
\end{enumerate}

\begin{proof}
Combining Lemma \ref{lem:omega_subproblem} and Lemma \ref{lem:phi_subproblem} with \eqref{eq:switching_order} yields that
\begin{align*}
\sup_{E[\phi]\leq 1} A_q[\phi]^{1/q}
&= \sup_{E[\phi]\leq 1}  \left(\sup_{\omega\ge0,\, N_p[\omega]\le1} \int_\BH\phi\omega\,dx-\mu[\omega]\right) \\
&= J_p \\
&= \sup_{\omega\ge0,\, N_p[\omega]\le1} \left(\sup_{E[\phi]\leq 1} \int_\BH\phi\omega\,dx-\mu[\omega]\right)
= \sup_{\omega\ge0,\, N_p[\omega]\le1} 2\sqrt{K[\omega]}-\mu[\omega].
\end{align*}
This proves first statement.

Assume that $\phi$ is a maximizer of \eqref{eq:sup_stream_formulation} and let $\omega$ be given by \eqref{eq:phi_to_omega}.
Then by Lemma \ref{lem:omega_subproblem}, $N_p[\om] = 1$, and
\[
\int_\BH\phi\omega\,dx-\mu[\omega] = A_q[\phi]^{1/q} = \Lambda_q = J_p,
\]
which means that $(\phi,\omega)$ is a maximizing pair of \eqref{eq:joint_variational}. Moreover, by Lemma \ref{lem:phi_subproblem},
\[
M_p = J_p = \int_\BH\phi\omega\,dx-\mu[\omega] \leq 2\sqrt{K[\omega]} - \mu[\omega]\leq M_p,
\]
which means that $\omega$ is a maximizer of \eqref{eq:omega_formulation_equivalent}. This proves the second statement.

The third statement can be justified similarly.

It remains to prove the last statement.
In fact, if $(\phi,\omega)$ is a maximizer of \eqref{eq:joint_variational}, then by Lemma \ref{lem:omega_subproblem}, $\phi$ is also a maximizer of \eqref{eq:sup_stream_formulation}, which further implies that $\phi$ is a minimizer of \eqref{eqn: principal problem} by Proposition \ref{prop:phi_reformulation}.
Hence, the set $\{\phi=x_2\}$ has zero Lebesgue measure thanks to Lemma \ref{lem: Euler-Lagrange for phi}; also see Lemma \ref{lem: free boundary as a graph}.
It then follows from Lemma \ref{lem:omega_subproblem} that $\omega$ is uniquely determined by \eqref{eq:phi_to_omega} in $L^p(\BH)$.
Similarly, Lemma \ref{lem:phi_subproblem} guarantees that $\omega$ is a maximizer of \eqref{eq:omega_formulation_equivalent}, and $\phi$ is uniquely determined by \eqref{eq:omega_to_phi} in $D_0^{1,2}(\BH)$.
\end{proof}
\end{cor}

With all the preparations above, we are now ready to prove Theorem \ref{thm: duality}.

\begin{proof}[Proof of Theorem \ref{thm: duality}]
Theorem \ref{thm: duality}\eqref{statement: relation between S_p and lam_q} follows directly from Proposition \ref{prop:phi_reformulation}\eqref{statement: relation between Lam_q and lam_q}, Proposition \ref{prop:omega_reformulation}\eqref{statement: relation between M_p and S_p}, and Corollary \ref{cor:variational_equivalence}\eqref{statement: relation between Lam_q J_p M_p}.

If $\phi$ is a minimizer of \eqref{eqn: principal problem}, by Proposition \ref{prop:phi_reformulation}\eqref{statement: from min of streamfunction problem to max of equivalent problem},
\[
\hat \phi(x) := \frac{1}{\sqrt{E[\phi]}}\phi\left(\sqrt{E[\phi]}\cdot x\right)
\]
is a maximizer of \eqref{eq:sup_stream_formulation}. Consequently, by Corollary \ref{cor:variational_equivalence}\eqref{statement: from phi maximizer to omega maximizer},
\[
\hat\omega := \begin{cases}
A_q[\hat \phi]^{-(q-1)/q}\,(\hat \phi - x_2)_+^{q-1},
       &\mbox{if }q\in(1,+\infty),\\ 
\mathds{1}_{\{\hat \phi - x_2> 0\}},&\mbox{if }q = 1,
\end{cases}
\]
is a maximizer of \eqref{eq:omega_formulation_equivalent}, which is also a maximizer of \eqref{eq:omega_variational_quotient} according to Proposition \ref{prop:omega_reformulation}\eqref{statement: from max of equivalent problem to max of vorticity quotient}.
Since the functional in \eqref{eq:omega_variational_quotient} is scale-invariant, a rescaled version of $\hat\omega$ given by
\[
\omega(x)
:= t\cdot A_q[\hat\phi]^{(q-1)/q}E[\phi]^{(q-1)/2}\hat\omega\left(\frac{x}{\sqrt{E[\phi]}}\right)
= t\cdot \begin{cases}
  (\phi(x) - x_2)_+^{q-1},
       &\mbox{if }q\in(1,+\infty),\\ 
 \mathds{1}_{\{\phi - x_2> 0\}},&\mbox{if }q = 1,
 \end{cases}
\]
is also a maximizer of \eqref{eq:omega_variational_quotient} for all $t>0$. Moreover, since $\phi$ is a minimizer of \eqref{eqn: principal problem}, it satisfies \eqref{eqn: minimizer_EL repeat}, which now writes
\[
-\Delta_\BH\phi = \frac{c}{t}\cdot\omega\quad \text{or}\quad \phi = \frac{c}{t}\cdot \CG\omega,
\]
where $c$ is given in \eqref{eqn: minimizer_EL repeat}.
Hence,
\[
K[\omega] = \frac{t^2}{c^2}E[\phi],
\]
and 
\[
\mu[\omega] = \int_\BH\omega\phi\,dx - \int_\BH\omega(\phi-x_2)\,dx
= \frac{2t}{c}E[\phi] - t A_q[\phi]
= \f{4}{q+2}\cdot \f{t}{c} E[\phi].
\]
In the last equality, we used the definition of $c$.
Combining the above two equations yields that
\[
\f{t}{c} = \frac{4}{q+2}\cdot\frac{K[\omega]}{\mu[\omega]}
= \frac{4(p-1)}{3p-2}\cdot\frac{K[\omega]}{\mu[\omega]},
\]
and thus
\[
\phi =
\f{c}{t}\cdot \CG\omega = \frac{3p-2}{4(p-1)}\cdot \frac{\mu[\omega]}{K[\omega]}\cdot \CG\omega.
\]
This proves Theorem \ref{thm: duality}\eqref{statement: from phi to omega and back}.

Conversely, if $\omega$ is a maximizer of \eqref{eq:omega_variational_quotient} with $N_p[\omega]=1$, then by Proposition \ref{prop:omega_reformulation}\eqref{statement: from max of vorticity quotient to max of equivalent problem},
\[
\hat\omega(x) :=  b^{-2/p} \omega (x/b),
\quad b:= \frac{4(p-1)}{3p-2}\cdot \frac{\sqrt{K[\omega]}}{\mu[\omega]}
\]
is a maximizer of \eqref{eq:omega_formulation_equivalent}. Consequently, by Corollary \ref{cor:variational_equivalence}\eqref{statement: from omega maximizer to phi maximizer},
\[
\hat\phi(x)
:= \frac{1}{\sqrt{K[\hat\omega]}}\cdot \CG\hat\omega(x) = \frac{1}{\sqrt{K[\omega]}}\cdot
\CG\omega(x/b)
\]
is a maximizer of \eqref{eq:sup_stream_formulation}, which is also a minimizer of \eqref{eqn: principal problem} according to Proposition \ref{prop:phi_reformulation}\eqref{statement: from max of equivalent problem to min of streamfunction problem}. Thanks to the scaling properties of \eqref{eqn: principal problem} (see Lemma \ref{lem: scaling of phi functional}), a rescaled version of $\hat\phi$ given by
\[
\phi(x) := \f{1}{b} \hat\phi(bx) = \frac{3p-2}{4(p-1)} \cdot \frac{\mu[\omega]}{K[\omega]}\cdot \CG\omega(x)
\]
is also a minimizer of \eqref{eqn: principal problem}. As a result, if $\omega$ is a maximizer of \eqref{eq:omega_variational_quotient} (not necessarily satisfying $N_p[\omega]=1$), then still
\[
\phi := \frac{3p-2}{4(p-1)} \cdot  \frac{\mu[\omega/N_p[\omega]]}{K[\omega/N_p[\omega]]}\cdot \CG\big[\omega/N_p[\omega]\big]
= \frac{3p-2}{4(p-1)} \cdot \frac{\mu[\omega]}{K[\omega]}\cdot \CG\omega
\]
is a minimizer of \eqref{eqn: principal problem}. Moreover, since $\omega$ is a maximizer of \eqref{eq:omega_variational_quotient}, it satisfies \eqref{eq:maximizer_of_omega_quotient}.
By a direct calculation, this can be written as
\[
\omega = t\cdot \begin{cases}
(\phi - x_2)_+^{q-1},
       &\mbox{if }q\in(1,+\infty),\\ 
\mathds{1}_{\{\phi - x_2> 0\}},&\mbox{if }q = 1,
\end{cases}
\]
where
\[
t:= \frac{2q}{q+2}\cdot \frac{E[\phi]}{A_q[\phi]}\cdot \frac{4(p-1)}{3p-2}\cdot \frac{K[\omega]}{\mu[\omega]}.
\]
This proves Theorem \ref{thm: duality}\eqref{statement: from omega to phi and back}.
\end{proof}


\newcommand{\etalchar}[1]{$^{#1}$}

\end{document}